\documentclass[a4paper,reqno,11pt]{amsart}
\usepackage{txfonts}
\usepackage{amsfonts,amsmath,amsthm,amssymb,stmaryrd,mathrsfs}
\usepackage{bm}
\usepackage[numbers,sort&compress]{natbib}
\newtheorem{theorem}{Theorem}[section]
\newtheorem{lemma}[theorem]{Lemma}
\newtheorem{Proposition}{Proposition}[section]
\newtheorem{Remark}{Remark}[section]

\newtheorem{Corollary}{Corollary}[section]
\usepackage{color}
\usepackage{mathtools}
\numberwithin{equation}{section}

\usepackage{hyperref}
\hypersetup{
    bookmarksnumbered=true,
    colorlinks=false,
    pdfborder={0 0 1},
    linkcolor=blue,
    citecolor=green,
    urlcolor=magenta,
}

\usepackage{bookmark}

\makeatletter
\@namedef{subjclassname@2020}{\textup{2020} Mathematics Subject Classification}
\makeatother
\allowdisplaybreaks

\usepackage[left=1 in, right=1 in,top=1 in, bottom=1 in]{geometry}
\allowdisplaybreaks[4]

\DeclareMathOperator{\diver}{div}

\DeclareMathOperator{\cur}{curl}

\def\r3{\mathbb{R}^3}

\let\sss= \scriptscriptstyle

\begin{document}
\title[S\MakeLowercase{tability and} \MakeLowercase{instability of} \MakeLowercase{viscoelastic} \MakeLowercase{models}] {S\MakeLowercase{tability and} \MakeLowercase{instability of} \MakeLowercase{the} O\MakeLowercase{ldroyd}-B  \MakeLowercase{viscoelastic} \MakeLowercase{heat-conducting} \MakeLowercase{system}}


\author{Qing Chen}
\address{Qing Chen \newline School of Mathematics and Statistics, Xiamen University of Technology, Xiamen, Fujian 361024, China} \email{chenqing@xmut.edu.cn}

\author{Chun Liu}
\address{Chun Liu \newline Department of Mathematics, City University of Hong Kong, Kowloon, Hong Kong, China}
\email{chuliu@cityu.edu.hk}

\author{Yong Wang$^\ast$}
\address{Yong Wang \newline School of Mathematical Sciences and Guangdong Key Laboratory of Applied Mathematics and Artificial Intelligence, South China Normal University, Guangzhou, Guangdong 510631, China}
\email{wangyongxmu@163.com}

\thanks{$^\ast$ Corresponding author: Yong Wang (wangyongxmu@163.com).}

\author{Guochun Wu}
\address{Guochun Wu \newline School of Mathematics and Statistics, Xiamen University of Technology, Xiamen, Fujian 361024, China}
\email{guochunwu@126.com}

\author{Yunshun Wu}
\address{Yunshun Wu \newline School of Mathematical Sciences, Guizhou Normal University, Guiyang, Guizhou 550025, China}
\email{wuyunshun1979@163.com}


\begin{abstract}
In this paper, we investigate the stability and instability of compressible viscoelastic flows with general pressure laws in the framework of a class of compressible Oldroyd-B viscoelastic heat-conducting systems that are derived and proved to be thermodynamically consistent. A delicate spectral analysis of the linearized system yields a dimensionless critical number $S_c$ that depends only on the physical parameters of the model and separates the stable and unstable regimes. If $S_c>-1$ and the initial data are close to a constant equilibrium state, we establish the global well-posedness and optimal decay estimates for the Cauchy problem. The proof exploits the coupling structure of the system to obtain coercive energy and dissipation estimates for general pressure laws and combines these estimates with a low-, medium-, and high-frequency decomposition through a bootstrap argument. In particular, our result extends the stability theory of the full Navier--Stokes equations by relaxing the monotonicity assumption on the pressure with respect to temperature, which was commonly imposed in previous stability results. For $S_c<-1$, we prove both linear and nonlinear instability. Besides the precise characterization of the growing linear modes, the application of the general linear-to-nonlinear instability framework requires a new construction of a compatible initial deformation gradient associated with the unstable mode.
\end{abstract}

\maketitle

\setcounter{tocdepth}{3}

\pagenumbering{Roman}
\tableofcontents

\pagenumbering{arabic}

\section{Introduction}

\subsection{Background} Viscoelastic fluids possess both viscous and elastic properties and have important applications in fields such as physics, engineering, and biology (see the monographs \cite{F,PB,R}). Temperature significantly affects the dynamics of viscoelastic fluids. For example, viscosity and elasticity are coupled via viscoelastic dissipation. Temperature variations influence molecular motion, which can in turn enhance or reduce viscoelastic dissipation, thereby altering the fluid's dynamics. Temperature also affects elasticity: depending on the fluid type and temperature range, rising temperatures may either increase molecular spacing and reduce elasticity or stimulate molecular motion and enhance elasticity. Overall, the influence of temperature on viscoelastic fluids is complex due to the interplay between viscosity and elasticity. For further physical background, the readers are referred to \cite{DK,FM,GRR,Jo}. In this paper, we derive a class of viscoelastic heat-conducting fluid equations and analyze their stability and instability, with a particular focus on the role of temperature.

We begin with the following compressible viscoelastic system (cf. \cite{D, G1,LinLiuZhang}):
\begin{align}\label{1.1'}
\begin{cases}
\rho_t+\diver(\rho {\bf u})=0,\\
(\rho {\bf u})_t+\diver(\rho {\bf u}\otimes {\bf u})=\diver\mathbb{T},\\
\mathcal{E}_t+\diver(\mathcal{E} {\bf u})=\diver (\mathbb{T}{\bf u})-\diver {\bf J},\\
\mathbb{F}_t+{\bf u}\cdot \nabla \mathbb{F}=\nabla {\bf u}\mathbb{F}
\end{cases}
\end{align}
for $({\bf x}, t)\in \mathbb{R}^3 \times \mathbb{R}^+$. One of the most important characteristics of the system \eqref{1.1'} is that it couples the equations of the full conservation laws with the evolution equation of the deformation gradient as proposed in \cite{LinLiuZhang} for the isothermal/isentropic incompressible simplified Oldroyd-B model. In \eqref{1.1'}, the unknown variables $\rho$, ${\bf u} = (u_1, u_2, u_3)^T$, and $\mathbb{F} = (\mathbb{F}^{ij})_{3\times 3}$ denote the density, the velocity, and the deformation gradient, respectively. The total energy per unit volume is $\mathcal{E}=\tfrac{1}{2}\rho|{\bf u}|^2+\rho e$, where $e=e(\rho,\theta,\mathbb{F})$ is the internal energy per unit mass, with $\theta$ denoting the absolute temperature. The heat flux ${\bf J}$ is assumed to satisfy Fourier's law:
\begin{align}\label{F-law}
{\bf J}=-\kappa\nabla\theta,
\end{align}
where $\kappa>0$ is the thermal conductivity. The matrix $\mathbb{T}$ is the symmetric stress tensor for viscoelastic flows, which can be decomposed as
\begin{align}\label{stress-decom}
\mathbb{T}=-P\mathbb{I}+\mathbb{T}_v+\mathbb{T}_e,
\end{align}
where $P =P(\rho,\theta)$,  $\mathbb{T}_v$ and $\mathbb{T}_e$ represent the hydrodynamic pressure, the viscous stress tensor and the elastic stress tensor, respectively, and $\mathbb{I}$ is the identity matrix. As can be seen, the system \eqref{1.1'} consists of conservation equations for mass, momentum, and energy, as well as transport equations for the deformation gradient. However, due to the unclear constitutive relationships between physical quantities, this system is not closed. Further derivation of the system \eqref{1.1'} is presented in the next section.

Let us review the mathematical development of the viscoelastic system. Under the isothermal or isentropic assumption, the dynamical behaviors of viscoelastic fluids can be described by a class of simplified Oldroyd-B models in an incompressible system \cite{LinLiuZhang}:
\begin{align}\label{1.1-509}
\begin{cases}
\mathbf{u}_t+\mathbf{u}\cdot\nabla \mathbf{u}-\mu\Delta \mathbf{u}+\nabla P=\alpha^2\diver(\mathbb F\mathbb F^{T}), \\
\mathbb{F}_t+\mathbf{u}\cdot\nabla \mathbb{F}=\nabla \mathbf{u}\mathbb{F}, \\
\operatorname{div}\mathbf{u}=0;
\end{cases}
\end{align}
and in a compressible system \cite{QZ}:
\begin{align}\label{1.2-509}
\begin{cases}
\rho_t+\mathrm{div}(\rho \mathbf{u})=0,\\
(\rho\mathbf{u})_t+\diver(\rho\mathbf{u}\otimes\mathbf{u})-
\mu\Delta\mathbf{u}-(\mu+\nu)\nabla\diver \mathbf{u}+\nabla P(\rho)=\alpha^2\diver(\rho\mathbb F\mathbb F^{T}),\\
\mathbb {F}_t+\mathbf{u}\cdot\nabla\mathbb F=\nabla{u}\mathbb F.
\end{cases}
\end{align}

We first survey the mathematical results concerning the incompressible viscoelastic system \eqref{1.1-509}. At first glance, the lack of dissipative mechanisms for the deformation gradient $\mathbb{F}$ in \eqref{1.1-509} poses the main difficulty in obtaining a global solution. Fortunately, for the incompressible system \eqref{1.1-509}, there are some intrinsic properties, called the ``div-curl" conditions, that is,
\begin{align}\label{div-curl-in}
\begin{cases}
 \diver \mathbb{F}^T = {\bf 0}, \smallskip\\
  \mathbb{F}^{lk}\nabla_l\mathbb{F}^{ij} = \mathbb{F}^{lj}\nabla_l\mathbb{F}^{ik},
  \end{cases}
\end{align}
which are preserved along the evolution of time if they are valid initially; see \cite{LinLiuZhang,LeiLiuZhou2008} for instance.
Note that the Einstein summation convention is used in the second equality of \eqref{div-curl-in}.
Under the ``div-curl" conditions in \eqref{div-curl-in}, the dissipation estimates for $\mathbb{F}$ can be obtained and then the global-in-time existence of classical solutions to the system \eqref{1.1-509} has been established in various function spaces whenever the initial data are small perturbations near a constant equilibrium state; see \cite{CZ, L1, LinLiuZhang, LeiLiuZhou2008, LinZhang,ZF} and the references cited therein. For the two-dimensional case, Lin et al. \cite{LinLiuZhang} introduced an auxiliary vector field and proved the global existence of small solutions, and the similar result under small strains was proved by analyzing the rotation-strain decomposition of the deformation gradient in \cite{LeiLiuZhou2007}. For the three-dimensional case, Lei et al. \cite{LeiLiuZhou2008} proved the existence of global classical solutions to both the Cauchy problem and the periodic problem; see also \cite{CZ,ZF}. The initial--boundary value problem was investigated in \cite{LinZhang}. Without using the ``div-curl" conditions \eqref{div-curl-in}, Zhu \cite{Zhu2018} proved the global existence of small classical solutions by using some time-weighted energy estimates. For weak solutions to system \eqref{1.1-509}, their global existence with large initial data is still an open problem. Lions and Masmoudi in \cite{LM} proved the global existence of weak solutions with large initial data for the Oldroyd-B model when the contribution of the strain rate (symmetric part of $\nabla{\bf u}$) in the constitutive equation is neglected. Hu and Lin \cite{HL} considered the global existence of weak solutions for the incompressible model with the discontinuous initial data around the equilibrium state if the $L^4$-norm of initial velocity is bounded. For the inviscid elastodynamics, say, the system \eqref{1.1-509} with $\mu=0$, Sideris and Thomases \cite{ST1, ST2} proved the global existence of classical solutions to the incompressible isotropic elastodynamics for small initial displacements in dimension three.
Unlike the viscoelastic system \eqref{1.1-509} with a dissipative mechanism, for the inviscid elastodynamic system, the two-dimensional problem is much harder than the three-dimensional one. For the two-dimensional case, Lei et al. \cite{LSZ} established the almost global existence of solutions by exploiting the null conditions, and later Lei \cite{L1} heuristically introduced the strong null conditions in the Lagrangian coordinates and showed the global well-posedness for the incompressible Hookean elastodynamics with small data. For limit problems involving small parameters in \eqref{1.1-509}, such as the vanishing viscosity limit and the incompressible limit, we refer the readers to \cite{CLLM,LZ2,Z2022,GL} and the references therein.

When the variable density is considered, the compressible isentropic or isothermal viscoelastic system \eqref{1.2-509} has also been the subject of active research in recent years. Like \eqref{div-curl-in}, the similar ``div-curl" conditions become
\begin{align}\label{div-curl-cn}
\begin{cases}
\diver (\rho\mathbb{F}^T) = {\bf 0}, \smallskip\\
 \mathbb{F}^{lk}\nabla_l\mathbb{F}^{ij} = \mathbb{F}^{lj}\nabla_l\mathbb{F}^{ik},
\end{cases}
\end{align}
which are restated in Appendix A in this paper. Hu and Wang established the local strong solution to the three-dimensional compressible viscoelastic flows in \cite{HW1}, and the global solution in critical Besov spaces to the multi-dimensional compressible viscoelastic flows in \cite{HW2} under the initial ``div-curl" assumptions on \eqref{div-curl-cn}. Later, Hu and Wu \cite{HW3} proved the global existence and optimal decay rates of strong solutions for three-dimensional compressible viscoelastic flows in the $H^2$-framework. For the multi-dimensional case, Qian and Zhang \cite{QZ} proved the local well-posedness for compressible viscoelastic fluids of the Oldroyd-B model under the assumption that the initial density is bounded away from zero and global well-posedness near equilibrium. Pan and Xu \cite{PX} extended the global existence result to more general critical spaces, which allow for the case of a large and highly oscillating initial velocity, and they also established optimal time-decay estimates of strong solutions in the $L^p$-framework. Moreover, the authors in \cite{CH1, CH2} considered the incompressible limit for the multi-dimensional compressible viscoelastic flows when the shear viscosity vanishes or the volume viscosity tends to infinity. Recently, in the absence of the initial ``div-curl" assumptions in \eqref{div-curl-cn}, Zhu \cite{Zhu2022} investigated the global well-posedness of solutions to the system \eqref{1.2-509} as an extension of her incompressible result \cite{Zhu2018}, while the global existence in critical Besov spaces was also studied in \cite{PXZ}. Later, Liu et al. \cite{LMWZ} improved the result in \cite{PXZ} to the case of general pressure laws, and obtained the optimal time decay rates of the strong solution. Note that by using a new effective flux, the authors of \cite{PXZ,Zhu2022} captured the partial dissipation of the non-Newtonian compressible fluid, which is weaker than that of the usual Navier--Stokes equations \cite{DAN, MN}. However, the low-frequency assumption on the initial data is necessary to prove the global existence for the system \eqref{1.2-509} without the initial ``div-curl" assumptions.

To the best of our knowledge, the well-posedness theory of the viscoelastic system \eqref{1.1'} involving variable temperature or entropy has rarely been studied. In this paper, we choose $\mathbb{T}_v$ to be the Newtonian viscous stress tensor as stated in \eqref{vis-stress}, and then the viscoelastic system \eqref{1.1'} can be regarded as the full compressible Navier--Stokes equations coupled with the elastic transport equations $\eqref{1.1'}_4$ for the deformation gradient $\mathbb{F}$. Next, we review some previous results on the Navier--Stokes equations and the related models close to our topic. As we know, the stability and instability for the compressible Navier--Stokes equations have been extensively studied. For the stability results, we only refer to \cite{MN} for the global-in-time existence of classical solutions with small perturbations near an equilibrium for the compressible non-isentropic Navier--Stokes equations. For the instability results, we mention that Guo and Tice \cite{GT} studied the linear Rayleigh--Taylor instability of viscous compressible fluids around a gravitationally stratified equilibrium and developed a general method for constructing smooth growing solutions to the linearized problem. By combining suitably constructed linear growing solutions with nonlinear energy estimates, nonlinear instability analysis of related models of the compressible Navier--Stokes equations was also performed, such as the instability of the Lane--Emden equilibria for the compressible Navier--Stokes--Poisson equations under self-gravitation \cite{JT}. However, the compressible-fluid results in \cite{GT, JT, MN} are obtained under the assumption of the monotonically increasing pressure law, i.e., $P'(\rho)>0$ for the isentropic model and $P'_\rho(\rho, \theta)>0, P'_\theta(\rho, \theta)>0$ for the non-isentropic model. Beyond these standard monotonicity assumptions, pressure may depend on density and temperature in a more general way. Indeed, there are different kinds of pressure laws depending on the specific fluid. One can find several famous equations of state, such as the ideal gas law, which can read as
\begin{equation}\label{ideal-gas}
P = R\rho\theta
\end{equation}
with the ideal gas constant $R>0$, and which is monotone with respect to density and temperature. For another well-known instance, the classical Van der Waals equation reads as
 $$ (P + a\rho^2)(b-\rho) = Rb\rho\theta,$$
where $a, b$ are some positive constants relying on the type of gas. Note that the pressure here is not always monotonically increasing with respect to density. In particular, if $Rb^2\theta \le 2a\rho(b-\rho)^2$ and $2a\rho(b-\rho)^2 \neq 0$, then $P'_\rho(\rho, \theta)\le 0$. Further examples of equations of state exhibiting a variety of pressure laws, including those where the pressure is not necessarily monotonically increasing in density or temperature, can be found in \cite{BJ}.

In this paper, we are concerned with the stability and instability of the compressible Oldroyd-B viscoelastic heat-conducting system \eqref{1eq} below near a constant equilibrium, where we assume general pressure laws without any monotonicity assumption. Our aim is to establish a critical condition, determined by the pressure derivatives at the equilibrium together with the other physical parameters of the system, that separates the stable and unstable regimes. Exact stability and instability criteria will be given in Subsection 1.3.

\subsection{Derivation of Models}
In this subsection, we propose a direct method for deriving a system of partial differential equations that describes the dynamics of viscoelastic heat-conducting fluids. The system derived here is thermodynamically consistent; i.e., it satisfies the first and second laws of thermodynamics (cf. \cite{FN}). Crucially, we make full use of the second law of thermodynamics to determine certain physical quantities, such as the internal energy and the elastic stress.

For simplicity, $\mathbb{T}_v$ is chosen to be the Newtonian viscous stress tensor:
\begin{align}\label{vis-stress}
\mathbb{T}_v=\nu\diver {\bf u}\mathbb{I}+2\mu\mathbb{D}({\bf u}),\quad \mathbb{D}({\bf u})=\tfrac{1}{2}(\nabla {\bf u}+(\nabla {\bf u})^{T}),
\end{align}
where $\mu,\nu$ are viscosity coefficients satisfying the usual physical restrictions $\mu>0$ and $2\mu+3\nu\ge0$.
First by \eqref{F-law}, \eqref{stress-decom} and \eqref{vis-stress}, the system \eqref{1.1'} is reduced to
\begin{align}\label{1.5'}
\begin{cases}
\rho_t+\diver(\rho {\bf u})=0,\\
(\rho {\bf u})_t+\diver(\rho {\bf u}\otimes {\bf u})+\nabla P
=\mu\Delta {\bf u}+(\mu+\nu)\nabla\diver {\bf u}+\diver \mathbb{T}_e,\\
\rho (e_t+{\bf u}\cdot\nabla e)+P\diver {\bf u}=\nu(\diver {\bf u})^2+2\mu\mathbb{D}({\bf u}):\mathbb{D}({\bf u})+\mathbb{T}_e:\nabla {\bf u}+\kappa\Delta\theta,\\
\mathbb{F}_t+{\bf u}\cdot \nabla \mathbb{F}=\nabla {\bf u}\mathbb{F},
\end{cases}
\end{align}
which automatically satisfies the first law of thermodynamics. Next, we determine the internal energy $e$ and the elastic stress tensor $\mathbb{T}_e$ by applying the second law of thermodynamics, which allows us to obtain a closed system.

We introduce the entropy $S$ per unit mass. The entropy $S$ is determined by the modified fundamental thermodynamic relation (cf. \cite{FN}):
\begin{align}\label{1.6'}
dS=\frac{1}{\theta}\Big(de-e_{\sss\mathbb{F}}:d\mathbb{F}+Pd\big(\frac{1}{\rho}\big)\Big).
\end{align}
Then we can establish the entropy equation in the following proposition.

\begin{Proposition}
The system \eqref{1.5'} implies the entropy equation
\begin{equation}\label{1.7'}
(\rho S)_t+\diver(\rho {\bf u}S)-\diver\left(\tfrac{\kappa\nabla\theta}{\theta}\right)=\tfrac{\nu(\diver {\bf u})^2}{\theta}+\tfrac{2\mu\mathbb{D}({\bf u}):\mathbb{D}({\bf u})}{\theta}+\tfrac{\kappa|\nabla\theta|^2}{\theta^2}
+\tfrac{1}{\theta}(\mathbb{T}_e-\rho e_{\sss\mathbb{F}} \mathbb{F}^T):\nabla {\bf u}.
\end{equation}
\end{Proposition}
\begin{proof}
Fix any volume element $V$. Multiplying $\eqref{1.5'}_1,\eqref{1.5'}_3,\eqref{1.5'}_4$ by $S-\frac{P}{\rho\theta},\tfrac{1}{\theta},-\frac{\rho}{\theta} e_{\sss\mathbb{F}}$, respectively, and integrating them over $V$, by \eqref{1.6'}, we obtain
\begin{align*}
&\int_{V}\left[(\rho S)_t+\diver(\rho {\bf u}S)-\diver\left(\tfrac{\kappa\nabla\theta}{\theta}\right)\right]\,d\mathbf{x}\\
&\quad=\int_{V}\left[\tfrac{\nu(\diver {\bf u})^2}{\theta}+\tfrac{2\mu\mathbb{D}({\bf u}):\mathbb{D}({\bf u})}{\theta}+\tfrac{\kappa|\nabla\theta|^2}{\theta^2}\right]\,d\mathbf{x}
+\int_{V}\frac{1}{\theta}(\mathbb{T}_e-\rho e_{\sss\mathbb{F}} \mathbb{F}^T):\nabla {\bf u}\,d\mathbf{x},
\end{align*}
which implies \eqref{1.7'} due to the arbitrariness of $V$.
\end{proof}

Next, we derive the relation between the internal energy $e$ and the elastic stress $\mathbb{T}_e$ by using the second law of thermodynamics.

\begin{Proposition}
The second law of thermodynamics implies that the undetermined internal energy $e$ and elastic stress $\mathbb{T}_e$ in system \eqref{1.5'} can be simply determined such that
\begin{align}\label{1.8'}
\int_{\mathbb{R}^3} \frac{1}{\theta}(\mathbb{T}_e-\rho e_{\mathbb{F}} \mathbb{F}^T):\nabla {\bf u}\,d\mathbf{x}\ge0.
\end{align}
\end{Proposition}
\begin{proof}
Integrating \eqref{1.7'} over $\mathbb{R}^3$ by parts, we immediately obtain
\begin{align*}
\frac{d}{dt}\int_{\mathbb{R}^3}\rho S\,d\mathbf{x}&=\int_{\mathbb{R}^3}\left[\tfrac{\nu(\diver {\bf u})^2}{\theta}+\tfrac{2\mu\mathbb{D}({\bf u}):\mathbb{D}({\bf u})}{\theta}+\tfrac{\kappa|\nabla\theta|^2}{\theta^2}\right]\,d\mathbf{x}
+\int_{\mathbb{R}^3} \frac{1}{\theta}(\mathbb{T}_e-\rho e_{\sss\mathbb{F}} \mathbb{F}^T):\nabla {\bf u}\,d\mathbf{x}\\
&:=\triangle.
\end{align*}
The total entropy of the whole system is
\begin{align*}
\int_{\mathbb{R}^3}\rho S\,d\mathbf{x}.
\end{align*}
Then the second law of thermodynamics requires $\triangle\ge0$, which in turn is satisfied if $e$ and $\mathbb{T}_e$ satisfy \eqref{1.8'}.
\end{proof}

Let
\begin{align}\nonumber
\begin{cases}
e=c_v\theta+\frac12\alpha^2|\mathbb{F}|^2, \smallskip\\
\mathbb{T}_e =\alpha^2\rho \mathbb{F}\mathbb{F}^T+ g(\theta)\mathbb{I},
\end{cases}
\end{align}
where $c_v>0$ is the specific heat capacity and $\alpha>0$ is the speed of propagation of shear waves, and the function $g(\theta)$ is to be undermined so that the inequality \eqref{1.8'} is satisfied. However, in this paper, we only consider the simple linear case $g(\theta) = \beta\theta$ with the parameter $\beta\in\mathbb{R}$ characterizing the effect of temperature on the elastic stress, that is,
\begin{align}\label{1.9'}
\begin{cases}
e=c_v\theta+\frac12\alpha^2|\mathbb{F}|^2, \smallskip\\
\mathbb{T}_e =\alpha^2\rho \mathbb{F}\mathbb{F}^T+\beta\theta\mathbb{I}.
\end{cases}
\end{align}
It is easy to check that the inequality \eqref{1.8'} holds from \eqref{1.9'}.

\begin{Remark}
To facilitate the exploration of the interaction between temperature and elasticity in what follows, we adopt the simplifying assumptions given in \eqref{1.9'}. A more general treatment of the internal energy and elastic stress is left for future investigation.
\end{Remark}

Finally, we deduce from \eqref{1.9'} that the system \eqref{1.5'} in the non-isothermal form reads: for $({\bf x}, t)\in \mathbb{R}^3 \times \mathbb{R}^+$,
\begin{align}\label{1eq}
\begin{cases}
\rho_t+\diver(\rho {\bf u})=0,\\
(\rho {\bf u})_t+\diver(\rho {\bf u}\otimes {\bf u})+\nabla P
-\beta\nabla\theta=\mu\Delta {\bf u}+(\mu+\nu)\nabla\diver {\bf u}+\alpha^2\diver(\rho \mathbb{F}\mathbb{F}^T),\\
c_v \rho (\theta_t+{\bf u}\cdot\nabla\theta)+(P-\beta\theta)\diver {\bf u}=\nu(\diver {\bf u})^2+2\mu\mathbb{D}({\bf u}):\mathbb{D}({\bf u})+\kappa\Delta\theta,\\
\mathbb{F}_t+{\bf u}\cdot \nabla\mathbb{F}=\nabla {\bf u}\mathbb{F},
\end{cases}
\end{align}
which satisfies the first and second laws of thermodynamics.

In this paper, we focus on the Cauchy problem of system \eqref{1eq} with the initial data and far-field behaviors
\begin{equation}\label{1id}
\begin{cases}
(\rho, {\bf u}, \theta, \mathbb{F})({\bf x},0) = (\rho_{0}, {\bf u}_{0}, \theta_0, \mathbb{F}_0)({\bf x}), & {\bf x}\in \mathbb{R}^3,\\
(\rho, {\bf u}, \theta, \mathbb{F})({\bf x},t) \rightarrow (\bar\rho, {\bf 0}, \bar\theta, \mathbb{I}), & \mbox{as}\quad |{\bf x}|\rightarrow \infty,\ t>0,
\end{cases}
\end{equation}
where $\bar\rho>0$ and $\bar\theta>0$. We assume that the pressure $P=P(\rho,\theta)$ is a suitably smooth function of $\rho$ and $\theta$.
Moreover, we assume that
\begin{align}\label{id-f}
\begin{cases}
\diver (\rho_0\mathbb{F}_0^T) = {\bf 0}, \smallskip\\
\mathbb{F}_0^{lk}\nabla_l\mathbb{F}_0^{ij} = \mathbb{F}_0^{lj}\nabla_l\mathbb{F}_0^{ik}.
\end{cases}
\end{align}
The initial condition
\begin{equation}\label{id-f2}
  \rho_0 \det \mathbb{F}_0 = \bar\rho
 \end{equation}
is also commonly imposed (see, e.g., \cite{QZ}). It is also well-known that the conditions \eqref{id-f}--\eqref{id-f2} are preserved by the isothermal viscoelastic flows; see \cite{HW2, QZ, HZ, HZ2}. The same conclusions hold for viscoelastic heat-conducting flows by the same arguments, and details can be found in Appendix A.

\subsection{Main Results} First we introduce some notations and conventions used throughout this paper. We denote the gradient operator $\nabla=(\partial_{x_1},\partial_{x_2},\partial_{x_3})^T$ and $\nabla_j:=\partial_{x_j}$ $(j=1,2,3)$. We employ $H^m(\mathbb{R}^3)$ to denote the usual Sobolev spaces with norm $\|\cdot \|_m$ for $m\geq 1$ and $L^p(\mathbb{R}^3)$ to denote the usual Lebesgue spaces with norm $\|\cdot\|_{L^p}$ for $1\le p \le \infty$, respectively. We employ the notation $A \lesssim B $ to represent that $A \le CB$ for a universal positive constant $C$ depending only on the physical parameters, i.e, $c_v$, $\mu$, $\nu$, $\kappa$, $\alpha$, $\beta$, $\bar\rho$, and $\bar\theta$; $c_i$, $C_j$ and $K_l$ $(i, j, l \in \mathbb{Z}^+)$ also denote certain positive constants relying on the physical parameters. We denote the Frobenius inner product of two matrices $\mathbb{A},\ \mathbb{B}\in \mathbb{R}^{3\times 3}$ by $\mathbb{A}:\mathbb{B}:=\sum_{i,j=1}^3\mathbb{A}^{ij}\mathbb{B}^{ij}$. Particularly, $|\mathbb{A}|^2=\mathbb{A}:\mathbb{A}$. We also denote the inner product in $L^2(\mathbb{R}^3)$ by $\langle \cdot, \cdot \rangle$. When multiplying an equation $(*)$ by a function $f$ and then integrating over $\mathbb{R}^3$, we use $\langle (*), f \rangle$ for convenience. We define the operator $\Lambda^s$ by $\Lambda^sf := \mathcal{F}^{-1}[|{\bm\xi}|^s\widehat{f}]$, $s\in \mathbb{R}$, where $\widehat{f} = \mathcal{F}[f]$ is the Fourier transform of $f$ and $\mathcal{F}^{-1}[\cdot]$ is the inverse Fourier transform.

Let $\psi\in C_0^\infty(\mathbb{R}_{\bm\xi}^3)$ be a radial function
such that $0\le \psi\le 1$, $\psi(\bm\xi)=1$ when $|\bm\xi|\leq {\eta_0}/{2}$, and $\psi(\bm\xi)=0$ when $|\bm\xi|\geq\eta_0$, where $0<\eta_0<1$ is a sufficiently small constant depending only on the parameters of the problem. Set $\psi_L(\bm\xi):=\psi(\bm\xi)$, $\psi_H(\bm\xi):= \psi({\bm\xi}/{|\bm\xi|^2})$ for $ \bm\xi\neq 0$ with $\psi_H(\bm 0):= 0$, and $\psi_M(\bm\xi):=1-\psi_L(\bm\xi)-\psi_H(\bm\xi)$.
We define the low-, medium-, and high-frequency parts of $f$,
respectively, by
\begin{equation}\label{f-L}
f^L=\mathcal{F}^{-1}
\left[\psi_L(\bm\xi)\widehat f(\bm\xi)\right],
\end{equation}
\begin{equation}\label{f-M}
f^M=\mathcal{F}^{-1}
\left[\psi_M(\bm\xi)\widehat f(\bm\xi)\right],
\end{equation}
and
\begin{equation}\label{f-H}
f^H=\mathcal{F}^{-1}
\left[\psi_H(\bm\xi)\widehat f(\bm\xi)\right].
\end{equation}
Then
\[
f=f^L+f^M+f^H
\]
whenever the Fourier transform of $f$ is well-defined. Sometimes we use $f^{L+M}$ to denote $f^L+f^M$, and similarly for other combinations.

Before stating our main results, we denote three constants
$$\bar{P} := P(\bar\rho, \bar\theta), \quad \bar{P_\rho'} := P'_\rho(\bar\rho, \bar\theta) \quad \mbox{and} \quad \bar{P_\theta'} := P'_\theta(\bar\rho, \bar\theta),
$$
and introduce the following linear system coming from \eqref{1eq}:
\begin{equation}\label{eq-li}
 \left\{\begin{array}{lll}
  \rho_t + \bar\rho\diver  {\bf u}
  = 0, \smallskip
  \\
  {\bf u}_t + \frac{\bar{P_\rho'}}{\bar\rho} \nabla\rho + \frac{\bar{P_\theta'} - \beta}{\bar\rho}\nabla\theta -\frac\mu{\bar\rho}\Delta{\bf u}-\frac{\mu+\nu}{\bar\rho}\nabla\diver {\bf u} -\alpha^2\diver \mathbb{F}={\bf 0},\smallskip
  \\
  \theta_t +\frac{\bar{P} - \beta\bar\theta}{c_v\bar\rho} \diver {\bf u} -\frac{\kappa}{c_v\bar\rho}\Delta\theta= 0,\smallskip
  \\
  \mathbb{F}_t - \nabla {\bf u} = 0\mathbb{I},
 \end{array}\right.
\end{equation}
where noting that $(\bar\rho, {\bf 0}, \bar\theta, \mathbb{I})$ with $\bar\rho, \bar\theta >0$ is a steady-state solution of the system \eqref{1eq}.

Define
\begin{equation}\label{SC}
 S_c = \frac{(c_v(2\mu +\nu) +\kappa)(\bar{P_\theta'} - \beta)(\bar{P} - \beta\bar\theta)}{c_v^2(2\mu +\nu) \bar\rho^2(\bar{P_\rho'} +\alpha^2)}.
\end{equation}
Here $S_c$ is a dimensionless critical number depending only on the coefficients from the model. In fact, we have
\begin{align*}
S_c=\big(1+\frac{1}{\mbox{Pr}}\big)\ \mbox{Ec}\ \mbox{Eu},
\end{align*}
where $\mbox{Pr}=\tfrac{c_v(2\mu +\nu)}{\kappa}$, $\mbox{Ec}=\tfrac{\bar{P_\theta'}-\beta}{c_v\bar\rho}$, and
$\mbox{Eu}=\tfrac{\bar{P}-\beta\bar\theta}{\bar\rho(\bar{P_\rho'} +\alpha^2)}$ stand for Prandtl number, Eckert number, and Euler number, respectively; see \cite{DG,P} for more physical details. Then we give the following criteria for the stability and instability of the equilibrium state of the linear system \eqref{eq-li}:

(1) If $\bar{P_\rho'} +\alpha^2> 0$ and $S_c\geq -1$, then the solutions to the linear system \eqref{eq-li} enjoy some stability estimates;

(2) If $\bar{P_\rho'} +\alpha^2> 0$ and $S_c< -1$, then the equilibrium state of the linear system \eqref{eq-li} is unstable. More precisely, for appropriately chosen initial data, the linear system admits a unique global classical solution; however, the perturbation of this solution grows exponentially in time.

Our first result is stated in the following theorem.
\begin{theorem}\label{1mainth} \textbf{(Global solutions)}
 Let $\bar{P_\rho'} +\alpha^2> 0$ and $S_c > -1$. Assume that $(\rho_{0}-\bar\rho, {\bf u}_0, \theta_0 - \bar\theta, \mathbb{F}_0 - \mathbb{I}) \in H^3(\mathbb{R}^3)$ satisfying \eqref{id-f} and
  \begin{equation}\label{id-delta0}
  C_0
  := \|(\rho_{0}-\bar\rho, {\bf u}_0, \theta_0 - \bar\theta, \mathbb{F}_0 - \mathbb{I})\|_3
  \le \varepsilon_0
 \end{equation}
 for some small constant $\varepsilon_0 > 0$. Then the Cauchy problem \eqref{1eq}--\eqref{1id} admits a unique global classical solution $(\rho, {\bf u}, \theta, \mathbb{F})$ satisfying that for any $t\geq 0$,
 \begin{equation}\nonumber
  \|(\rho-\bar\rho, {\bf u}, \theta- \bar\theta, \mathbb{F}- \mathbb{I})\|_3^2
  + \int_0^t \big(\|\nabla(\rho, \mathbb{F})(\tau)\|_2^2
  + \|\nabla ({\bf u}, \theta)(\tau)\|_3^2 \big)\,d\tau
  \le CC_0^2.
 \end{equation}
 \textbf{(Optimal decay rates)}
 Under the assumptions stated above, if further $(\rho_{0}-\bar\rho, {\bf u}_0, \theta_0 - \bar\theta, \mathbb{F}_0 - \mathbb{I}) \in L^1(\mathbb{R}^3)$, then for all $t\geq 0$ and $0\le k\le 3$,
 \begin{equation}\nonumber
  \|\nabla^k(\rho -\bar\rho, {\bf u}, \theta - \bar\theta, \mathbb{F} - \mathbb{I})\|_{L^2}
  \le C(C_0, K_0)(1+t)^{-\frac34 -\frac k2}
 \end{equation}
  with $K_0:= \|(\rho_{0}-\bar\rho, {\bf u}_0, \theta_0 - \bar\theta, \mathbb{F}_0 - \mathbb{I})\|_{L^1}$.
\end{theorem}

\begin{Remark}
(i) The stability criteria that $\bar{P_\rho'} +\alpha^2>0$ and $S_c > -1$ in Theorem \ref{1mainth} are appropriate for many kinds of gases, such as the ideal gas \eqref{ideal-gas}, which implies
\begin{equation}\nonumber
 S_c = \frac{(c_v(2\mu +\nu) +\kappa)\bar\theta(R\bar\rho - \beta)^2}{c_v^2(2\mu +\nu) \bar\rho^2(R\bar\theta +\alpha^2)} \geq0 > -1.
 \end{equation}

(ii) From \eqref{SC}, if $|\beta|$ is larger than some critical value, we can conclude that $S_c$ is always positive. This indicates the stabilizing effect of temperature on the viscoelastic flows under the simple setting \eqref{1.9'}, which is not expected for isothermal viscoelastic models.

(iii) For $S_c=-1$, a spectral analysis of the low-frequency eigenvalues of the linear system \eqref{eq-li} reveals that the eigenvalue structure \eqref{S=0-low-eigen} implies a loss of dissipation for $\nabla \rho$ or $\nabla\theta$ in the viscoelastic heat-conducting system \eqref{1eq}--\eqref{1id}. Consequently, additional assumptions on the low-frequency modes of the initial data are necessary to obtain a priori estimates within a standard $H^m$ framework. We will consider the case $S_c=-1$ in future work.
\end{Remark}

By setting $\mathbb{F} = \mathbb{I}$ and $\alpha=\beta =0$ in \eqref{1eq}, the problem \eqref{1eq}--\eqref{1id} reduces to the Cauchy problem of the full compressible Navier--Stokes equations:
\begin{align}\label{1eq-NSE}
\begin{cases}
\rho_t+\diver(\rho {\bf u})=0,\\
(\rho {\bf u})_t+\diver(\rho {\bf u}\otimes {\bf u})+\nabla P
=\mu\Delta {\bf u}+(\mu+\nu)\nabla\diver {\bf u},\\
c_v \rho (\theta_t+{\bf u}\cdot\nabla\theta)+P\diver {\bf u}=\nu(\diver {\bf u})^2+2\mu\mathbb{D}({\bf u}):\mathbb{D}({\bf u})+\kappa\Delta\theta,\\
 (\rho, {\bf u}, \theta)({\bf x},0) = (\rho_{0}, {\bf u}_{0}, \theta_0)({\bf x}),\\
(\rho, {\bf u}, \theta)({\bf x},t) \rightarrow (\bar\rho, {\bf 0}, \bar\theta),\quad \mbox{as}\quad |{\bf x}|\rightarrow \infty,\ t>0,
\end{cases}
\end{align}
As a direct consequence of Theorem \ref{1mainth}, we obtain the following result:
\begin{Corollary}\label{co1.1}
Assume that
\begin{equation}\label{SC-NSE}
 \bar{P_\rho'} > 0, \quad S_c = \frac{(c_v(2\mu +\nu) +\kappa)\bar{P_\theta'}\bar{P}}{c_v^2(2\mu +\nu) \bar\rho^2\bar{P_\rho'} } >-1.
 \end{equation}
If the initial data $(\rho_{0}, {\bf u}_{0}, \theta_0)({\bf x})$ is sufficiently close to the equilibrium $(\bar\rho, {\bf 0}, \bar\theta)$, then the Cauchy problem of the full compressible Navier--Stokes equations \eqref{1eq-NSE} admits a unique global solution $(\rho, {\bf u}, \theta)$.
 \end{Corollary}
\begin{Remark}
We note that for the full compressible Navier--Stokes equations in \eqref{1eq-NSE}, previous stability results (e.g., \cite{MN}) required the pressure to be monotonically increasing. Condition \eqref{SC-NSE} shows that this monotonicity assumption is naturally satisfied within the present framework. Moreover, our result allows the pressure to be non-monotone with respect to temperature within a certain range.
\end{Remark}

The instability of the linear system \eqref{eq-li} and the nonlinear system \eqref{1eq} can be described as follows.

\begin{theorem}\label{2mainth} \textbf{(Linear instability)}
Let $\bar{P_\rho'} +\alpha^2> 0$ and $S_c < -1$. Then the steady state $(\bar\rho, {\bf 0}, \bar\theta, \mathbb{I})$ of the linear system \eqref{eq-li} is unstable. That is, for any $\bar\Theta \in \left(0, \tfrac\Theta2\right]$ with some constant $\Theta$ depending on the physical parameters, there exists a unique global solution $(\rho^l, {\bf u}^l, \theta^l, \mathbb{F}^l)$ to the linear system \eqref{eq-li} with some initial data $(\widetilde{\rho}_0, \widetilde{{\bf u}}_0, \widetilde{\theta}_0, \widetilde{\mathbb{F}}_0)$ depending on $\bar\Theta$ and satisfying \eqref{id-f} and
 \begin{equation}\nonumber
  \|\widetilde{\rho}_0 - \bar\rho\|_{L^2}\cdot\|\widetilde{{\bf u}}_0 \|_{L^2}\cdot\|\widetilde{\theta}_0 - \bar\theta\|_{L^2} \geq \|\widetilde{\rho}_0 - \bar\rho\|_{L^2(S)}\cdot\|\widetilde{\bf u}_0 \|_{L^2(S)}\cdot\|\widetilde{\theta}_0 - \bar\theta\|_{L^2(S)} >0
 \end{equation}
 with some set $S \subset \mathbb{R}^3$ also depending on $\bar\Theta$, however, the solution $(\rho^l, {\bf u}^l, \theta^l, \mathbb{F}^l)$ satisfies for all $t\geq0$,
 \begin{equation}\label{growth-511}
 \left\{\begin{array}{lll}
  e^{(\Theta-\bar{\Theta})t}\|\widetilde{\rho}_0 - \bar\rho\|_{L^2(S)} \le \|\rho^l - \bar\rho\|_{L^2}
  \le e^{\Theta t}\|\widetilde{\rho}_0 - \bar\rho\|_{L^2} , \vspace{1ex}
 \\
  e^{(\Theta-\bar{\Theta})t}\|\widetilde{\bf u}_0 \|_{L^2(S)} \le \|{\bf u}^l\|_{L^2}
  \le e^{\Theta t}\|\widetilde{\bf u}_0\|_{L^2} ,\vspace{1ex}
 \\
  e^{(\Theta-\bar{\Theta})t}\|\widetilde{\theta}_0 - \bar\theta\|_{L^2(S)} \le \|\theta^l - \bar\theta\|_{L^2}
  \le e^{\Theta t}\|\widetilde{\theta}_0 - \bar\theta\|_{L^2} .\vspace{1ex}
  \end{array}\right.
 \end{equation}
\end{theorem}

\begin{Corollary}\label{co1.2}
Assume that the initial data $(\widetilde{\rho}_0, \widetilde{{\bf u}}_0, \widetilde{\theta}_0, \widetilde{\mathbb{F}}_0)$ satisfy the assumptions in Theorem \ref{2mainth}. Then, for any $\bar{\delta} >0$, the linear system \eqref{eq-li} with initial data $(\bar{\delta}(\widetilde{\rho}_0 - \bar\rho) + \bar\rho, \bar{\delta}\widetilde{{\bf u}}_0, \bar{\delta}(\widetilde{\theta}_0 - \bar\theta) +\bar\theta, \bar{\delta}(\widetilde{\mathbb{F}}_0 - \mathbb{I}) +\mathbb{I})$ admits a unique global solution $(\rho^{l, \bar{\delta}}, {\bf u}^{l, \bar{\delta}}, \theta^{l, \bar{\delta}}, \mathbb{F}^{l, \bar{\delta}})$ satisfying  for all $t\geq0$,
 \begin{equation}\nonumber
 \left\{\begin{array}{lll}
  \bar{\delta}e^{(\Theta-\bar{\Theta})t}\|\widetilde{\rho}_0 - \bar\rho\|_{L^2(S)} \le \|\rho^{l, \bar{\delta}} - \bar\rho\|_{L^2}
  \le \bar{\delta}e^{\Theta t}\|\widetilde{\rho}_0 - \bar\rho\|_{L^2} , \vspace{1ex}
 \\
  \bar{\delta}e^{(\Theta-\bar{\Theta})t}\|\widetilde{\bf u}_0 \|_{L^2(S)} \le \|{\bf u}^{l, \bar{\delta}}\|_{L^2}
  \le \bar{\delta}e^{\Theta t}\|\widetilde{\bf u}_0\|_{L^2} ,\vspace{1ex}
 \\
  \bar{\delta}e^{(\Theta-\bar{\Theta})t}\|\widetilde{\theta}_0 - \bar\theta\|_{L^2(S)} \le \|\theta^{l, \bar{\delta}} - \bar\theta\|_{L^2}
  \le \bar{\delta}e^{\Theta t}\|\widetilde{\theta}_0 - \bar\theta\|_{L^2} .\vspace{1ex}
  \end{array}\right.
 \end{equation}
\end{Corollary}

\begin{Remark}
In fact, Corollary \ref{co1.2} implies that there exists $\varepsilon'>0$ such that, for any small $\delta'>0$, there exists a family of classical solutions $(\rho^{\delta'}, {\bf u}^{\delta'}, \theta^{\delta'}, \mathbb{F}^{\delta'})$ to the linear system \eqref{eq-li} such that
\begin{align*}
\|(\rho_{0}^{\delta'}-\bar\rho, {\bf u}_0^{\delta'}, \theta_0^{\delta'} - \bar\theta, \mathbb{F}_0^{\delta'} - \mathbb{I})\|_{3}
  \le \delta'
\end{align*}
but for some $T^{\delta'}>0$ large enough,
\begin{align*}
 \sup_{0\le t\le T^{\delta'}}\|(\rho^{\delta'} - \bar\rho,{\bf u}^{\delta'},\theta^{\delta'} - \bar\theta)\|_{L^2}\ge\varepsilon'.
\end{align*}
\end{Remark}

\begin{theorem}\label{3mainth} \textbf{(Nonlinear instability)}
Let $\bar{P_\rho'} +\alpha^2> 0$ and $S_c < -1$. Then the steady state $(\bar\rho, {\bf 0}, \bar\theta, \mathbb{I})$ of the nonlinear system \eqref{1eq} is unstable. That is, there exist positive constants $\delta_0$, $\epsilon_0$ and $\widetilde{c}$ such that for any $\delta \in (0, \delta_0)$ and for the initial data $(\rho_0, {\bf u}_0, \theta_0, \mathbb{F}_0)$ satisfying
\begin{equation}\nonumber
(\rho_0 - \bar\rho, {\bf u}_0, \theta_0 - \bar\theta, \mathbb{F}_0 - \mathbb{I})= \delta (\widetilde{\rho}_0 - \bar\rho, \widetilde{\bf u}_0, \widetilde{\theta}_0 - \bar\theta, \widetilde{\mathbb{F}}_0 - \mathbb{I} ),
\end{equation}
where $(\widetilde{\rho}_0, \widetilde{\bf u}_0, \widetilde{\theta}_0, \widetilde{\mathbb{F}}_0 )$ are defined in Theorem \ref{2mainth} (note that the parameter $\bar\Theta$ may depend on $\delta$), there exists a unique strong solution $(\rho, {\bf u}, \theta, \mathbb{F})$ of the nonlinear problem \eqref{1eq}--\eqref{1id} for which
\begin{equation}\nonumber
  \|\rho(T^\delta) - \bar\rho\|_{L^2}, \|{\bf u}(T^\delta)\|_{L^2}, \|\theta(T^\delta)- \bar\theta\|_{L^2} \geq \epsilon_0
\end{equation}
holds at some escape time
\begin{equation}\nonumber
T^\delta := \tfrac 1\Theta \ln\frac{\epsilon_0}{\widetilde{c}\delta} \in (0, T^{max}),
\end{equation}
where $T^{max}$ denotes the maximal time of existence of the solution $(\rho, {\bf u}, \theta, \mathbb{F})$.
\end{theorem}
\begin{Remark}
The result stated in Theorem \ref{3mainth} shows that no matter how small a smooth initial perturbation is, the steady state $(\bar\rho, {\bf 0}, \bar\theta, \mathbb{I})$ of the nonlinear system \eqref{1eq} remains unstable. Moreover, the instability occurs before any possible blowup of the solutions.
\end{Remark}

\subsection{Main Ideas, Difficulties and Strategies}

\

The compressible and elastic effects play different but closely
coupled roles in the stability of viscoelastic flows. Compared with
the incompressible setting, compressibility introduces the density
and temperature as additional dynamic variables, leading to a more
intricate coupling among the pressure, viscous dissipation, and
elastic stress. In particular, the interaction between temperature
and elasticity gives rise to the critical stability condition
characterized by $S_c$ defined in \eqref{SC}. This motivates our study of the stability and
instability of the full compressible viscoelastic heat-conducting
system.

To reveal our ideas for proposing the stability criteria, it is crucial to analyze the semigroup of the linear system \eqref{eq-li}.

Set $\mathbb{F} = ({\bf F}^1, {\bf F}^2, {\bf F}^3)^T$ with ${\bf F}^k(k=1,2,3)$ as row vectors. Then we rewrite the system \eqref{eq-li} as the following matrix form:
\begin{equation}\label{eq-li-W}
 \left\{\begin{array}{lll}
  {\bf W}_t + \mathbb{L}{\bf W}
  = {\bf 0}, \smallskip \\
  {\bf W}({\bf x},0) = {\bf W}_0({\bf x})
 \end{array}\right.
\end{equation}
with the column vector ${\bf W} = (\rho, {\bf u}^T, \theta, {\bf F}^1, {\bf F}^2, {\bf F}^3)^T$ and the linear differential operator matrix
\begin{equation}\label{op-ma}
 \mathbb{L} = \left[\begin{array}{ccccccccc}
 0
 &   -\bar\rho\nabla^T
 & 0 &{\bf 0}^T &{\bf 0}^T  &{\bf 0}^T \smallskip
 \\
 -\frac{\bar{P_\rho'}}{\bar\rho}\nabla
 & \frac{\mu}{\bar\rho}\mathbb{I}\Delta + \frac{\mu +\nu}{\bar\rho}\nabla\nabla^T
 & -\frac{\bar{P_\theta'} - \beta}{\bar\rho}\nabla &\alpha^2{\bf e}_1\nabla^T  &\alpha^2{\bf e}_2 \nabla^T &\alpha^2{\bf e}_3 \nabla^T\smallskip
 \\
  0
  & -\frac{\bar{P} - \beta\bar\theta}{c_v\bar\rho}\nabla^T
  & \frac\kappa{c_v\bar\rho}\Delta &{\bf 0}^T  &{\bf 0}^T &{\bf 0}^T\smallskip
  \\
  {\bf 0} & ({\bf e}_1 \nabla^T)^T &{\bf 0} & 0\mathbb{I} &0\mathbb{I} &0\mathbb{I} \smallskip
  \\
  {\bf 0} & ({\bf e}_2 \nabla^T)^T &{\bf 0} & 0\mathbb{I} &0\mathbb{I} &0\mathbb{I} \smallskip
  \\
  {\bf 0} & ({\bf e}_3 \nabla^T)^T &{\bf 0} & 0\mathbb{I} &0\mathbb{I} &0\mathbb{I} \smallskip
 \end{array}\right],
\end{equation}
where $\{{\bf e}_i\}_{i=1}^3$ is the canonical basis of $\mathbb{R}^3$ (with each ${\bf e}_i$ a column vector).

If the pressure function satisfies the state equation \eqref{ideal-gas} of the ideal gas, then we have
\begin{equation}\label{P-goodcondition}
\bar{P_\rho'} > 0 \quad \mbox{and} \quad (\bar{P_\theta'} - \beta)(\bar{P} - \beta\bar\theta) > 0.
\end{equation}
Hence, after multiplying the equation \eqref{eq-li-W}$_1$ by the positive definite matrix (due to \eqref{P-goodcondition})
\begin{equation}\nonumber
 \mathbb{A}^0 = \left[\begin{array}{ccccccccc}
 \frac{\bar{P_\rho'}}{\bar\rho}
 &
 &  &  &   &  \smallskip
 \\
 & \bar\rho\mathbb{I}
 &  &  &   & \smallskip
 \\
  &
  & \frac{c_v\bar\rho(\bar{P_\theta'} - \beta)}{\bar{P} - \beta\bar\theta} &  &   & \smallskip
  \\
 &  &   &  \alpha^2\bar\rho\mathbb{I} &  &   \smallskip
  \\
 &  &   & &   \alpha^2\bar\rho \mathbb{I}&   \smallskip
  \\
 &  &   & &  &  \alpha^2\bar\rho\mathbb{I}   \smallskip
 \end{array}\right],
\end{equation}
the system \eqref{eq-li-W} can be transformed into a symmetric hyperbolic--parabolic system. As is well known, Shizuta and Kawashima \cite{SK} first proposed the [SK] stability condition for symmetric hyperbolic--parabolic systems to guarantee the decay of the solutions. Moreover, under the assumption \eqref{P-goodcondition}, by the delicate spectral analysis of the Fourier transform of the operator matrix $\mathbb{L}$ (see Subsection 2.2 for details), one can show that there exists a positive constant $c_0$ such that for any $\bm\xi\in\mathbb{R}^3$, the real parts of all eigenvalues $\lambda(|\bm\xi|)$ of the Fourier transform of $\mathbb{L}$ satisfy
\begin{equation}\label{sk-condition2}
{\rm Re}[\lambda(|\bm\xi|)] \le - \frac{c_0|\bm\xi|^2}{ 1+ |\bm\xi|^2},
\end{equation}
which is one of the equivalent conditions for the strict dissipativity of the system proposed in \cite{SK}. However, we are more interested in the stability properties under general assumptions on the pressure that include \eqref{P-goodcondition} as a special case.

Noting that there are fourteen equations in \eqref{eq-li-W}, it is hard to calculate the eigenvalues of the Fourier transform of the operator matrix  \eqref{op-ma}. Our strategy is to employ the Helmholtz decomposition on the velocity ${\bf u}$. To be exact, let $d=\Lambda^{-1}\diver{\bf u}$ be the ``compressible part" of ${\bf u}$ and $\mathbb{C}=\Lambda^{-1}\cur{\bf u}$ (with $\cur{\bf z} := \nabla {\bf z} -(\nabla{\bf z})^T$) be the ``incompressible part" of ${\bf u}$. Then, due to \eqref{re-varrho-E} and \eqref{eq-E-ellip1}, we can decouple the system \eqref{eq-li-W} into the following ten hyperbolic--parabolic systems:
\begin{equation}\label{5eq-semigp-A-bar-U}
 \left\{\begin{array}{lll}
  {\bf \widetilde{U}}_t = \mathbb{A}{\bf \widetilde{U}},
  \\
  {\bf \widetilde{U}}|_{t=0} = {\bf \widetilde{U}}_0 = (\rho_0, d_{0}, \theta_0)^T,
 \end{array}\right.
\end{equation}
where ${\bf \widetilde{U}} = (\rho, d, \theta)^T$ and the differential operator $\mathbb{A}$ is given by
\begin{equation}\label{de-A}
\mathbb{A} = \left[\begin{array}{cccc}
 0
 &   -\bar\rho\Lambda
 & 0 \smallskip
 \\
 \frac{\bar{P_\rho'} +\alpha^2}{\bar\rho}\Lambda
 & \frac{2\mu +\nu}{\bar\rho}\Delta
 & \frac{\bar{P_\theta'} - \beta}{\bar\rho}\Lambda \smallskip
 \\
  0
  & -\frac{\bar{P} - \beta\bar\theta}{c_v\bar\rho}\Lambda
  & \frac\kappa{c_v\bar\rho}\Delta
 \end{array}\right],
\end{equation}
and
\begin{equation}\label{5eq-semigp-B-bar-V}
 \left\{\begin{array}{lll}
  {\bf \widetilde{V}}_t = \mathbb{B}{\bf \widetilde{V}},
  \\
  {\bf \widetilde{V}}|_{t=0} = {\bf \widetilde{V}}_0 = (\mathbb{C}_{0}, \mathbb{F}_0^T - \mathbb{F}_0)^T,
 \end{array}\right.
\end{equation}
where ${\bf \widetilde{V}}^{ij} = (\mathbb{C}^{ij}, \mathbb{F}^{ji} - \mathbb{F}^{ij})^T(i,j=1,2,3)$, and here we use ${\bf \widetilde{V}}, {\bf \widetilde{V}}_0, \mathbb{C}_{0}, \mathbb{F}_0^T - \mathbb{F}_0$ to replace ${\bf \widetilde{V}}^{ij}, {\bf \widetilde{V}}_0^{ij}, \mathbb{C}_{0}^{ij}, \mathbb{F}_0^{ji} - \mathbb{F}_0^{ij}$, respectively, for the sake of simplicity. And the differential operator $\mathbb{B}$ is given by
\begin{equation}\label{de-B}
\mathbb{B} = \left[\begin{array}{cccc}
 \frac\mu{\bar\rho}\Delta
 & \alpha^2\Lambda
 \\
 -\Lambda
 & 0
 \end{array}\right].
\end{equation}

The eigenvalues of the Fourier transform of the matrix $\mathbb{B} $ can be directly calculated and are found to satisfy \eqref{sk-condition2}. Moreover, through detailed computations, we note that the system can be stable only if $\bar{P_\rho'} +\alpha^2> 0$. Otherwise, the linear system may degenerate, or the solution may grow in time. What is even more noteworthy is that the eigenvalues of the Fourier transform of the matrix $\mathbb{A}$ also satisfy \eqref{sk-condition2} only when $\bar{P_\rho'} +\alpha^2> 0$ and $S_c> -1$, where the critical number $S_c$ is defined in \eqref{SC}. In this case, the solutions to the linear system \eqref{5eq-semigp-A-bar-U} enjoy time decay estimates. When $\bar{P_\rho'} +\alpha^2> 0$ and $S_c = -1$, the eigenvalues do not satisfy \eqref{sk-condition2}, but the solutions to the linear system \eqref{5eq-semigp-A-bar-U} still enjoy some lower time decay estimates. When $\bar{P_\rho'} +\alpha^2> 0$ and $S_c < -1$, the maximum of the real parts of the eigenvalues becomes positive and remains positive in a neighborhood of a maximizing frequency, yielding exponentially growing solutions to the linear system \eqref{5eq-semigp-A-bar-U}. This spectral property provides the basis for the instability analysis developed below.

We are now in a position to sketch the main ideas in the proof of Theorem 1.1 and explain the main difficulties and strategies in the stability analysis. The global solution can be proved using standard arguments based on local existence and a priori estimates. If the pressure satisfies \eqref{P-goodcondition}, which implies $S_c > 0$ (hence $S_c > -1$), then a priori estimates for the viscoelastic system can be obtained by general energy estimates, such as those in \cite{MN} for the heat-conductive Newtonian fluid. Importantly, our stability analysis can be carried out under the more general condition
\begin{equation}\nonumber
\bar{P_\rho'} +\alpha^2 > 0, \quad (\bar{P_\theta'} - \beta)(\bar{P} - \beta\bar\theta) \le 0 \quad \text{and} \quad S_c > -1,
\end{equation}
which implies that the pressure does not necessarily increase monotonically in $\rho$ and $\theta$.

By using the Helmholtz decomposition of the velocity ${\bf u}$ again, we find that the usual assumption on the pressure that $\bar{P'_\rho} >0$ can be reduced to $\bar{P'_\rho} +\alpha^2>0$, where the contribution comes from the elastic stress. Actually, the main difficulty arises when $(\bar{P_\theta'} - \beta)(\bar{P} - \beta\bar\theta) <0$. Note that in \eqref{eq-li}$_2$ and \eqref{eq-li}$_3$, the coefficients of $\nabla\theta$ and $\diver{\bf u}$ have opposite signs. As a result, it is hard to deal with inner products like $\langle \diver {\bf u}, \theta -\bar\theta\rangle$ when performing energy estimates on the solutions and their derivatives. Moreover, the usual low- and high-frequency decomposition is not sufficient for the present problem, since the medium-frequency component cannot be treated by either the low-frequency argument or the high-frequency energy method. We list the difficulties and our methods as follows:
\begin{itemize}
\item In order to obtain energy estimates on the solutions, we take advantage of equations \eqref{1eq}$_1$ and  \eqref{1eq}$_3$ to eliminate the inner product $\langle \diver {\bf u}, \theta -\bar\theta\rangle$, at the price of having to handle a new inner product $\langle \nabla\rho, \nabla\theta\rangle$. To overcome this difficulty, we take a suitable linear combination of the basic energy estimates, with the coefficients chosen as in (3.29). A key point is that these coefficients can be chosen under the spectral stability condition $S_c > -1$, so that the corresponding energy and dissipation quadratic forms remain positive definite, even when the pressure is not increasing with respect to temperature.

\item For the low-frequency components of the highest-order derivatives of the solutions, as defined in \eqref{f-L}, we can use the relationship
\begin{align*}
\qquad\|(\nabla^3(\rho, {\bf u}, \theta, \mathbb{F}))^L\|_{L^2}&\le \eta_0^3\|((\rho-\bar{\rho})^L, {\bf u}^L, (\theta - \bar\theta)^L, (\mathbb{F} - \mathbb{I})^L)\|_{L^2}
\le\|(\rho-\bar{\rho}, {\bf u}, \theta - \bar\theta, \mathbb{F} - \mathbb{I})\|_{L^2},
\end{align*}
and then consequently obtain the energy and dissipation estimates, along with the estimates for the solutions themselves.

\item For the high-frequency components defined in \eqref{f-H}, the main difficulty lies in dealing with inner products such as $\langle \nabla^k f^H, \nabla^{k+1} g^H \rangle$ for $k=2,3$. Owing to the properties of the high frequency, we can close the estimate by using the following key inequalities
\begin{align*}
 |\langle\nabla^kf^H, \nabla^{k+1}g^H\rangle|&\le \|\nabla^kf^H\|_{L^2}\|\nabla^{k+1}g^H\|_{L^2}\\
 &\le \eta_0 \|\nabla^{k+1}f^H\|_{L^2}\|\nabla^{k+1}g^H\|_{L^2}\\
 &\le \eta_0(\|\nabla^{k+1}f^H\|_{L^2}^2 +\|\nabla^{k+1}g^H\|_{L^2}^2),
\end{align*}
together with the smallness of $\eta_0>0$.

 \item For the medium-frequency components defined in \eqref{f-M}, the relationship $\eta_0\|f^M\|_{L^2}\lesssim \|\nabla f^M\|_{L^2}\lesssim\eta_0^{-1}\|f^M\|_{L^2}$ indicates that neither of the above methods is applicable. From the spectral analysis on the linear system, we note that the medium frequencies of the solutions decay exponentially in time, which implies that the medium frequencies may enjoy stronger stability estimates. Therefore, by making use of the time decay estimates on the solutions, we are ultimately able to obtain the desired estimates.
\end{itemize}
The above estimates are finally closed through a bootstrap argument. More precisely, the basic energy estimate in Lemma \ref{es-stab-low-order-en} leaves some highest-order medium- and high-frequency terms. The high-frequency terms are controlled by Lemma \ref{es-stab--high-order-en}, while Lemma \ref{es-stab--medium-order-en} reduces the medium-frequency terms to a time convolution involving the highest-order derivatives of the whole solution. We then derive the decay estimate in Lemma \ref{es-stab-low-order-en-mid} and substitute it into the medium-frequency estimate to obtain Lemma \ref{es-stab--medium-order-en-L2}. Combining these estimates with suitable weights, and choosing first $\eta_0>0$ and then the a priori bound $\varepsilon$ sufficiently small, we can absorb the remaining terms and close the energy estimates in Proposition \ref{priori1}.

With the help of the closed energy estimates and the refined spectral analysis, we further establish the optimal decay rates for the solution and its derivatives up to the third order by applying the low-, medium-, and high-frequency decomposition to the nonlinear system.

We next turn to the instability results, Theorems 1.2 and 1.3. The proof is based on the construction of growing modes for the linearized system and their extension to the nonlinear problem. If $\bar{P_\rho'} +\alpha^2> 0$ and $S_c<-1$, then the maximum of the real parts of the eigenvalues coming from the linear system would be strictly positive in some neighborhood of the maximal point. This implies that the steady state of the linear system may be unstable. The key point lies in constructing appropriate initial data for the linear system \eqref{eq-li}. Motivated by the ideas in \cite{GS, GT} and the references cited therein, we first construct the specific $(\rho_0, d_0, \theta_0)$ as the initial data for the linear system \eqref{5eq-semigp-A-bar-U}. Note that the initial data $(\rho_0, d_0, \theta_0)$ belong to $H^3$ and depend on the maximum real part of the eigenvalue and other physical parameters of the problem. Based on the expression of $\rho_0$ constructed above, we also construct the initial datum $\mathbb{F}_0$ for the deformation gradient, which satisfies the compatibility conditions \eqref{id-f}$_2$ and \eqref{id-f2}. Subsequently, letting $(\rho_0, {\bf u}_0, \theta_0, \mathbb{F}_0) = (\rho_0, -\Lambda^{-1}\nabla d_0, \theta_0, \mathbb{F}_0)$, we obtain a unique global solution to the linear system \eqref{eq-li}. In particular, the perturbation of the solution grows exponentially in time, and the lower bound of the growth rate is slightly less than the upper bound given in \eqref{growth-511}. This implies the instability of the linear system.

Furthermore, if we take $(\delta(\rho_0 - \bar\rho) + \bar\rho, \delta{\bf u}_0, \delta(\theta_0 -\bar\theta) +\bar\theta, \delta(\mathbb{F}_0 - \mathbb{I}) +\mathbb{I})$ as the initial data for the nonlinear system \eqref{1eq}--\eqref{1id}, where $(\rho_0, {\bf u}_0, \theta_0, \mathbb{F}_0)$ constructed above are the initial data for the linear system \eqref{eq-li}, then $(\delta(\rho_0 - \bar\rho), \delta{\bf u}_0, \delta(\theta_0 - \bar\theta), \delta(\mathbb{F}_0 - \mathbb{I}))$ also belong to $H^3$ and are small provided that $\delta$ is sufficiently small. Therefore, following the linear-to-nonlinear bootstrap strategy in \cite{GHS, GS, JT}, we combine Duhamel's principle and the exponential growth estimates for the linear solution with the nonlinear energy estimates to show that, at a suitable escape time, the $L^2$-norms of the density, velocity, and temperature perturbations of the nonlinear system \eqref{1eq}--\eqref{1id} are each bounded below by a fixed positive constant independent of $\delta$. This establishes the nonlinear instability of the system.

The rest of this article is organized as follows. In Section 2, we present a detailed spectral analysis of the linearized system. Section 3 is devoted to some useful energy estimates, which are used to prove stability and instability of the nonlinear system. In Section 4, we establish the global solution and the optimal decay rates of solutions, and then finish the proof of Theorem \ref{1mainth}. In Section 5, we show the linear instability, where we complete the proof of Theorem \ref{2mainth}. In Section 6, by utilizing Duhamel's principle and the analysis techniques, we prove Theorem \ref{3mainth}. We summarize some identities involving the deformation gradient in Appendix A and list some analytic tools in Appendix B, which are often used in the previous sections.

\section{Spectral Analysis}\label{Spectral}

In this section, we first linearize the compressible viscoelastic heat-conducting system \eqref{1eq}--\eqref{1id}. Then, by the Helmholtz decomposition of the velocity ${\bf u}$, we divide the linearized system into two hyperbolic--parabolic systems. In order to analyze the solution semigroup of the linear systems, we investigate the asymptotic expansions or the range of the eigenvalues and the projectors, and then obtain the $L^2$-estimates for the solutions to the linear system.

\subsection{Linearization} Take the linear transformation $\varrho = \rho -\bar\rho, {\bf u} = {\bf u} - {\bf 0}, \vartheta = \theta - \bar\theta,$ and $ \mathbb{E} = \mathbb{F} - \mathbb{I}$. Using the condition that $\diver (\rho\mathbb{F}^T)=0$ for all $t \geq 0$, the system \eqref{1eq}--\eqref{1id} becomes the following system
\begin{align}\label{3eq-lineari}
\begin{cases}
\varrho_t + \bar\rho\diver {\bf u}
  = N_1, \smallskip
 \\
  {\bf u}_t + \frac{\bar{P_\rho'}}{\bar\rho} \nabla\varrho +\frac{\bar{P_\theta'} - \beta}{\bar\rho} \nabla\vartheta
  - \frac{\mu}{\bar\rho}\Delta {\bf u} - \frac{\mu +\nu}{\bar\rho}\nabla\diver {\bf u} - \alpha^2 \diver \mathbb{E}
  = {\bf N}_2, \smallskip
  \\
  \vartheta_t +\frac{\bar{P} - \beta\bar\theta}{c_v\bar\rho}\diver {\bf u}
  - \frac{\kappa}{c_v\bar\rho}\Delta\vartheta
  = N_3, \smallskip
  \\
  \mathbb{E}_t - \nabla{\bf u}
  = \mathbb{N}_4, \smallskip
  \\
  (\varrho, {\bf u}, \vartheta, \mathbb{E})({\bf x},0)
  = (\rho_{0}- \bar\rho, {\bf u}_0, \theta_0 - \bar\theta, \mathbb{F}_0 - \mathbb{I})({\bf x})
  := (\varrho_0, {\bf u}_0, \vartheta_0, \mathbb{E}_0)({\bf x})
\end{cases}
\end{align}
with
 \begin{align}\nonumber
\begin{cases}
  N_1 = - \varrho\diver {\bf u} - {\bf u}\cdot\nabla\varrho, \smallskip
  \\
  {\bf N}_2 = -{\bf u}\cdot\nabla{\bf u} - \left(\frac{P_\rho'}{\rho}
  - \frac{\bar{P_\rho'}}{\bar\rho}\right) \nabla\varrho
  + \left(\beta\left(\frac{1}{\rho} - \frac{1}{\bar\rho}\right)-  \left(\frac{P_\theta'}{\rho} - \frac{\bar{P_\theta'}}{\bar\rho}\right)\right)\nabla\vartheta
  + \mu\left(\frac1\rho - \frac1{\bar\rho}\right)\Delta {\bf u} \smallskip
  \\
  \ \  \ \  \ \  \ \ +(\mu +\nu)\left(\frac1\rho - \frac1{\bar\rho}\right)\nabla\diver {\bf u} +\alpha^2\mathbb{E} : \nabla\mathbb{E}, \smallskip
  \\
  N_3 = -{\bf u}\cdot\nabla\vartheta
  + \left(\frac{\beta}{c_v}\left(\frac{\theta}{\rho}
  - \frac{\bar\theta}{\bar\rho}\right) - \frac{1}{c_v}\left(\frac{P}{\rho}
  - \frac{\bar{P}}{\bar\rho}\right)\right)\diver {\bf u}
  + \frac{\nu}{c_v\rho}|\diver {\bf u}|^2
  + \frac{2\mu}{c_v\rho}\mathbb{D}({\bf u}):\mathbb{D}({\bf u}) +\frac\kappa{c_v}\left(\frac1\rho - \frac1{\bar\rho}\right)\Delta\vartheta, \smallskip
  \\
  \mathbb{N}_4 = -{\bf u}\cdot\nabla\mathbb{E} +\nabla{\bf u}\mathbb{E}.
\end{cases}
\end{align}
Here we denote $\mathbb{E} : \nabla\mathbb{E} = (\mathbb{E}^{jk}\nabla_j\mathbb{E}^{1k}, \mathbb{E}^{jk}\nabla_j\mathbb{E}^{2k}, \mathbb{E}^{jk}\nabla_j\mathbb{E}^{3k})^T$.

As in the derivation of the systems \eqref{5eq-semigp-A-bar-U} and \eqref{5eq-semigp-B-bar-V}, we can divide the system \eqref{3eq-lineari} into the following two systems:
\begin{align}\label{4eq-com-d}
 \begin{cases}
  \varrho_t + \bar\rho\Lambda d = N_1, \smallskip
  \\
  d_t - \frac{\bar{P_\rho'} +\alpha^2}{\bar\rho}\Lambda \varrho
  - \frac{\bar{P_\theta'} - \beta}{\bar\rho}\Lambda\vartheta - \frac{2\mu +\nu}{\bar\rho}\Delta d
  = \Lambda^{-1}\diver {\bf N}_2
  - \frac{\alpha^2}{\bar\rho}\Lambda^{-1}\diver \diver \left(\varrho\mathbb{E}\right), \smallskip
  \\
  \vartheta_t +\frac{\bar{P} - \beta \bar\theta}{c_v \bar\rho}\Lambda d
  - \frac\kappa{c_v\bar\rho}\Delta \vartheta
  = N_3, \smallskip
  \\
  (\varrho, d, \vartheta)({\bf x},0) = (\varrho_0, \Lambda^{-1}\diver {\bf u}_0, \vartheta_0)({\bf x}) := (\varrho_0, d_0, \vartheta_0)({\bf x})
\end{cases}
\end{align}
and
\begin{align}\label{4eq-incom-omega}
 \begin{cases}
  \mathbb{C}_t -\alpha^2\Lambda(\mathbb{E}^T -\mathbb{E}) - \frac\mu{\bar\rho} \Delta \mathbb{C}
  = \Lambda^{-1} \cur {\bf N}_2 +\alpha^2\Lambda^{-1}\mathbb{S}, \smallskip
  \\
  (\mathbb{E}^T -\mathbb{E})_t +\Lambda\mathbb{C}
  = \mathbb{N}_4^T - \mathbb{N}_4, \smallskip
  \\
  (\mathbb{C}, \mathbb{E})({\bf x},0) = (\Lambda^{-1}\cur {\bf u}_0, \mathbb{E}_0)({\bf x}) := (\mathbb{C}_0, \mathbb{E}_0)({\bf x}).
\end{cases}
\end{align}

Note that \eqref{4eq-com-d} and \eqref{4eq-incom-omega} are hyperbolic--parabolic systems. Moreover, by the relationship
\begin{equation}\nonumber
 {\bf u} = -\Lambda^{-1}\nabla d - \Lambda^{-1}\diver \mathbb{C}
\end{equation}
involving pseudo-differential operators of degree zero, the estimates in the space $H^3$ for the original function ${\bf u}$ can be derived from $d=\Lambda^{-1} \diver{\bf u}$ and $\mathbb{C}=\Lambda^{-1}\cur{\bf u}$. Subsequently, we focus on the spectral analysis on the solution semigroups of \eqref{4eq-com-d} and \eqref{4eq-incom-omega}.

\

\subsection{Spectral Analysis and Linear $L^2-$estimates}

\
Let ${\bf U} = (\varrho, d, \vartheta)^T$ and ${\bf V}^{ij} = (\mathbb{C}^{ij}, \mathbb{E}^{ji} - \mathbb{E}^{ij})^T$. Due to the semigroup theory for evolution equations, we consider the initial value problems for the following linear systems which come from \eqref{4eq-com-d} and \eqref{4eq-incom-omega}
\begin{equation}\label{5eq-semigp-A}
 \left\{\begin{array}{lll}
  {\bf U}_t = \mathbb{A}{\bf U},
  \\
  {\bf U}|_{t=0} = {\bf U}_0 = (\varrho_0, d_{0}, \vartheta_0)^T
 \end{array}\right.
\end{equation}
with the differential operator $\mathbb{A}$ defined in \eqref{de-A}, and
\begin{equation}\label{5eq-semigp-B}
 \left\{\begin{array}{lll}
  {\bf V}_t = \mathbb{B}{\bf V},
  \\
  {\bf V}|_{t=0} = {\bf V}_0 = (\mathbb{C}_{0}, \mathbb{E}_0^T - \mathbb{E}_0)^T
 \end{array}\right.
\end{equation}
with the differential operator $\mathbb{B}$ defined in \eqref{de-B}.
Here we use ${\bf V}$ to replace ${\bf V}^{ij}(i,j=1,2,3)$ as in \eqref{5eq-semigp-B-bar-V} for convenience.

Taking the Fourier transform to the system \eqref{5eq-semigp-A}, we have
\begin{equation}\label{f-u}
 \left\{\begin{array}{lll}
  \widehat{{\bf U}}_t = \widehat{\mathbb{A}}({\bm\xi})\widehat{{\bf U}}, \smallskip
  \\
  \widehat{{\bf U}}|_{t=0} = \widehat{{\bf U}_0} =(\widehat{\varrho_0}, \widehat{d_{0}}, \widehat{\vartheta_0})^T,
 \end{array}\right.
\end{equation}
where $\widehat{{\bf U}}({\bm\xi}, t) = \mathcal{F}({\bf U}({\bf x}, t))$ and $\widehat{\mathbb{A}}({\bm\xi})$ is given by
\begin{equation}\nonumber
 \widehat{\mathbb{A}}({\bm\xi}) = \left[\begin{array}{cccc}
 0
 &   -\bar\rho|{\bm\xi}|
 & 0 \smallskip
 \\
 \frac{\bar{P_\rho'} +\alpha^2}{\bar\rho}|{\bm\xi}|
 & -\frac{2\mu +\nu}{\bar\rho}|{\bm\xi}|^2
 & \frac{\bar{P_\theta'} - \beta}{\bar\rho}|{\bm\xi}| \smallskip
 \\
 0
 & -\frac{\bar{P} - \beta\bar\theta}{c_v\bar\rho}|{\bm\xi}|
 & -\frac{\kappa}{c_v\bar\rho}|{\bm\xi}|^2
 \end{array}\right].
\end{equation}

The eigenvalues of the matrix $\widehat{\mathbb{A}}({\bm\xi})$ can be solved from the characteristic equation
\begin{equation}\label{eq-eigenvalue}
 \begin{split}
  \det\{\widehat{\mathbb{A}}({\bm\xi}) - \lambda \mathbb{I}\}
  &:= -F(|{\bm\xi}|, \lambda)
  \\
  &= -\lambda ^3
  - \frac{c_v(2\mu+\nu)
  + \kappa}{c_v\bar\rho}|{\bm\xi}|^2\lambda^2
  - \left(\frac{(2\mu +\nu)\kappa}{c_v\bar\rho^2}|{\bm\xi}|^2 + \Pi\right)|{\bm\xi}|^2\lambda- \frac{\kappa(\bar{P_\rho'} +\alpha^2)}{c_v \bar\rho}|{\bm\xi}|^4
  \\
  & =0
 \end{split}
\end{equation}
where
\begin{equation*}
\Pi:= \bar{P_\rho'} +\alpha^2 + \frac{(\bar{P_\theta'} -\beta)(\bar{P} - \beta\bar\theta)}{c_v\bar\rho^2}.
\end{equation*}

By direct calculations and detailed analyses of the roots of the equation \eqref{eq-eigenvalue}, we can deduce that the matrix $\widehat{\mathbb{A}}({\bm\xi})$ has three distinct eigenvalues $\lambda_i = \lambda_i ({\bm\xi})$ for $i= 1, 2, 3$. Hence we can decompose the semigroup $e^{t\widehat{\mathbb{A}}({\bm\xi})}$ as
\begin{equation}\nonumber
 e^{t\widehat{\mathbb{A}}({\bm\xi})}
 = \sum_{i = 1}^3e^{\lambda_i t} \mathbb{P}_i({\bm\xi})
\end{equation}
with the projector $\mathbb{P}_i({\bm\xi})$ given by
\begin{equation}\label{P}
 \mathbb{P}_i({\bm\xi})
 = \prod_{j\neq i}\frac{\widehat{\mathbb{A}}({\bm\xi}) - \lambda_j \mathbb{I}}{\lambda_i - \lambda_j},\quad i,j=1,2,3.
\end{equation}
Then we can represent the solution of the system \eqref{f-u} as
\begin{equation}\label{so-expr1}
 \widehat{{\bf U}}({\bm\xi}, t)
 = e^{t\widehat{\mathbb{A}}({\bm\xi})} \widehat{{\bf U}_0}({\bm\xi})
 = \left(\sum_{i=1}^3 e^{\lambda_i t}\mathbb{P}_i({\bm\xi})\right) \widehat{{\bf U}_0}({\bm\xi}).
\end{equation}

In order to derive large-time properties of the semigroup $ e^{t\widehat{\mathbb{A}}({\bm\xi})}$ in $L^2$-framework, we need to obtain the asymptotic expansions of the eigenvalues $\lambda_i ({\bm\xi})$ and the projectors $\mathbb{P}_i({\bm\xi})$. Hence, by straightforward but tedious calculations based on the cubic equation \eqref{eq-eigenvalue}, we have the following Taylor or Laurent series expansions of the eigenvalues $\lambda_i({\bm\xi})$ for $|{\bm\xi}|\ll1$ or $|{\bm\xi}|\gg1$:

\begin{lemma}\label{eigenvalues-0}
 There exists a positive constant $\eta_0\ll1$, such that

 (i) when $|{\bm\xi}|\le \eta_0$, the eigenvalues have the following Taylor series expansion:

 if $\Pi <0$,  then
 \begin{equation}\label{pi-<0}
  \left\{\begin{array}{lll}\displaystyle
   \lambda_{1,2}
   = \pm \sqrt{-\Pi}|{\bm\xi}|
   + \frac{\kappa(\bar{P_\rho'} +\alpha^2) - \left(c_v(2\mu+\nu) +\kappa\right)\Pi}
   {2c_v\bar\rho\Pi}|{\bm\xi}|^2 + O(|{\bm\xi}|^3), \smallskip
   \\
   \displaystyle\lambda_3
   = -\frac{\kappa(\bar{P_\rho'} +\alpha^2)}{c_v\bar\rho\Pi}|{\bm\xi}|^2  +O(|{\bm\xi}|^4),
  \end{array}\right.
  \end{equation}
 if $\Pi=0$, then
 \begin{equation}\label{pi-=0}
  \left\{\begin{array}{lll}\displaystyle
   \lambda_{1,2}
   = \sqrt[3]{\frac{\kappa(\bar{P_\rho'} +\alpha^2)}{c_v\bar\rho}}\left(\frac12\pm \frac{\sqrt{3}}{2}i\right)|{\bm\xi}|^{\frac43} + O(|{\bm\xi}|^2), \smallskip
   \\
   \displaystyle\lambda_3
   = -\sqrt[3]{\frac{\kappa(\bar{P_\rho'} +\alpha^2)}{c_v\bar\rho}}|{\bm\xi}|^{\frac43} + O(|{\bm\xi}|^2),
  \end{array}\right.
  \end{equation}
 and if $\Pi>0$, then
 \begin{equation}\label{pi->0}
  \left\{\begin{array}{lll}\displaystyle
   \lambda_{1,2}
   = \pm\sqrt{\Pi}i|{\bm\xi}| +\frac{\kappa(\bar{P_\rho'} +\alpha^2) - \left(c_v(2\mu+\nu) +\kappa\right)\Pi}{2c_v\bar\rho\Pi}|{\bm\xi}|^2 + O(|{\bm\xi}|^3), \smallskip
   \\
   \displaystyle\lambda_3
   = -\frac{\kappa(\bar{P_\rho'} +\alpha^2)}{c_v\bar\rho\Pi}|{\bm\xi}|^2  +O(|{\bm\xi}|^4);
  \end{array}\right.
  \end{equation}

 (ii) when $|{\bm\xi}|\geq \eta_0^{-1}$, the eigenvalues have the following Laurent series expansion:

 if $\kappa \neq c_v(2\mu +\nu)$, then
 \begin{equation}\nonumber
  \left\{\begin{array}{llll}\displaystyle
   \lambda_1
   =  -\frac{2\mu+\nu}{\bar\rho}|{\bm\xi}|^2 +\frac{c_v(2\mu +\nu)\Pi\bar\rho - \kappa(\bar{P_\rho'} +\alpha^2)\bar\rho}{(2\mu +\nu)(c_v(2\mu +\nu) - \kappa)} +O(|{\bm\xi}|^{-1}), \smallskip
   \\
   \displaystyle\lambda_2
   = -\frac{\kappa}{c_v\bar\rho}|{\bm\xi}|^2
   + \frac{c_v(\bar{P_\rho'} +\alpha^2-\Pi)\bar\rho}{c_v(2\mu +\nu) - \kappa} +O(|{\bm\xi}|^{-1}), \smallskip
   \\
   \displaystyle\lambda_3
   = -\frac{(\bar{P_\rho'} +\alpha^2)\bar\rho}{2\mu +\nu} +O(|{\bm\xi}|^{-2}),
  \end{array}\right.
  \end{equation}
 and
 if $\kappa = c_v(2\mu +\nu)$, then
 \begin{equation}\nonumber
  \left\{\begin{array}{llll}\displaystyle
   \lambda_{1,2}
   =  -\frac{2\mu+\nu}{\bar\rho}|{\bm\xi}|^2
   \pm \sqrt{-\frac{(\bar{P_\theta'} - \beta)(\bar{P} - \beta\bar\theta)}{c_v\bar\rho^2}}|{\bm\xi}| +O(1), \medskip
   \\
   \displaystyle\lambda_3
   = -\frac{(\bar{P_\rho'} +\alpha^2)\bar\rho}{2\mu +\nu} +O(|{\bm\xi}|^{-2}).
  \end{array}\right.
  \end{equation}
\end{lemma}

\begin{Remark}
(i) Note that if $\bar{P_\rho'} +\alpha^2<0$, then $\lambda_3 >0$ when $|{\bm\xi}|$ is sufficiently large, which implies that the solutions of the linear system \eqref{5eq-semigp-A} may grow in time. If $\bar{P_\rho'} +\alpha^2=0$, then by simple calculations we can get $\lambda_3 =0$, which indicates that the linear system is degenerate. Only if $\bar{P_\rho'} +\alpha^2> 0$ can the linear system \eqref{5eq-semigp-A} decay in time.

(ii)
If $\Pi = \frac{\kappa(\bar{P_\rho'} +\alpha^2)}{c_v(2\mu+\nu) +\kappa}$, then it holds that when $|{\bm\xi}|\le \eta_0$,
 \begin{equation}\label{S=0-low-eigen}
  \left\{\begin{array}{lll}\displaystyle
   \lambda_{1,2}
   = \pm i (\sqrt{\Pi}|{\bm\xi}| +O(|{\bm\xi}|^3)) - \frac{(2\mu +\nu)(c_v(2\mu +\nu) +\kappa)^2}{2c_v^2\bar\rho^3(\bar{P_\rho'} +\alpha^2)}|{\bm\xi}|^4 + O(|{\bm\xi}|^6), \smallskip
   \\
   \displaystyle\lambda_3
   = -\frac{c_v(2\mu +\nu) +\kappa}{c_v\bar\rho}|{\bm\xi}|^2 + \frac{(2\mu +\nu)(c_v(2\mu +\nu) +\kappa)^2}{c_v^2\bar\rho^3(\bar{P_\rho'} +\alpha^2)}|{\bm\xi}|^4 + O(|{\bm\xi}|^6).
  \end{array}\right.
  \end{equation}
This implies that the solution to the linear system \eqref{5eq-semigp-A} decays in time but lacks low-order dissipation.

 \end{Remark}

From Lemma \ref{eigenvalues-0}, we can conclude that when $|{\bm\xi}|\geq \eta_0^{-1}$, the real parts of all eigenvalues associated with system \eqref{4eq-com-d} are strictly negative if $\bar{P_\rho'} +\alpha^2 > 0$; when $0 < |{\bm\xi}|\leq \eta_0$, the real parts of all eigenvalues are also strictly negative only if $\bar{P_\rho'} +\alpha^2 > 0$ and $\Pi\geq \frac{\kappa(\bar{P_\rho'} +\alpha^2)}{c_v(2\mu +\nu) +\kappa}$, which is equivalent to the stability conditions $\bar{P_\rho'} +\alpha^2 > 0$ and $S_c \geq -1$ (with $S_c$ defined in \eqref{SC}). In this paper, we only consider the case $\bar{P_\rho'} +\alpha^2>0$. Hence we restate Lemma \ref{eigenvalues-0} as the following lemma.
\begin{lemma}\label{eigenvalues}
Let $\bar{P_\rho'} +\alpha^2 > 0$ and $0<\eta_0\ll1$. Then

 (i) when $|{\bm\xi}|\le \eta_0$, the eigenvalues have the Taylor series expansion:

\quad (1) if $S_c > -1$, then the expansion is the same as \eqref{pi->0};

\quad (2) if $S_c < -1$, then there are three cases:
\begin{align*}
&1)\ \Pi <0:\ \mbox{the\ expansion\ is\ the\ same\ as\ \eqref{pi-<0}};
\\
&2)\ \Pi=0:\ \mbox{the\ expansion\ is\ the\ same\ as\ \eqref{pi-=0}};
\\
&3)\ 0<\Pi< \tfrac{\kappa(\bar{P_\rho'} +\alpha^2)}{c_v(2\mu +\nu) +\kappa}:\ \mbox{the\ expansion\ is\ the\ same\ as\ \eqref{pi->0}};
  \end{align*}

\quad (3) if $S_c=-1$, that is, $\Pi = \frac{\kappa(\bar{P_\rho'} +\alpha^2)}{c_v(2\mu+\nu) +\kappa}$, then the expansion is the same as \eqref{S=0-low-eigen}.

 (ii) for $|{\bm\xi}|\geq \eta_0^{-1}$, the eigenvalues have the Laurent series expansion, which is independent of values of $S_c$, as stated in Lemma \ref{eigenvalues-0}.
 \end{lemma}

From Lemma \ref{eigenvalues} and the definition \eqref{P} of the projector $\mathbb{P}_i$, we can obtain that when $|{\bm\xi}|\le \eta_0$, if $\Pi >0$, then
 \begin{equation}\label{low-P1}
  \mathbb{P}_1({\bm\xi})
  =\begingroup
   \renewcommand*{\arraystretch}{1.5}
   \left[\begin{array}{cccc}
   \frac{\bar{P_\rho'}+\alpha^2}{2\Pi}
   & \frac{\bar\rho}{2\sqrt{\Pi}}i
   & -\frac{\bar{P_\theta'} - \beta}{2\Pi} \medskip
   \\
   -\frac{\bar{P_\rho'}+\alpha^2}{2\bar\rho\sqrt{\Pi}}i
   & \frac{\bar{P_\rho'}+\alpha^2}{2\Pi}
   &-\frac{\bar{P_\theta'} - \beta}{2\bar\rho\sqrt{\Pi}}i\medskip
   \\
   \frac{(\bar{P_\rho'}+\alpha^2)(\bar{P} - \beta\bar\theta)}{2c_v \bar\rho^2\Pi}
   & \frac{\bar{P} - \beta\bar\theta}{2c_v\bar\rho\sqrt\Pi}i
   & \frac{(\bar{P_\theta'} - \beta)(\bar{P} - \beta\bar\theta)}{2c_v\bar\rho^2\Pi}
   \end{array}\right]
  \endgroup + O(|{\bm\xi}|)\mathbb{J},
 \end{equation}

 \begin{equation}\label{low-P2}
  \mathbb{P}_2({\bm\xi})
  =\begingroup
   \renewcommand*{\arraystretch}{1.5}
   \left[\begin{array}{cccc}
   \frac{\bar{P_\rho'}+\alpha^2}{2\Pi}
   & -\frac{\bar\rho}{2\sqrt{\Pi}}i
   & -\frac{\bar{P_\theta'} - \beta}{2\Pi} \medskip
   \\
   \frac{\bar{P_\rho'}+\alpha^2}{2\bar\rho\sqrt{\Pi}}i
   & \frac{\bar{P_\rho'}+\alpha^2}{2\Pi}
   &\frac{\bar{P_\theta'} - \beta}{2\bar\rho\sqrt{\Pi}}i \medskip
   \\
   \frac{(\bar{P_\rho'}+\alpha^2)(\bar{P} - \beta\bar\theta)}{2c_v \bar\rho^2\Pi}
   & -\frac{\bar{P} - \beta\bar\theta}{2c_v\bar\rho\sqrt\Pi}i
   & \frac{(\bar{P_\theta'} - \beta)(\bar{P} - \beta\bar\theta)}{2c_v\bar\rho^2\Pi}
   \end{array}\right]
  \endgroup + O(|{\bm\xi}|)\mathbb{J},
 \end{equation}

 and

 \begin{equation}\label{low-P3}
  \mathbb{P}_3({\bm\xi})
  =\begingroup
   \renewcommand*{\arraystretch}{1.5}
   \left[\begin{array}{cccc}
   \frac{(\kappa - c_v \bar\rho\Pi)(\bar{P_\rho'} +\alpha^2) - (c_v(2\mu +\nu)+\kappa)\Pi}
   {c_v\bar\rho\Pi^2}
   & 0
   & \frac{\bar{P_\theta'} - \beta}{\Pi} \medskip
   \\
  0
  & 1-\frac{\bar{P_\rho'} +\alpha^2}{\Pi}
  & 0 \medskip
   \\
   -\frac{(\bar{P_\rho'} +\alpha^2)(\bar{P} - \beta\bar\theta)}{c_v \bar\rho^2\Pi}
   & 0
   &1 - \frac{(\bar{P_\theta'} -\beta)(\bar{P} - \beta\bar\theta)}{c_v\bar\rho^2\Pi}
   \end{array}\right]
  \endgroup + O(|{\bm\xi}|) \mathbb{J},
 \end{equation}
 where $\mathbb{J}$ is a universal constant matrix that may vary in different places, and when $|{\bm\xi}|\geq \eta_0^{-1}$,
 \begin{equation}\label{high-P1}
  \mathbb{P}_1({\bm\xi})
  =\begingroup
   \renewcommand*{\arraystretch}{1.5}
   \left[\begin{array}{cccc}
   0 & 0 & 0
   \\
   0 & 1 &0
   \\
   0 & 0 & 0
   \end{array}\right]
  \endgroup + O\left(\frac1{|{\bm\xi}|}\right) \mathbb{J}; \
  \mathbb{P}_2({\bm\xi})
  =\begingroup
   \renewcommand*{\arraystretch}{1.5}
   \left[\begin{array}{cccc}
  0 & 0 & 0
   \\
   0 & 0 &0
   \\
   0 & 0 & 1
   \end{array}\right]
  \endgroup + O\left(\frac1{|{\bm\xi}|}\right)  \mathbb{J}; \
  \mathbb{P}_3({\bm\xi})
  =\begingroup
   \renewcommand*{\arraystretch}{1.5}
   \left[\begin{array}{cccc}
   1 & 0 & 0
   \\
   0 & 0 & 0
   \\
  0 & 0 & 0
   \end{array}\right]
  \endgroup + O\left(\frac1{|{\bm\xi}|}\right)  \mathbb{J}.
 \end{equation}

In order to analyze the large time behavior of the semigroup $e^{t\mathbb{A}}$, we need further to explore the medium-frequency part of the eigenvalues and the projectors as follows.
\begin{lemma}\label{le-mi-ei}
Let $\bar{P_\rho'} +\alpha^2>0$ and $S_c\geq -1$. For $\eta_0$ given in Lemma \ref{eigenvalues-0}, when $\eta_0\le |{\bm\xi}| \le \eta_0^{-1}$, there exists a positive constant $c_1 $ which may depend on $\eta_0$, such that
  \begin{equation}\nonumber
   {\rm Re}[\lambda_i] \le -c_1  \quad \mbox{and} \quad  |\mathbb{P}_i|\le C,
  \end{equation}
  for $1\le i\le 3$.
 \end{lemma}
\begin{proof}
Suppose $\lambda(|{\bm\xi}|)$ is the eigenvalue of the matrix $\widehat{\mathbb{A}}({\bm\xi})$. We claim that ${\rm Re}[ \lambda(|{\bm\xi}|) ]< 0$.

First from Lemma \ref{eigenvalues} we have that ${\rm Re}[\lambda(|{\bm\xi}|)]<0$ when either $|{\bm\xi}|\le \eta_0$ or $|{\bm\xi}|\geq\eta_0^{-1}$.
Second, if there exists a point ${\bm\xi}_0$ with $\eta_0\le |{\bm\xi}_0| \le \eta_0^{-1}$ such that ${\rm Re}[\lambda(|{\bm\xi}_0|)] = 0$, then we have that $F(|{\bm\xi}_0|, i {\rm Im}[\lambda(|{\bm\xi}_0|)])=0$, i.e.,
  \begin{equation}\nonumber
   \begin{split}
   &i {\rm Im}[\lambda(|{\bm\xi}_0|)]\left( ({\rm Im}[\lambda(|{\bm\xi}_0|)])^2 - \left(\frac{(2\mu +\nu)\kappa}{c_v \bar\rho^2}|{\bm\xi}_0|^2 +\Pi\right)|{\bm\xi}_0|^2\right)
   \\
   &+\frac{c_v(2\mu +\nu) +\kappa}{c_v \bar\rho}|{\bm\xi}_0|^2 \left( ({\rm Im}[\lambda(|{\bm\xi}_0|)])^2 - \frac{\kappa (\bar{P_\rho'} +\alpha^2)}{c_v(2\mu +\nu) +\kappa}|{\bm\xi}_0|^2\right)
   = 0,
   \end{split}
  \end{equation}
which contradicts the condition $S_c \geq -1$.

Combining with the continuity of ${\rm Re}[\lambda(|{\bm\xi}|)]$, one can yield that  $\sup\limits_{\eta_0\le |{\bm\xi}|\le \eta_0^{-1}}{\rm Re}[ \lambda(|{\bm\xi}|)] <0$.
\end{proof}

\begin{lemma}\label{xi0}
Let $\bar{P_\rho'} +\alpha^2>0$ and $S_c<-1$. There exist one constant $\Theta>0$ and some finite point $\bar{{\bm\xi}} \neq {\bf 0}$, such that
 \begin{equation}\label{Theta-sup}
  \Theta =
  \max_{i=1,2,3}\sup\limits_{0<|{\bm\xi}|<\infty}{\rm Re}[\lambda_i(|{\bm\xi}|)] = \max_{i=1,2,3}{\rm Re}[\lambda_i(|\bar{{\bm\xi}}|)].
  \end{equation}

\end{lemma}

\begin{proof}
 From Lemma \ref{eigenvalues}, when $S_c<-1$, we can conclude that for $|{\bm\xi}|\le \eta_0$,
 \begin{align}\label{positive real}
 \begin{cases}
   \lambda_1(|{\bm\xi}|), \lambda_3(|{\bm\xi}|)>0, & \mbox{if} \quad \Pi <0, \smallskip
   \\
   {\rm Re}[\lambda_{1,2}(|{\bm\xi}|)]>0,  & \mbox{if} \quad 0\le \Pi < \frac{\kappa(\bar{P_\rho'} +\alpha^2)}{c_v(2\mu +\nu) +\kappa}
  \end{cases}
  \end{align}
  and
 \begin{align}\label{negative real}
 \begin{cases}
   \lambda_2(|{\bm\xi}|) < 0, & \mbox{if} \quad \Pi <0, \smallskip
   \\
   \lambda_{3}(|{\bm\xi}|) < 0,  & \mbox{if} \quad 0\le \Pi < \frac{\kappa(\bar{P_\rho'} +\alpha^2)}{c_v(2\mu +\nu) +\kappa}.
  \end{cases}
  \end{align}
Observe that the real parts of the functions in \eqref{positive real} are monotonically increasing in $|{\bm\xi}|$ in the right neighborhood of $0$. On the other hand, when $|{\bm\xi}|\geq\eta_0^{-1}$, the real part of each eigenvalue, ${\rm Re}[\lambda_i(|{\bm\xi}|)]$ ($i=1,2,3$), is negative by Lemma \ref{eigenvalues-0}. Hence, by continuity, the real part of each eigenvalue in \eqref{positive real} can achieve its supremum at some finite point. Moreover, the supremum of each eigenvalue in \eqref{negative real} must be negative, unless it achieves a positive maximum at some finite point. In summary, this indicates that \eqref{Theta-sup} holds.
 \end{proof}

With the help of Lemma \ref{xi0}, we can obtain the upper bound of the real parts of the eigenvalues. Moreover, the boundedness of the projectors can be obtained similarly to Lemma \ref{le-mi-ei}. Hence we can obtain the range of the medium-frequency part of the eigenvalues and the estimates on the projectors as in the lemma below.
 \begin{lemma}\label{le-mi-ei2}
 Let $\bar{P_\rho'} +\alpha^2>0$ and $S_c<-1$. When $\eta_0\le |{\bm\xi}| \le \eta_0^{-1}$, it holds that
  \begin{equation}\nonumber
   {\rm Re}[\lambda_i] \le \Theta \quad \mbox{and} \quad  |\mathbb{P}_i|\le C,
  \end{equation}
  for $1\le i\le 3$.
 \end{lemma}

Finally, by combining with \eqref{so-expr1}, the definition \eqref{f-M} of $f^M$, Lemma \ref{eigenvalues}, Lemma \ref{le-mi-ei} and Lemma \ref{le-mi-ei2}, we have the following $L^2$-estimates on the linear system \eqref{5eq-semigp-A}:
 \begin{Proposition}\label{pro-L2-theory} \textbf{(L$^2$-theory)}

 $(i)$ Let $\bar{P_\rho'} +\alpha^2>0$ and $S_c\geq -1$. It holds that
  \begin{equation}\nonumber
   \|e^{t\widehat{\mathbb{A}}({\bm\xi})}\widehat{{\bf U}_0^M}\|_{L^2} \lesssim e^{-c_1 t}\|{\bf U}_0^M\|_{L^2}
   \end{equation}
  for any $t\geq0$.

 $(ii)$ Let $\bar{P_\rho'} +\alpha^2>0$ and $S_c<-1$. It holds that
  \begin{equation}\nonumber
   \|e^{t\widehat{\mathbb{A}}({\bm\xi})}\widehat{{\bf U}_0^M}\|_{L^2} \lesssim e^{\Theta t}\|{\bf U}_0^M\|_{L^2}
   \end{equation}
  for any $t\geq0$.
  \end{Proposition}

  Now we turn to analyze the solution to the linear system \eqref{5eq-semigp-B}. Taking the Fourier transform to the system \eqref{5eq-semigp-B}, we have
\begin{equation}\label{f-v}
 \left\{\begin{array}{lll}
  \widehat{{\bf V}}_t = \widehat{\mathbb{B}}({\bm\xi})\widehat{{\bf V}},
  \\
  \widehat{{\bf V}}|_{t=0} = \widehat{{\bf V}_0}
  = (\widehat{\mathbb{C}_0}, \widehat{\mathbb{E}_0}^T- \widehat{\mathbb{E}_0})^T,
 \end{array}\right.
\end{equation}
where $\widehat{{\bf V}}({\bm\xi}, t) = \mathcal{F}({\bf V}({\bf x}, t))$ and $\widehat{\mathbb{B}}({\bm\xi})$ is given by
\begin{equation}\nonumber
 \widehat{\mathbb{B}}({\bm\xi}) = \left[\begin{array}{cccc}
 -\frac{\mu}{\bar\rho}|{\bm\xi}|^2 &   \alpha^2|{\bm\xi}| \smallskip
 \\
 -|{\bm\xi}| & 0
 \end{array}\right].
\end{equation}
Hence we can easily conclude the eigenvalues of the matrix $\widehat{\mathbb{B}}({\bm\xi})$ as follows:
\begin{lemma}\label{B-eigenvalues}
 (i) When $|{\bm\xi}|< \frac{2\alpha\bar\rho}{\mu}$, the eigenvalues have the following expression
 \begin{equation}\nonumber
   \lambda_{4,5}
   = -\frac{\mu}{2\bar\rho}|{\bm\xi}|^2 \pm i|{\bm\xi}|\sqrt{\alpha^2 - \frac{\mu^2}{4\bar\rho^2}|{\bm\xi}|^2}.
  \end{equation}

 (ii) When $|{\bm\xi}|\geq \frac{2\alpha\bar\rho}{\mu}$, the eigenvalues have the following expression
 \begin{equation}\nonumber
   \lambda_{4,5}
   = -\frac{\mu}{2\bar\rho}|{\bm\xi}|^2 \pm |{\bm\xi}|\sqrt{ \frac{\mu^2}{4\bar\rho^2}|{\bm\xi}|^2 - \alpha^2}.
  \end{equation}
\end{lemma}

Therefore, by using similar arguments for analyzing the semigroup $e^{t\widehat{\mathbb{A}}({\bm\xi})}$, we have the following $L^2$-estimate on the linear system \eqref{5eq-semigp-B}:
\begin{Proposition}\label{pro-L2-theory-V} \textbf{(L$^2$-theory)}
There exists a positive constant $c_2$ that depends on $\eta_0$ given in Lemma \ref{eigenvalues-0}, such that
\begin{equation}\nonumber
\|e^{t\widehat{\mathbb{B}}({\bm\xi})}\widehat{{\bf V}_0^M}\|_{L^2} \lesssim e^{-c_2t}\|{\bf V}_0^M\|_{L^2}
\end{equation}
for any $t\geq0$.
\end{Proposition}

\

\subsection{Decay Estimates for the Linear System}

\
With the help of Lemma \ref{eigenvalues}, Proposition \ref{pro-L2-theory}, Lemma \ref{B-eigenvalues} and Proposition \ref{pro-L2-theory-V}, we obtain the decay estimates in the different frequency regimes of all-order derivatives of the solutions to the linear systems \eqref{5eq-semigp-A} and \eqref{5eq-semigp-B} as follows:
\begin{lemma}\label{li-de-L-H} Let $\bar{P_\rho'} +\alpha^2>0$ and $S_c > -1$. For $0\le k\le 3$,
 we have that
 \begin{align}
 & \|\nabla^k(\varrho^L, d^L, \vartheta^L)(t)\|_{L^2}
   \lesssim (1+t)^{-\frac34 -\frac k2} \|(\widehat{\varrho_0^L}, \widehat{d_0^L}, \widehat{\vartheta_0^L})\|_{L^\infty}, \label{es-de-rho-d-theta-low1}
 \\
 &
  \|\nabla^k(\varrho^L, d^L, \vartheta^L)(t)\|_{L^2}
   \lesssim (1+t)^{-\frac k2} \|(\varrho_0^L, d_0^L, \vartheta_0^L)\|_{L^2}, \label{es-de-rho-d-theta-low1-L2}
 \\
  &\|\nabla^k(\varrho^M, d^M, \vartheta^M)(t)\|_{L^2}
  \lesssim e^{-c_1t}\|\nabla^k(\varrho_0^M, d_0^M, \vartheta_0^M)\|_{L^2}, \label{es-de-rho-d-theta-mid1}
\\
&
  \|\nabla^k(\varrho^H, d^H, \vartheta^H)(t)\|_{L^2}
  \lesssim e^{-c_3t}\|\nabla^k(\varrho_0^H, d_0^H, \vartheta_0^H)\|_{L^2}, \label{es-de-rho-d-theta-high1}
\\
&
  \|\nabla^k(\mathbb{C}^L, (\mathbb{E}^T - \mathbb{E})^L)(t)\|_{L^2}
   \lesssim (1+t)^{-\frac34 -\frac k2} \|(\widehat{\mathbb{C}_0^L}, \widehat{\mathbb{E}_0^L})\|_{L^\infty}, \label{es-de-Omega-E-low1}
\\
&
  \|\nabla^k(\mathbb{C}^L, (\mathbb{E}^T - \mathbb{E})^L)(t)\|_{L^2}
   \lesssim (1+t)^{-\frac k2} \|(\mathbb{C}_0^L, \mathbb{E}_0^L)\|_{L^2}, \label{es-de-Omega-E-low1-L2}
   \\
   &
  \|\nabla^k(\mathbb{C}^M, (\mathbb{E}^T - \mathbb{E})^M)(t)\|_{L^2}
   \lesssim e^{-c_2t} \|\nabla^k(\mathbb{C}_0^M, \mathbb{E}_0^M)\|_{L^2}, \label{es-de-Omega-E-mid1}
 \\
 &\mathllap{\mbox{
and}} \notag
\\
&
  \|\nabla^k(\mathbb{C}^H, (\mathbb{E}^T - \mathbb{E})^H)(t)\|_{L^2}
  \lesssim e^{-c_4t}\|\nabla^k(\mathbb{C}_0^H, \mathbb{E}_0^H)\|_{L^2}. \label{es-de-Omega-E-high1}
 \end{align}
Here $c_1, c_2$ are defined in Lemma \ref{le-mi-ei} and Proposition \ref{pro-L2-theory-V}, respectively. Moreover, $c_3, c_4$ are small positive constants depending only on $\eta_0$.
\end{lemma}

\begin{Remark}
If $\bar{P_\rho'} +\alpha^2>0$ and $S_c=-1$, from Lemma \ref{eigenvalues} and Proposition \ref{pro-L2-theory}, we can also get the estimates \eqref{es-de-rho-d-theta-mid1} and \eqref{es-de-rho-d-theta-high1} on the solutions to the linear system \eqref{5eq-semigp-A}. In particular, we have from \eqref{S=0-low-eigen} that for $0\le k\le 3$,
 \begin{equation}\nonumber
  \|\nabla^k(\varrho^L, d^L, \vartheta^L)(t)\|_{L^2}
   \lesssim (1+t)^{-\frac38 -\frac k4} \|(\widehat{\varrho_0^L}, \widehat{d_0^L}, \widehat{\vartheta_0^L})\|_{L^\infty}
 \end{equation}
 and
 \begin{equation}\nonumber
  \|\nabla^k(\varrho^L, d^L, \vartheta^L)(t)\|_{L^2}
   \lesssim (1+t)^{-\frac k4} \|(\varrho_0^L, d_0^L, \vartheta_0^L)\|_{L^2}.
 \end{equation}
\end{Remark}

\begin{proof}
First from Lemma \ref{eigenvalues} and \eqref{low-P1}--\eqref{low-P3}, we can conclude that when $|{\bm\xi}|\le \eta_0$,
 \begin{equation}\label{so-max1}
  \begin{split}
  \sum_{i = 1}^3e^{\lambda_i t} \mathbb{P}_i({\bm\xi})
  =
  &\begingroup
   \renewcommand*{\arraystretch}{3.2}
   \left[\begin{array}{cccc}
  \begin{split} \scriptstyle \frac{\bar{P_\rho'} +\alpha^2}{2\Pi}\left(e^{\lambda_1 t} + e^{\lambda_2 t}\right)\qquad\qquad
   \\ \scriptstyle +\frac{(\kappa - c_v \bar\rho\Pi)(\bar{P_\rho'} +\alpha^2) - (c_v(2\mu +\nu)+\kappa)\Pi}{c_v\bar\rho\Pi^2}e^{\lambda_3 t}  \end{split}
   & \frac{\bar\rho}{2\sqrt{\Pi}}i\left(e^{\lambda_1 t} - e^{\lambda_2 t}\right)
   & \begin{split}\scriptstyle  -\frac{\bar{P_\theta'} -\beta}{2\Pi}\left(e^{\lambda_1 t} + e^{\lambda_2 t}\right) \\
   \scriptstyle +\frac{\bar{P_\theta'} - \beta}{\Pi}e^{\lambda_3 t}\qquad  \end{split} \medskip
   \\
   \scriptstyle -\frac{\bar{P_\rho'} +\alpha^2}{2\bar\rho\sqrt{\Pi}}i\left(e^{\lambda_1 t} - e^{\lambda_2 t}\right)
   & \begin{split} \scriptstyle \frac{\bar{P_\rho'} +\alpha^2}{2\Pi}\left(e^{\lambda_1 t} + e^{\lambda_2 t}\right) \\
   \scriptstyle +\left(1 - \frac{\bar{P_\rho'} +\alpha^2}{\Pi}\right) e^{\lambda_3t}  \end{split}
   &\scriptstyle  -\frac{\bar{P_\theta'} - \beta}{2\bar\rho\sqrt\Pi}i\left(e^{\lambda_1 t} - e^{\lambda_2 t}\right) \medskip
   \\
   \begin{split}\scriptstyle \frac{(\bar{P_\rho'} +\alpha^2)(\bar{P} - \beta\bar\theta)}{2c_v\bar\rho^2\Pi}\left(e^{\lambda_1 t} + e^{\lambda_2 t}\right) \\
   \scriptstyle - \frac{(\bar{P_\rho'} +\alpha^2)(\bar{P} - \beta\bar\theta)}{c_v\bar\rho^2\Pi}e^{\lambda_3 t}
   \qquad\end{split}
   & \scriptstyle  \frac{\bar{P} - \beta\bar\theta}{2c_v\bar\rho\sqrt{\Pi}} i\left(e^{\lambda_1 t} - e^{\lambda_2 t}\right)
   & \begin{split}
   \scriptstyle \frac{(\bar{P_\theta'} - \beta)(\bar{P} - \beta\bar\theta)}{2c_v\bar\rho^2\Pi} \left(e^{\lambda_1 t} + e^{\lambda_2 t}\right)
   \\\scriptstyle  +\left(1 - \frac{(\bar{P_\theta'} - \beta)(\bar{P} - \beta\bar\theta)}{c_v\bar\rho^2\Pi}\right)e^{\lambda_3t}\end{split}
   \end{array}\right]
   \endgroup
   \\
   &+ O(|{\bm\xi}|) \left(e^{\lambda_1 t} +e^{\lambda_2 t} +e^{\lambda_3 t}\right) \mathbb{J}.
  \end{split}
 \end{equation}
 Then from \eqref{so-max1} and \eqref{so-expr1}, we have that when $|{\bm\xi}|\le \eta_0$,
 \begin{align}
  \widehat{d} =
  &-\frac{\bar{P_\rho'} +\alpha^2}{2\bar\rho\sqrt{\Pi}}i(e^{\lambda_1 t} - e^{\lambda_2 t})  \widehat{\varrho_0} + \left(\frac{\bar{P_\rho'} +\alpha^2}{2\Pi}(e^{\lambda_1 t} + e^{\lambda_2 t}) +\left(1 - \frac{\bar{P_\rho'} +\alpha^2}{\Pi}\right) e^{\lambda_3t} \right)\widehat{d_0}\notag
  \\
  &-\frac{\bar{P_\theta'} - \beta}{2\bar\rho\sqrt\Pi}i(e^{\lambda_1 t} - e^{\lambda_2 t})\widehat{\vartheta_0} + O(|{\bm\xi}|)  (e^{\lambda_1 t} +e^{\lambda_2 t} +e^{\lambda_3 t})(\widehat{\varrho_0} +\widehat{d_0} +\widehat{\vartheta_0}).
  \label{ex-d1}
 \end{align}
 Therefore, we have from \eqref{ex-d1} that for $0\le k\le 3$,
  \begin{align}
   \|\nabla^kd^L\|_{L^2}^2
   &= \int_{|{\bm\xi}| <\infty}|{\bm\xi}|^{2k}|\psi_L(\bm\xi)\widehat{d}({\bm\xi})|^2\,d{\bm\xi}\notag
   \\
   &\lesssim \int_{|{\bm\xi}|\le \eta_0} |{\bm\xi}|^{2k}|\psi_L(\bm\xi)|^2(e^{2\lambda_1t} + e^{2\lambda_2t}+ e^{2\lambda_3t})(|\widehat{\varrho_0}|^2 +|\widehat{d_0}|^2 +|\widehat{\vartheta_0}|^2)\,d{\bm\xi}\notag
   \\&\lesssim \|(\psi_L(\bm\xi)\widehat{\varrho_0}, \psi_L(\bm\xi)\widehat{d_0}, \psi_L(\bm\xi)\widehat{\vartheta_0})\|_{L^\infty(|{\bm\xi}|\le \eta_0)}^2 \int_{|{\bm\xi}|\le \eta_0} |{\bm\xi}|^{2k}e^{-c_5|{\bm\xi}|^2 t}\,d{\bm\xi}\notag
    \\
   &\lesssim (1+t)^{-\frac32 -k}\|(\widehat{\varrho_0^L}, \widehat{d_0^L}, \widehat{\vartheta_0^L})\|_{L^\infty}^2,\label{es-varrho-k-decay2}
   \end{align}
where we have used the definition \eqref{f-L} of $f^L$ and taken $c_5 = \min\left\{\frac{(c_v(2\mu +\nu) +\kappa)\Pi - \kappa(\bar{P_\rho'} +\alpha^2)}{2c_v\bar\rho\Pi}, \frac{\kappa(\bar{P_\rho'} +\alpha^2)}{c_v \bar\rho\Pi}\right\}.$

Similarly the estimates on $\varrho^L$ and $\vartheta^L$ can be obtained like \eqref{ex-d1} and \eqref{es-varrho-k-decay2}, which implies that \eqref{es-de-rho-d-theta-low1} holds for $0\le k\le 3$. The estimate \eqref{es-de-rho-d-theta-low1-L2} can be obtained by slightly modifying the estimates of \eqref{es-varrho-k-decay2} as
  \begin{equation}\nonumber
   \|\nabla^kd^L\|_{L^2}^2
   \lesssim \sup_{|{\bm\xi}|\le \eta_0} \frac{|{\bm\xi}|^{2k}}{e^{c_5|{\bm\xi}|^2 t}} \|(\psi_L(\bm\xi)\widehat{\varrho_0}, \psi_L(\bm\xi)\widehat{d_0}, \psi_L(\bm\xi)\widehat{\vartheta_0})\|_{L^2(|{\bm\xi}|\le \eta_0)}^2
\lesssim (1+t)^{-k}\|(\varrho_0^L, d_0^L, \vartheta_0^L)\|_{L^2}^2,
  \end{equation}
where the Plancherel theorem is used.

Next, from Lemma \ref{eigenvalues} and \eqref{high-P1}, we can conclude that when $|{\bm\xi}|\geq \eta_0^{-1}$,
 \begin{equation}\label{so-max2}
  \begin{split}
  \sum_{i = 1}^3e^{\lambda_i t} \mathbb{P}_i({\bm\xi})
  =
  \begingroup
   \renewcommand*{\arraystretch}{1.8}
   \left[\begin{array}{cccc}
   e^{\lambda_3 t}
   & 0
   & 0
   \\
   0
   & e^{\lambda_1 t}
   & 0
   \\
   0
   & 0
   & e^{\lambda_2 t}
   \end{array}\right]
   \endgroup
   + O\left(\frac{1}{|{\bm\xi}|}\right) (e^{\lambda_1 t} +e^{\lambda_2 t} +e^{\lambda_3 t}) \mathbb{J}.
  \end{split}
 \end{equation}
 Then from \eqref{so-expr1} and \eqref{so-max2}, we have that when $|{\bm\xi}|\geq \eta_0^{-1}$,
 \begin{equation}\label{ex-varrho2}
 \begin{split}
  \widehat{\varrho} =
  &e^{\lambda_3 t}\widehat{\varrho_0} + O\left(\frac{1}{|{\bm\xi}|}\right) (e^{\lambda_1 t} +e^{\lambda_2 t} +e^{\lambda_3 t})(\widehat{\varrho_0} +\widehat{d_0} +\widehat{\vartheta_0}).
  \end{split}
 \end{equation}
 Therefore, by using the Plancherel theorem, we have from \eqref{ex-varrho2} that for $0\le k\le 3$,
  \begin{equation}\label{es-varrho-k-high-decay2}
   \begin{split}
   \|\nabla^k\varrho^H\|_{L^2}^2
   &= \int_{|{\bm\xi}| <\infty}|{\bm\xi}|^{2k}|\psi_H(\bm\xi)\widehat{\varrho}({\bm\xi})|^2\,d{\bm\xi}
   \\
   &\lesssim \int_{|{\bm\xi}|\geq \frac{1}{\eta_0}} |{\bm\xi}|^{2k}|\psi_H(\bm\xi)|^2(e^{2\lambda_1t} + e^{2\lambda_2t}+ e^{2\lambda_3t})(|\widehat{\varrho_0}|^2 +|\widehat{d_0}|^2 +|\widehat{\vartheta_0}|^2)\,d{\bm\xi}
    \\
   &\lesssim e^{-c_3t}\|\nabla^k(\varrho_0^H, d_0^H, \vartheta_0^H)\|_{L^2}^2,
   \end{split}
  \end{equation}
where we have used the definition \eqref{f-H} of $f^H$ and taken $c_3 = \min\left\{\frac{2\mu+\nu}{\bar\rho\eta_0^2}, \frac{\kappa}{c_v\bar\rho\eta_0^2}, \frac{\bar{P_\rho'} +\alpha^2\bar\rho}{2\mu+\nu}\right\}.$
Combining with the similar estimates on $d^H$ and $\vartheta^H$ like \eqref{es-varrho-k-high-decay2}, one can arrive at \eqref{es-de-rho-d-theta-high1}.

Similarly, the decay estimate \eqref{es-de-rho-d-theta-mid1} can be obtained from \eqref{so-expr1} and Proposition \ref{pro-L2-theory}. And the decay estimates \eqref{es-de-Omega-E-low1}--\eqref{es-de-Omega-E-high1} can be obtained from \eqref{f-v}, Lemma \ref{B-eigenvalues} and Proposition \ref{pro-L2-theory-V}.
\end{proof}

\subsection{Decay Estimates for the Nonlinear System}

\
In order to estimate the convergence rates for nonlinear system \eqref{3eq-lineari}, we first rewrite the system \eqref{4eq-com-d} as
\begin{equation}\label{5eq-noli}
 \left\{\begin{array}{lll}
  {\bf U}_t = \mathbb{A}{\bf U} + \mathcal{N}_1,
  \\
  {\bf U}|_{t=0} = {\bf U}_0,
 \end{array}\right.
\end{equation}
with
\begin{equation}\label{def-N1}
 \mathcal{N}_1
 = (N_1, \Lambda^{-1}\diver {\bf N}_2 -\frac{\alpha^2}{\bar\rho}\Lambda^{-1}\diver \diver \left(\varrho\mathbb{E}\right), N_3)^T.
\end{equation}

By virtue of Duhamel's principle, the solution of \eqref{5eq-noli} can be expressed as
\begin{equation}\label{so-ex}
 {\bf U} =e^{t\mathbb{A}}\ast {\bf U}_0 + \int_0^t e^{(t-\tau)\mathbb{A}}\ast \mathcal{N}_1(\tau)\,d\tau.
\end{equation}

Similarly we have from \eqref{4eq-incom-omega} that
\begin{equation}\label{so-ex2}
 {\bf V} =e^{t\mathbb{B}}\ast {\bf V}_0 + \int_0^t e^{(t-\tau)\mathbb{B}}\ast \mathcal{N}_2(\tau)\,d\tau,
\end{equation}
which solves the problem
\begin{equation}\nonumber
 \left\{\begin{array}{lll}
  {\bf V}_t = \mathbb{B}{\bf V} + \mathcal{N}_2,
  \\
  {\bf V}|_{t=0} = {\bf V}_0
 \end{array}\right.
\end{equation}
with
\begin{equation}\label{def-N2}
 \mathcal{N}_2
 = (\Lambda^{-1} \cur {\bf N}_2 +\alpha^2\Lambda^{-1}\mathbb{S}, \mathbb{N}_4^T - \mathbb{N}_4)^T.
\end{equation}

Therefore, the nonlinear terms of \eqref{so-ex} and \eqref{so-ex2} can be estimated as in the inequalities of Lemma \ref{li-de-L-H}. More precisely, by taking $\tau$ as the initial time, we can obtain that $e^{(t-\tau)\mathbb{A}}\ast \mathcal{N}_1(\tau)$ and $e^{(t-\tau)\mathbb{B}}\ast \mathcal{N}_2(\tau)$ have the same large time properties as $e^{t\mathbb{A}}\ast {\bf U}_0$ and $e^{t\mathbb{B}}\ast {\bf V}_0$, respectively.

\

\section{Energy Estimates}

This section is devoted to deriving the basic energy and dissipation estimates, as well as some useful estimates for the medium- and high-frequency components of the solution. These estimates will be used to prove both the stability and instability of the system. To this end, we define the energy functional and make the a priori assumption that
\begin{equation}\label{E-t-priori}
 \mathcal{E}(t) := \|(\varrho, {\bf u}, \vartheta, \mathbb{E})\|_3\le \varepsilon \ll 1, \quad \mbox{for\ any} \quad t\geq0.
\end{equation}

\subsection{Basic Estimates for the Stability and Instability}

\
In order to obtain the a priori estimates on the solutions, we first introduce some basic estimates derived from the system \eqref{3eq-lineari} or the system \eqref{4eq-com-d}--\eqref{4eq-incom-omega}.

\begin{lemma}\label{a priori-sol}
 Assume that \eqref{id-f} and the a priori assumption \eqref{E-t-priori} hold. Then we have
 \begin{align}
  &\frac 12\frac{d}{dt}\|\varrho\|_{L^2}^2 + \bar\rho\langle \diver {\bf u}, \varrho\rangle\lesssim \varepsilon \|\nabla(\varrho, {\bf u})\|_{L^2}^2, \label{es-varrho-0}\\
   &\frac12\frac{d}{dt}\|{\bf u}\|_{L^2}^2 + \tfrac{\mu}{\bar\rho}\|\nabla{\bf u}\|_{L^2}^2 +\tfrac{\bar{P_\rho'}}{\bar\rho}
   \left\langle\nabla \varrho, {\bf u}\right\rangle +\tfrac{\bar{P_\theta'} - \beta}{\bar\rho}\left\langle
   \nabla\vartheta, {\bf u}\right\rangle
   -\alpha^2\langle\diver \mathbb{E}, {\bf u}\rangle\lesssim \varepsilon \|\nabla(\varrho, {\bf u}, \mathbb{E}, \vartheta,\nabla{\bf u})\|_{L^2}^2,\label{es-u-0}
  \\
  &\frac12\frac{d}{dt}\|d\|_{L^2}^2 +\tfrac{2\mu+\nu}{\bar\rho}\|\nabla d\|_{L^2}^2
   -\tfrac{\bar{P_\rho'} +\alpha^2}{\bar\rho} \left\langle \Lambda\varrho, d\right\rangle
   -\tfrac{\bar{P_\theta'} - \beta}{\bar\rho}\left\langle \Lambda \vartheta, d\right\rangle
   \lesssim \varepsilon \|\nabla(\varrho, {\bf u}, \mathbb{E}, \vartheta,\nabla {\bf u})\|_{L^2}^2, \label{es-d-0}
 \\
 &   \frac12\frac{d}{dt}\|\mathbb{C}\|_{L^2}^2 +\tfrac{\mu}{\bar\rho}\|\nabla \mathbb{C}\|_{L^2}^2
   -\alpha^2\left\langle \Lambda (\mathbb{E}^T - \mathbb{E}), \mathbb{C}\right\rangle
   \lesssim \varepsilon \|\nabla(\varrho, {\bf u}, \mathbb{E}, \vartheta,\nabla {\bf u})\|_{L^2}^2, \label{es-omega-0}
 \\
 &
  \frac12\frac{d}{dt}\|\vartheta\|_{L^2}^2 +\tfrac\kappa{c_v\bar\rho}\|\nabla\vartheta\|_{L^2}
  ^2
  +\tfrac{\bar{P} - \beta \bar\theta}{c_v \bar\rho}\langle\diver {\bf u},
  \vartheta\rangle
  \lesssim \varepsilon \|\nabla(\varrho, {\bf u}, \vartheta,\nabla\vartheta)\|_{L^2}^2,\label{es-vartheta-0}
 \\
 &
  \frac12\frac{d}{dt}\|\mathbb{E}\|_{L^2}^2 -\langle\nabla {\bf u}, \mathbb{E}\rangle
  \lesssim \varepsilon \|\nabla({\bf u}, \mathbb{E})\|_{L^2}^2,\label{es-E-0}
  \\
  &
  \frac12\frac{d}{dt}\|\mathbb{E}^T - \mathbb{E}\|_{L^2}^2 + \langle\cur{\bf u},
  \mathbb{E}^T - \mathbb{E}\rangle
  \lesssim \varepsilon \|\nabla({\bf u}, \mathbb{E})\|_{L^2}^2, \label{es-E-alpha-0}
  \\
  &
  \frac{d}{dt}\langle \varrho, \vartheta\rangle + \bar\rho\langle\diver {\bf u}, \vartheta\rangle
  +\tfrac{\bar{P} - \beta \bar\theta}{c_v \bar\rho}\langle\diver {\bf u},
  \varrho\rangle
  +\tfrac\kappa{c_v\bar\rho}\langle\nabla\vartheta, \nabla\varrho\rangle
 \lesssim \varepsilon \|\nabla(\varrho, {\bf u}, \vartheta,\nabla\vartheta)\|_{L^2}^2,\label{es-varrho-vartheta-0}
 \\
 &\frac{d}{dt}\langle \nabla\varrho, {\bf u}\rangle
   +\tfrac{\bar{P_\rho'} +\alpha^2}{\bar\rho}\|\nabla\varrho\|_{L^2}^2
   + \tfrac{\bar{P_\theta'} - \beta}{\bar\rho}\langle\nabla\vartheta, \nabla\varrho\rangle\notag
   \\
   &\quad\le \bar\rho\|\diver {\bf u}\|_{L^2}^2
   +\tfrac\mu{\bar\rho}\langle\Delta{\bf u}, \nabla\varrho\rangle
   +\tfrac{\mu +\nu}{\bar\rho}\langle\nabla\diver {\bf u}, \nabla\varrho\rangle
   +C\varepsilon\|\nabla(\varrho, {\bf u}, \vartheta, \mathbb{E}, \nabla{\bf u})\|_{L^2}^2,\label{es-nabla-varrho-u-0}
 \\
 &\mathllap{\mbox{
and}} \notag
   \\
   &
-\frac{d}{dt}\langle\cur{\bf u}, \mathbb{E}^T - \mathbb{E}\rangle
   +\tfrac{3\alpha^2}4\|\nabla(\mathbb{E}^T - \mathbb{E})\|_{L^2}^2
   \le 3\|\nabla{\bf u}\|_{L^2}^2 +\tfrac{3\mu^2}{\alpha^2\bar\rho^2} \|\nabla^2{\bf u}\|_{L^2}^2
   +C\varepsilon\|\nabla(\varrho, \vartheta, \mathbb{E})\|_{L^2}^2. \label{es-curl-E-0}
  \end{align}

\end{lemma}

\begin{proof}

 First by taking the inner product $\langle\eqref{3eq-lineari}_1, \varrho\rangle$, and using the H\"older inequality and Sobolev's imbedding theorem, we can obtain
 \begin{equation}\nonumber
   \frac12\frac{d}{dt}\|\varrho\|_{L^2}^2 +\bar\rho\langle \diver {\bf u}, \varrho\rangle
   = -\langle {\bf u}\cdot \nabla\varrho + \varrho \diver {\bf u}, \varrho\rangle
\le \|(\varrho, {\bf u})\|_{L^3}\|\nabla(\varrho, {\bf u})\|_{L^2}\|\varrho\|_{L^6}
 \lesssim \|(\varrho, {\bf u})\|_{1}\|\nabla(\varrho, {\bf u})\|_{L^2}^2.
 \end{equation}
 Hence by the a priori assumption \eqref{E-t-priori}, we can easily get \eqref{es-varrho-0}.

 Next taking
 $\langle\eqref{3eq-lineari}_2, {\bf u}\rangle$ yields

 \begin{align}
   &\frac12\frac{d}{dt}\|{\bf u}\|_{L^2}^2
   + \frac{\mu}{\bar\rho} \|\nabla{\bf u}\|_{L^2}^2
   + \frac{\mu +\nu}{\bar\rho} \|\diver {\bf u}\|_{L^2}^2
   + \frac{\bar{P_\rho'}}{\bar\rho}\langle \nabla\varrho, {\bf u}\rangle +\frac{\bar{P_\theta'} - \beta}{\bar\rho}\langle \nabla\vartheta, {\bf u}\rangle
  - \alpha^2\langle \diver \mathbb{E}, {\bf u}\rangle\notag
  \\
  &\quad= \langle {\bf N}_2, {\bf u}\rangle\notag
 \\
  &\quad\lesssim (\|{\bf u}\|_{L^3}\|\nabla{\bf u}\|_{L^2}
  + \|(\varrho, \vartheta)\|_{L^3}\|\nabla(\varrho, \vartheta)\|_{L^2}
  + \|\varrho\|_{L^3}\|\nabla^2{\bf u}\|_{L^2}
  + \|\mathbb{E}\|_{L^3}\|\nabla\mathbb{E}\|_{L^2})\|{\bf u}\|_{L^6}\notag
  \\
  &\quad\lesssim \|(\varrho, {\bf u}, \vartheta, \mathbb{E})\|_{1}(\|\nabla(\varrho, {\bf u}, \vartheta, \mathbb{E})\|_{L^2} +\|\nabla^2{\bf u}\|_{L^2})\|\nabla{\bf u}\|_{L^2}\notag
  \\
  &\quad\lesssim \varepsilon (\|\nabla(\varrho, \vartheta, {\bf u}, \mathbb{E})\|_{L^2}^2 +\|\nabla^2{\bf u}\|_{L^2}^2),\notag
  \end{align}
 where integrating by parts and the smoothness of $P$ are used. This implies \eqref{es-u-0}.

 Similarly, the estimate \eqref{es-d-0} can be obtained by taking $\langle\eqref{4eq-com-d}_2, d\rangle$ as
 \begin{equation}\nonumber
  \begin{split}
   &\frac{1}{2}\frac{d}{dt}\|d\|_{L^2}^2
  + \frac{2\mu+\nu}{\bar\rho}\|\nabla d\|_{L^2}^2
  - \frac{\bar{P_\rho'} +\alpha^2}{\bar\rho}\langle \Lambda\varrho, d\rangle
  - \frac{\bar{P_\theta'} - \beta}{\bar\rho}\langle \Lambda\vartheta, d\rangle\\
  &\quad= \langle \Lambda^{-1}\diver {\bf N}_2
  - \frac{\alpha^2}{\bar\rho}\Lambda^{-1}\diver \diver (\varrho\mathbb{E}),d\rangle
  \\
  &\quad\lesssim \varepsilon (\|\nabla(\varrho, {\bf u}, \vartheta, \mathbb{E})\|_{L^2}^2 +\|\nabla^2{\bf u}\|_{L^2}^2).
  \end{split}
 \end{equation}
 Moreover, we can get the estimates \eqref{es-omega-0}--\eqref{es-E-0} by taking $\langle\eqref{4eq-incom-omega}_1, \mathbb{C}\rangle$, $\langle\eqref{3eq-lineari}_3, \vartheta\rangle$, $\langle\eqref{3eq-lineari}_4, \mathbb{E}\rangle$, respectively.

Taking the transpose of $\eqref{3eq-lineari}_4$ and then subtracting $\eqref{3eq-lineari}_4$ leads to
\begin{equation}\label{eq-trans-E1}
 (\mathbb{E}^T - \mathbb{E})_t + \cur{\bf u} = \mathbb{N}_4^T - \mathbb{N}_4.
\end{equation}
Hence the estimate \eqref{es-E-alpha-0} can be deduced by taking $\langle\eqref{eq-trans-E1}, \mathbb{E}^T - \mathbb{E}\rangle$.

 As in the proof of \eqref{es-u-0}, taking the summation $\langle\eqref{3eq-lineari}_1, \vartheta\rangle +\langle\eqref{3eq-lineari}_3, \varrho\rangle$ yields
 \begin{equation}\nonumber
\frac{d}{dt}\langle \varrho, \vartheta\rangle
  + \bar\rho\langle\diver {\bf u}, \vartheta\rangle
  + \frac{\bar{P} - \beta \bar\theta}{c_v \bar\rho}\langle\diver {\bf u}, \varrho\rangle
  + \frac\kappa{c_v\bar\rho}\langle\nabla\vartheta, \nabla\varrho\rangle
= \langle N_1, \vartheta\rangle + \langle N_3, \varrho\rangle
\lesssim \varepsilon (\|\nabla(\varrho, {\bf u}, \vartheta, \mathbb{E})\|_{L^2}^2 +\|\nabla^2 \vartheta\|_{L^2}^2),
 \end{equation}
 which gives rise to the estimate \eqref{es-varrho-vartheta-0}.

Integrating by parts and using \eqref{re-varrho-E}, the summation $\langle\nabla\eqref{3eq-lineari}_1, {\bf u}\rangle +\langle\eqref{3eq-lineari}_2, \nabla\varrho\rangle$ implies
 \begin{align}
 &\frac{d}{dt}\langle \nabla\varrho, {\bf u}\rangle
 + \frac{\bar{P_\rho'}}{\bar\rho}\|\nabla\varrho\|_{L^2}^2
 + \frac{\bar{P_\theta'} - \beta}{\bar\rho}\langle\nabla\vartheta, \nabla\varrho\rangle
 \notag
 \\
 & \quad= - \bar\rho\langle\nabla\diver {\bf u}, {\bf u}\rangle
 + \frac\mu{\bar\rho}\langle\Delta{\bf u}, \nabla\varrho\rangle
 + \frac{\mu +\nu}{\bar\rho}\langle\nabla\diver {\bf u}, \nabla\varrho\rangle
 + \alpha^2\langle\diver \mathbb{E}, \nabla\varrho\rangle
 + \langle\nabla N_1, {\bf u}\rangle +\langle {\bf N}_2, \nabla\varrho\rangle
 \notag
 \\
 &\quad= \bar\rho\|\diver {\bf u}\|_{L^2}^2 +\frac\mu{\bar\rho}\langle\Delta{\bf u}, \nabla\varrho\rangle
 + \frac{\mu +\nu}{\bar\rho}\langle\nabla\diver {\bf u}, \nabla\varrho\rangle
 - \alpha^2\langle\diver \diver \mathbb{E}, \varrho\rangle
 - \langle N_1, \diver {\bf u}\rangle +\langle {\bf N}_2, \nabla\varrho\rangle
 \notag
 \\
 &\quad \le  \bar\rho\|\diver {\bf u}\|_{L^2}^2
 +\frac\mu{\bar\rho}\langle\Delta{\bf u}, \nabla\varrho\rangle
 +\frac{\mu +\nu}{\bar\rho}\langle\nabla\diver {\bf u}, \nabla\varrho\rangle
 +\frac{\alpha^2}{\bar\rho} \langle \Delta\varrho, \varrho \rangle
  +\frac{\alpha^2}{\bar\rho} \langle \diver \diver (\varrho\mathbb{E}), \varrho \rangle
  \notag
  \\
  &\qquad
  +C\|(\varrho, {\bf u})\|_{L^\infty}\|\nabla(\varrho, {\bf u})\|_{L^2}\|\diver {\bf u}\|_{L^2}
  +C\|(\varrho, {\bf u}, \vartheta, \mathbb{E}, \nabla{\bf u})\|_{L^\infty}\|\nabla(\varrho, {\bf u}, \vartheta, \mathbb{E}, \nabla{\bf u})\|_{L^2}\|\nabla\varrho\|_{L^2}
  \notag
  \\
  &\quad\le \bar\rho\|\diver {\bf u}\|_{L^2}^2
 +\frac\mu{\bar\rho}\langle\Delta{\bf u}, \nabla\varrho\rangle
 +\frac{\mu +\nu}{\bar\rho}\langle\nabla\diver {\bf u}, \nabla\varrho\rangle
  - \frac{\alpha^2}{\bar\rho}\|\nabla\varrho\|_{L^2}^2
 +C\varepsilon\|\nabla(\varrho, {\bf u}, \vartheta, \mathbb{E}, \nabla{\bf u})\|_{L^2}^2,\notag
 \end{align}
which implies the estimate \eqref{es-nabla-varrho-u-0}.

Finally, in order to obtain \eqref{es-curl-E-0}, by applying the operator $\cur$ to the second equation of \eqref{3eq-lineari} and making use of \eqref{eq-E-ellip1} as in the derivation of \eqref{4eq-incom-omega}, one has
\begin{equation}\label{eq-curl-u1}
 (\cur{\bf u})_t - \frac{\mu}{\bar\rho}\Delta \cur{\bf u} + \alpha^2 \Delta(\mathbb{E}^T - \mathbb{E}) = \cur{\bf N}_2 +\alpha^2 \mathbb{S}
\end{equation}
with $\mathbb{S}$ defined in \eqref{def-S}.
Taking the summation $\langle \eqref{eq-curl-u1}, \mathbb{E}^T - \mathbb{E}\rangle + \langle\cur{\bf u}, \eqref{eq-trans-E1}\rangle$ yields
\begin{align}
 &\frac{d}{dt}\langle\cur{\bf u}, \mathbb{E}^T - \mathbb{E}\rangle
 -\frac{\mu}{\bar\rho}\langle\Delta \cur{\bf u}, \mathbb{E}^T - \mathbb{E}\rangle -\alpha^2\|\nabla(\mathbb{E}^T - \mathbb{E})\|_{L^2}^2 + \|\cur{\bf u}\|_{L^2}^2\notag
 \\
 &\quad= \langle\cur{\bf N}_2 +\alpha^2 \mathbb{S}, \mathbb{E}^T - \mathbb{E}\rangle +\langle \cur{\bf u}, \mathbb{N}_4^T - \mathbb{N}_4\rangle.\label{es-curl-E1}
 \end{align}
Since one has
\begin{align}
 &-\frac{\mu}{\bar\rho}\langle\Delta \cur{\bf u}, \mathbb{E}^T - \mathbb{E}\rangle
 = \frac{\mu}{\bar\rho}\langle\nabla \cur{\bf u}, \nabla(\mathbb{E}^T - \mathbb{E})\rangle
 \le \frac{\alpha^2}4\|\nabla(\mathbb{E}^T - \mathbb{E})\|_{L^2}^2
 + \frac{2\mu^2}{\alpha^2\bar\rho^2} \|\nabla^2{\bf u}\|_{L^2}^2,
 \label{es-curl-E2}\\
 &|\langle\cur{\bf N}_2 +\alpha^2 \mathbb{S}, \mathbb{E}^T - \mathbb{E}\rangle| \notag
 \\
 &\quad \le |\langle {\bf N}_2, \cur(\mathbb{E}^T - \mathbb{E})\rangle| +\alpha^2|\langle \mathbb{E}^{lk}\nabla_l\mathbb{E}^{ij} - \mathbb{E}^{lj}\nabla_l\mathbb{E}^{ik} - (\mathbb{E}^{lk}\nabla_l\mathbb{E}^{ji} - \mathbb{E}^{li}\nabla_l\mathbb{E}^{jk}), \nabla_k(\mathbb{E}^{ji} - \mathbb{E}^{ij})\rangle|
 \notag
 \\
 &\quad\le \|{\bf N}_2\|_{L^2}\|\cur(\mathbb{E}^T - \mathbb{E})\|_{L^2}
 + C\|\mathbb{E}\|_{L^\infty}\|\nabla\mathbb{E}\|_{L^2}^2
 \label{es-curl-E3}
 \\
 &\quad\lesssim \varepsilon\|\nabla(\varrho, {\bf u}, \vartheta, \mathbb{E}, \nabla{\bf u})\|_{L^2}^2,
 \notag
 \\
 &\mathllap{\mbox{
and}} \notag
\\&
 |\langle\cur{\bf u}, \mathbb{N}_4^T - \mathbb{N}_4\rangle|
 \lesssim \|\cur{\bf u}\|_{L^2}(\|{\bf u}\|_{L^\infty}\|\nabla\mathbb{E}\|_{L^2} +\|\mathbb{E}\|_{L^\infty}\|\nabla{\bf u}\|_{L^2})
 \lesssim \|({\bf u}, \mathbb{E})\|_{2}\|\nabla({\bf u}, \mathbb{E})\|_{L^2}^2,
 \label{es-curl-E4}
 \end{align}
plugging \eqref{es-curl-E2}--\eqref{es-curl-E4} into \eqref{es-curl-E1} and then applying the Cauchy inequality yields
\begin{equation}\nonumber
 -\frac{d}{dt}\langle\cur{\bf u}, \mathbb{E}^T - \mathbb{E}\rangle
 +\frac{3\alpha^2}4\|\nabla(\mathbb{E}^T - \mathbb{E})\|_{L^2}^2
 \le 2\|\nabla{\bf u}\|_{L^2}^2 +\frac{2\mu^2}{\alpha^2\bar\rho^2} \|\nabla^2{\bf u}\|_{L^2}^2
 + C\varepsilon\|\nabla(\varrho, {\bf u}, \vartheta, \mathbb{E}, \nabla{\bf u})\|_{L^2}^2,
\end{equation}
which combining with the smallness of $\varepsilon$ implies the estimate \eqref{es-curl-E-0}.
\end{proof}

In the following lemma, we give the estimates on $\mathbb{E}$ and its derivatives, where the proof can also be seen in \cite{HW3}:
\begin{lemma}\label{es-stab-E-en}
 Assume that \eqref{id-f} and the a priori assumption \eqref{E-t-priori} hold. Then we have

 \begin{align}
 &\|\nabla^k\mathbb{E}\|_{L^2}^2 \lesssim \|\nabla^k(\varrho, \mathbb{E}^T -\mathbb{E})\|_{L^2}^2, \quad   k=0,1,2,3,\label{es-E-order-k}\\
 &\|\nabla^3\mathbb{E}^L\|_{L^2}^2\lesssim \|\nabla^3(\varrho^L, (\mathbb{E}^T - \mathbb{E})^L)\|_{L^2}^2
   + \varepsilon\|\nabla^3(\varrho^{M+H}, \mathbb{E}^{M+H})\|_{L^2}^2, \label{es-E-order3-H-low}\\
 &\|\nabla^3\mathbb{E}^M\|_{L^2}^2
   \lesssim \|\nabla^3(\varrho^M, (\mathbb{E}^T - \mathbb{E})^M)\|_{L^2}^2
   + \varepsilon\|\nabla^3(\varrho^{L+H}, \mathbb{E}^{L+H})\|_{L^2}^2,\label{es-E-order3-H-mid}
 \end{align}
 and
 \begin{equation}\label{es-E-order3-H-high}
  \begin{split}
   \|\nabla^3\mathbb{E}^H\|_{L^2}^2
   \lesssim \|\nabla^3(\varrho^H, (\mathbb{E}^T - \mathbb{E})^H)\|_{L^2}^2
   + \varepsilon\|\nabla^3(\varrho^{L+M}, \mathbb{E}^{L+M})\|_{L^2}^2.
  \end{split}
 \end{equation}

 \end{lemma}

 \begin{proof}

 Combining \eqref{re-varrho-E} and \eqref{eq-E-ellip1} yields
\begin{equation}\label{div-E-1}
 \begin{split}
 \Delta\diver \mathbb{E}
 & = \nabla\diver \diver \mathbb{E} +\diver \cur\diver \mathbb{E}
 \\
 &= \nabla\big(-\tfrac{1}{\bar\rho}\Delta\varrho - \tfrac{1}{\bar\rho}\diver \diver (\varrho\mathbb{E})\big)
 + \diver (-\Delta(\mathbb{E}^T - \mathbb{E}) + \mathbb{S})
 \\
 & = -\tfrac{1}{\bar\rho}\nabla\Delta\varrho
 - \tfrac{1}{\bar\rho}\nabla\diver \diver (\varrho\mathbb{E})
 - \Delta\diver (\mathbb{E}^T - \mathbb{E}) + \diver \mathbb{S}.
 \end{split}
\end{equation}
Hence by using the property of the Riesz transforms and the definition \eqref{def-S} of $\mathbb{S}$, we can obtain
\begin{equation}\label{es-div-E1}
 \begin{split}
 \|\diver \mathbb{E}\|_{L^2}^2
 &\lesssim \|\nabla\varrho\|_{L^2}^2
 + \|\nabla(\mathbb{E}^T - \mathbb{E})\|_{L^2}^2
 + \|\nabla(\varrho\mathbb{E})\|_{L^2}^2
 + \|\mathbb{E}\nabla\mathbb{E}\|_{L^2}^2
 \\
 & \lesssim \|\nabla(\varrho, \mathbb{E}^T - \mathbb{E})\|_{L^2}^2
 + \|\varrho\|_{L^\infty}^2\|\nabla\mathbb{E}\|_{L^2}^2
 + \|\nabla\varrho\|_{L^3}^2\|\mathbb{E}\|_{L^6}^2
 + \|\mathbb{E}\|_{L^\infty}^2\|\nabla\mathbb{E}\|_{L^2}^2
 \\
 &\lesssim \|\nabla(\varrho, \mathbb{E}^T - \mathbb{E})\|_{L^2}^2 +\|(\varrho, \mathbb{E})\|_{2}^2 \|\nabla\mathbb{E}\|_{L^2}^2.
 \end{split}
\end{equation}
 Then from \eqref{eq-curl-E} and \eqref{es-div-E1}, we have
\begin{align}
 \|\nabla\mathbb{E}\|_{L^2}^2
 &\le \|\diver \mathbb{E}\|_{L^2}^2 +\|\cur\mathbb{E}\|_{L^2}^2
\notag
 \\
 &\lesssim \|\nabla(\varrho, \mathbb{E}^T - \mathbb{E})\|_{L^2}^2
 + \|(\varrho, \mathbb{E})\|_{2}^2 \|\nabla\mathbb{E}\|_{L^2}^2
 + \|\mathbb{E}\nabla\mathbb{E}\|_{L^2}^2\label{es-nabla-E1}
 \\
 &\lesssim \|\nabla(\varrho, \mathbb{E}^T - \mathbb{E})\|_{L^2}^2 + \|(\varrho, \mathbb{E})\|_{2}^2 \|\nabla\mathbb{E}\|_{L^2}^2,
 \notag
\end{align}
which implies \eqref{es-E-order-k} with $k=1$ under the a priori assumption \eqref{E-t-priori}.

As in the proof of \eqref{es-nabla-E1}, we have for $k=2,3$,
\begin{align}
 \|\nabla^k\mathbb{E}\|_{L^2}^2
 &\le \|\nabla^{k-1}\diver \mathbb{E}\|_{L^2}^2 +\|\nabla^{k-1}\cur\mathbb{E}\|_{L^2}^2\notag
 \\
 &\lesssim \|\nabla^{k-1}\nabla(\varrho, \mathbb{E}^T - \mathbb{E})\|_{L^2}^2
 + \|\nabla^{k-1}\diver (\varrho\mathbb{E})\|_{L^2}^2
 + \|\nabla^{k-1}(\mathbb{E}\nabla\mathbb{E})\|_{L^2}^2\notag
 \\
 &\lesssim \|\nabla^k(\varrho, \mathbb{E}^T - \mathbb{E})\|_{L^2}^2
 + \|(\varrho, \mathbb{E})_{L^\infty}^2\|\nabla^k(\varrho, \mathbb{E})\|_{L^2}^2 +\|\nabla^{k-1}\mathbb{E}\|_{L^6}^2 \|\nabla\mathbb{E}\|_{L^3}^2\notag
 \\
 &\lesssim \|\nabla^k(\varrho, \mathbb{E}^T - \mathbb{E})\|_{L^2}^2
 + \varepsilon\|\nabla^k(\varrho, \mathbb{E})\|_{L^2}^2,\notag
 \end{align}
where Lemma \ref{es-product} is used. This gives rise to \eqref{es-E-order-k} with $k=2,3$.
Moreover, by using Lemma \ref{1interpolation}, \ref{es-product} and \ref{es-Lambda1}, we have
\begin{equation}\nonumber
 \begin{split}
 \|\mathbb{E}\|_{L^2}^2
 &\le \|\Lambda^{-1}\diver \mathbb{E}\|_{L^2}^2 +\|\Lambda^{-1}\cur\mathbb{E}\|_{L^2}^2
 \\
 &\lesssim \|(\varrho, \mathbb{E}^T - \mathbb{E})\|_{L^2}^2 + \|\varrho\mathbb{E}\|_{L^2}^2
 + \|\Lambda^{-1}(\mathbb{E}\nabla\mathbb{E})\|_{L^2}^2
 \\
 &\lesssim \|(\varrho, \mathbb{E}^T - \mathbb{E})\|_{L^2}^2 + \|\varrho\|_{L^\infty}^2 \|\mathbb{E}\|_{L^2}^2 + \|\mathbb{E}\nabla\mathbb{E}\|_{L^{6/5}}^2\
 \\
 &\lesssim \|(\varrho, \mathbb{E}^T - \mathbb{E})\|_{L^2}^2 + \varepsilon \|\mathbb{E}\|_{L^2}^2,
 \end{split}
\end{equation}
which yields \eqref{es-E-order-k} with $k=0$.

Now we turn to prove \eqref{es-E-order3-H-low}. Applying the operator $\mathcal{F}^{-1}[\psi_L(\bm\xi)\mathcal{F}(\cdot)]$ to the system \eqref{div-E-1}, one can get
\begin{align*}
 \Delta\diver \mathbb{E} ^L
 & = -\tfrac{1}{\bar\rho}\nabla\Delta\varrho^L -\tfrac{1}{\bar\rho}\nabla\diver \diver (\varrho\mathbb{E})^L - \diver \Delta(\mathbb{E}^T - \mathbb{E})^L + \diver \mathbb{S}^L.
\end{align*}
By using the property of the Riesz transforms again, we have
\begin{equation}\nonumber
 \begin{split}
 \|\nabla^2\diver \mathbb{E} ^L\|_{L^2}^2
 & \lesssim \|\nabla^3\varrho^L\|_{L^2}^2 +\|\nabla^3(\mathbb{E}^T - \mathbb{E})^L\|_{L^2}^2 +\|\nabla^3(\varrho\mathbb{E})^L\|_{L^2}^2 +\|\nabla^2(\mathbb{E}\nabla\mathbb{E})^L\|_{L^2}^2
 \\
 &\lesssim \|\nabla^3(\varrho^L, (\mathbb{E}^T - \mathbb{E})^L)\|_{L^2}^2
 +\|\nabla^3(\varrho\mathbb{E})\|_{L^2}^2 +\|\nabla^2(\mathbb{E}\nabla\mathbb{E})\|_{L^2}^2
 \\
 &\lesssim \|\nabla^3(\varrho^L, (\mathbb{E}^T - \mathbb{E})^L)\|_{L^2}^2
 + \|(\varrho, \mathbb{E})\|_{2}^2 \|\nabla^3(\varrho, \mathbb{E})\|_{L^2}^2,
 \end{split}
\end{equation}
and then by using \eqref{eq-curl-E} again, one can arrive at
 \begin{equation}\nonumber
  \begin{split}
  \|\nabla^3\mathbb{E}^L\|_{L^2}^2
  &\le \|\nabla^2\diver \mathbb{E}^L\|_{L^2}^2 +\|\nabla^2\cur\mathbb{E}^L\|_{L^2}^2
  \\
  & \lesssim \|\nabla^3(\varrho^L, (\mathbb{E}^T - \mathbb{E})^L)\|_{L^2}^2
 + \|(\varrho, \mathbb{E})\|_{2}^2 \|\nabla^3(\varrho, \mathbb{E})\|_{L^2}^2
 + \|\nabla^2(\mathbb{E}\nabla\mathbb{E})\|_{L^2}^2
  \\
  & \lesssim \|\nabla^3(\varrho^L, (\mathbb{E}^T - \mathbb{E})^L)\|_{L^2}^2
 + \|(\varrho, \mathbb{E})\|_{2}^2 \|\nabla^3(\varrho, \mathbb{E})\|_{L^2}^2
 \\
 &\lesssim \|\nabla^3(\varrho^L, (\mathbb{E}^T - \mathbb{E})^L)\|_{L^2}^2
 + \varepsilon( \|\nabla^3(\varrho^{L}, \mathbb{E}^{L})\|_{L^2}^2
 + \|\nabla^3(\varrho^M, \mathbb{E}^M)\|_{L^2}^2+ \|\nabla^3(\varrho^H, \mathbb{E}^H)\|_{L^2}^2),
  \end{split}
 \end{equation}
 which by using the smallness of $\varepsilon$ implies the desired \eqref{es-E-order3-H-low}. Similarly, we can obtain the estimates \eqref{es-E-order3-H-mid}--\eqref{es-E-order3-H-high}.
 \end{proof}

\subsection{Energy Estimates $\mbox{\uppercase\expandafter{\romannumeral 1}}$ under $S_c>-1$}

\
From Lemmas \ref{a priori-sol}--\ref{es-stab-E-en}, we can derive the energy and dissipation estimates on the solution in the following:
\begin{lemma}\label{es-stab-low-order-en} Let $\bar{P_\rho'} +\alpha^2>0$ and $S_c > -1$. Assume that \eqref{id-f} and the a priori assumption \eqref{E-t-priori} hold. Then we have
 \begin{equation}\label{es-low-order-en1}
 \begin{split}
 &\|(\varrho, {\bf u}, \vartheta, \mathbb{E})\|_{L^2}^2 +C\int_0^t\|\nabla(\varrho, {\bf u}, \vartheta, \mathbb{E})(\tau)\|_{L^2}^2\,d\tau
\\
&\quad\lesssim C_0^2 + \eta_0^{-4}\|\nabla^3(\varrho^M, {\bf u}^M)\|
   _{L^2}^2
   + \eta_0^{4}\|\nabla^3(\varrho^H, {\bf u}^H)\|_{L^2}^2\\
   &\qquad
   + \int_0^t(\eta_0^{-2}\|\nabla^3({\bf u}^M, \vartheta^M)(\tau)\|_{L^2}^2 +
   \eta_0^{4}\|\nabla^4({\bf u}^H, \vartheta^H)(\tau)\|_{L^2}^2)\,d\tau.
  \end{split}
 \end{equation}
 Here $C_0$ is defined in \eqref{id-delta0}.
\end{lemma}

\begin{proof}
 We divide the proof into three cases.

\textbf{Case 1: $(\bar{P_\theta'} - \beta)(\bar{P} - \beta\bar\theta) >0 $.}

Taking the summation $\tfrac{\bar{P_\rho'} + \alpha^2}{\bar\rho^2}\times \eqref{es-varrho-0} +\eqref{es-d-0} +\eqref{es-omega-0} +\tfrac{c_v(\bar{P_\theta'} - \beta)}{\bar{P} - \beta\bar\theta}\times\eqref{es-vartheta-0} +\alpha^2\times\eqref{es-E-alpha-0}$ yields
 \begin{align}
  &\frac{d}{dt}\left\{\frac{\bar{P_\rho'} +\alpha^2}{2\bar\rho^2}\|\varrho\|_{L^2}^2 +\frac12\|d\|_{L^2}^2+\frac12\|\mathbb{C}\|_{L^2}^2 + \frac{c_v(\bar{P_\theta'} - \beta)}{2(\bar{P} - \beta\bar\theta)}\|\vartheta\|_{L^2}^2 +\frac{\alpha^2}2 \|\mathbb{E}^T - \mathbb{E}\|_{L^2}^2 \right\}\notag
  \\
  &\quad+\frac{2\mu +\nu}{\bar\rho}\|\nabla d\|_{L^2}^2
  +\frac{\mu}{\bar\rho}\|\nabla\mathbb{C}\|_{L^2}^2
  + \frac{\kappa (\bar{P_\theta'} - \beta)}{\bar\rho(\bar{P} - \beta\bar\theta)}\|\nabla\vartheta\|_{L^2}^2
  \label{es-low-order-en1-2}
  \\
  &\quad\lesssim \varepsilon(\|\nabla(\varrho, {\bf u}, \vartheta, \mathbb{E})\|_{L^2}^2 +\|\nabla^2({\bf u}, \vartheta)\|_{L^2}^2)\notag
 \\
 &\quad
  \lesssim \varepsilon(\|\nabla(\varrho, {\bf u}, \vartheta, \mathbb{E})\|_{L^2}^2 + \eta_0^{-2}\|\nabla^3({\bf u}^M, \vartheta^M)\|_{L^2}^2 + \eta_0^{4}\|\nabla^4({\bf u}^H, \vartheta^H)\|_{L^2}^2),\notag
  \end{align}
 where we have used the following inequalities derived from Lemma \ref{es-L-M-H1}
 \begin{align}
  \|\nabla^2({\bf u}, \vartheta)\|_{L^2}^2
  &\le \eta_0^2\|\nabla({\bf u}^L, \vartheta^L)\|_{L^2}^2 + \eta_0^{-2}\|\nabla^3({\bf u}^M, \vartheta^M)\|_{L^2}^2 + \eta_0^{4}\|\nabla^4({\bf u}^H, \vartheta^H)\|_{L^2}^2\notag
  \\
  &
  \le \|\nabla({\bf u}, \vartheta)\|_{L^2}^2 + \eta_0^{-2}\|\nabla^3({\bf u}^M, \vartheta^M)\|_{L^2}^2 + \eta_0^{4}\|\nabla^4({\bf u}^H, \vartheta^H)\|_{L^2}^2.\label{es-LMH-u-theta2}
  \end{align}

By using the Cauchy inequality, the smallness of $\varepsilon$ and \eqref{es-LMH-u-theta2} again, we have from \eqref{es-nabla-varrho-u-0} that
 \begin{align}
   &\frac{d}{dt}\langle \nabla\varrho, {\bf u}\rangle +\frac{\bar{P_\rho'} +\alpha^2}{\bar\rho}\|
   \nabla\varrho\|_{L^2}^2\notag
   \\
   &\quad\le \frac{\bar{P_\rho'} + \alpha^2}{4\bar\rho}\|\nabla\varrho\|_{L^2}^2
   + \frac{2({\bar{P_\theta'}} - \beta)^2}{(\bar{P_\rho'} +\alpha^2)\bar\rho}\| \nabla\vartheta\|_{L^2}^2
   + \bar\rho\|\diver {\bf u}\|_{L^2}^2
   + \frac{2(2\mu+\nu)^2}{(\bar{P_\rho'} +\alpha^2)\bar\rho}\|\nabla^2{\bf u}\|_{L^2}^2
   +C\varepsilon\|\nabla(\varrho, {\bf u}, \vartheta, \mathbb{E}, \nabla{\bf u})\|_{L^2}^2\notag
   \\
   &\quad\le \frac{\bar{P_\rho'} + \alpha^2}{2\bar\rho}\|\nabla\varrho\|_{L^2}^2
   + \frac{3({\bar{P_\theta'}} - \beta)^2}{(\bar{P_\rho'} +\alpha^2)\bar\rho}\| \nabla\vartheta\|_{L^2}^2
   + 2\bar\rho\|\nabla{\bf u}\|_{L^2}^2\notag
   + C(\eta_0^{-2}\|\nabla^3{\bf u}^M\|_{L^2}^2
   + \eta_0^{4}\|\nabla^4{\bf u}^H\|_{L^2}^2)
   +C\varepsilon\|\nabla\mathbb{E}\|_{L^2}^2,\notag
  \end{align}
 where we have let $\eta_0\le \tfrac{\sqrt{\bar{P_\rho'} +\alpha^2}\bar\rho}{2(2\mu+\nu)}$. This immediately leads to
 \begin{equation}\label{es-nabla-varrho-u-3}
\frac{d}{dt}\langle \nabla\varrho, {\bf u}\rangle + \frac{\bar{P_\rho'} + \alpha^2}{2\bar\rho}\|\nabla\varrho\|
   _{L^2}^2
\le \frac{3({\bar{P_\theta'}} - \beta)^2}{(\bar{P_\rho'} +\alpha^2)\bar\rho}\|\nabla\vartheta\|_{L^2}^2
   + 2\bar\rho\|\nabla{\bf u}\|_{L^2}^2 +C\eta_0^{-2}\| \nabla^3{\bf u}^M\|_{L^2}^2
   + C\eta_0^{4}\|\nabla^4{\bf u}^H\|_{L^2}^2
   + C\varepsilon\|\nabla\mathbb{E}\|_{L^2}^2.
 \end{equation}

Now by taking
$\eqref{es-low-order-en1-2}
+C_1\times \eqref{es-nabla-varrho-u-3}
+ C_2\times\eqref{es-curl-E-0}$ with positive numbers
$C_1 =  \min\left\{\tfrac{\mu}{8\bar\rho^2}, \tfrac{\kappa (P_\rho' + \alpha^2)}{6(\bar{P_\theta'} - \beta)(\bar{P} - \beta\bar\theta)}\right\} $ and $C_2 = \min\left\{\tfrac{\mu}{12\bar\rho}, \tfrac{\alpha^2\bar\rho}{12\mu}\right\}$, one has
\begin{align}
&\frac{d}{dt}\Bigg\{\frac{\bar{P_\rho'} +\alpha^2}{2\bar\rho^2}\|\varrho\|_{L^2}^2 +\frac12\|(d, \mathbb{C})\|_{L^2}^2 + \frac{c_v(\bar{P_\theta'} - \beta)}{2(\bar{P} - \beta\bar\theta)}\|\vartheta\|_{L^2}^2 +\frac{\alpha^2}2 \|\mathbb{E}^T - \mathbb{E}\|_{L^2}^2
  + C_1\langle \nabla\varrho, {\bf u}\rangle\notag
  - C_2\langle \cur{\bf u},
  \mathbb{E}^T - \mathbb{E}\rangle\Bigg\}
  \notag
  \\
  &+\frac{2\mu +\nu}{\bar\rho}\|\nabla d\|_{L^2}^2
  +\frac{\mu}{\bar\rho}\|\nabla\mathbb{C}\|_{L^2}^2
  + \frac{\kappa (\bar{P_\theta'} - \beta)}{\bar\rho(\bar{P} - \beta\bar\theta)}
  \|\nabla\vartheta\|_{L^2}^2
  + \frac{(\bar{P_\rho'} + \alpha^2)C_1}{2\bar\rho}\|\nabla\varrho\|_{L^2}^2
  + \frac{3\alpha^2C_2}{4}\|\nabla(\mathbb{E}^T -
  \mathbb{E})\|_{L^2}^2
  \notag
  \\
  &\quad\le C\varepsilon\|\nabla(\varrho, {\bf u}, \vartheta, \mathbb{E})\|_{L^2}^2
  + C\eta_0^{-2}\|\nabla^3({\bf u}^M, \vartheta^M)\|_{L^2}^2 + C\eta_0^{4}\|\nabla^4({\bf u}^H, \vartheta^H)\|_{L^2}^2
  +\frac{3({\bar{P_\theta'}} - \beta)^2C_1}{(\bar{P_\rho'} +\alpha^2)\bar\rho}\|\nabla\vartheta\|_{L^2}^2
  \notag
  \\
  &\qquad
  + (2\bar\rho C_1 +3C_2)\|\nabla{\bf u}\|_{L^2}^2
  + \frac{3\mu^2C_2}{\alpha^2\bar\rho^2}\|\nabla^2{\bf u}\|_{L^2}^2
  \notag
  \\
 & \quad\le C\varepsilon\|\nabla(\varrho, {\bf u}, \vartheta, \mathbb{E}^T - \mathbb{E})\|_{L^2}^2
  + C\eta_0^{-2}\|\nabla^3({\bf u}^M, \vartheta^M)\|_{L^2}^2 + C\eta_0^{4}\|\nabla^4({\bf u}^H, \vartheta^H)\|_{L^2}^2
  +\frac{\kappa (\bar{P_\theta'} - \beta)}{2\bar\rho(\bar{P} - \beta\bar\theta)}
\|\nabla\vartheta\|_{L^2}^2
  \notag
  \\
  &\qquad
  + \frac{\mu}{2\bar\rho}\|\nabla{\bf u}\|_{L^2}^2
  + \frac{\mu}{4\bar\rho}(\eta_0^2\|\nabla{\bf u}^L\|_{L^2}^2 + \eta_0^{-2}\|\nabla^3{\bf u}^M\|_{L^2}^2 + \eta_0^{4}\|\nabla^4{\bf u}^H\|_{L^2}^2),
  \notag
  \end{align}
 where \eqref{es-E-order-k} with $k=1$ is used. Then by the fact that $\|\nabla {\bf u}\|_{L^2} \le \|\nabla d\|_{L^2} + \|\nabla\mathbb{C}\|_{L^2}$, one has
\begin{align}
  &\frac{d}{dt}\Bigg\{\frac{\bar{P_\rho'} +\alpha^2}{2\bar\rho^2}\|\varrho\|_{L^2}^2 +\frac12\|(d, \mathbb{C})\|_{L^2}^2 + \frac{c_v(\bar{P_\theta'} - \beta)}{2(\bar{P} - \beta\bar\theta)}\|\vartheta\|_{L^2}^2 +\frac{\alpha^2}2 \|\mathbb{E}^T - \mathbb{E}\|_{L^2}^2
  + C_1\langle \nabla\varrho, {\bf u}\rangle
  - C_2\langle \cur{\bf u},
  \mathbb{E}^T - \mathbb{E}\rangle\Bigg\}\notag
  \\
  &
  + \frac\mu{8\bar\rho}\|\nabla{\bf u}\|_{L^2}^2
  + \frac{\kappa (\bar{P_\theta'} - \beta)}{4\bar\rho(\bar{P} - \beta\bar\theta)}
  \|\nabla\vartheta\|_{L^2}^2
  + \frac{(\bar{P_\rho'} + \alpha^2)C_1}{4\bar\rho}\|\nabla\varrho\|_{L^2}^2
  + \frac{\alpha^2C_2}{2}\|\nabla(\mathbb{E}^T -
  \mathbb{E})\|_{L^2}^2\notag
  \\
  &\quad\lesssim  \eta_0^{-2}\|\nabla^3({\bf u}^M, \vartheta^M)\|_{L^2}^2 + \eta_0^{4}\|\nabla^4({\bf u}^H, \vartheta^H)\|_{L^2}^2.
  \notag
 \end{align}
 Integrating the above inequality on the interval $[0,t]$ gives
 \begin{align}
   &\frac{\bar{P_\rho'} +\alpha^2}{2\bar\rho^2}\|\varrho\|_{L^2}^2 +\frac12\|(d, \mathbb{C})\|_{L^2}^2
   + \frac{c_v(\bar{P_\theta'} - \beta)}{2(\bar{P} - \beta\bar\theta)}\|\vartheta\|_{L^2}^2
   +\frac{\alpha^2}2 \|\mathbb{E}^T - \mathbb{E}\|_{L^2}^2
   +C\int_0^t\|\nabla(\varrho, {\bf u}, \vartheta, \mathbb{E}^T -\mathbb{E})\|_{L^2}^2\,d\tau
   \notag
   \\
   &\quad\le C\|(\varrho_0, {\bf u}_0, \vartheta_0, \mathbb{E}_0)\|_1^2
   -C_1\langle \nabla\varrho, {\bf u}\rangle
   +C_2\langle \cur{\bf u},
   \mathbb{E}^T - \mathbb{E}\rangle
   \notag
   \\
   &\qquad
   + C\int_0^t(\eta_0^{-2}\|\nabla^3({\bf u}^M, \vartheta^M)\|_{L^2}^2 +
   \eta_0^{4}\|\nabla^4({\bf u}^H, \vartheta^H)\|_{L^2}^2)\,d\tau
   \notag
   \\
   &\quad\le CC_0^2 + \frac14\|{\bf u}\|_{L^2}^2 + \frac{\alpha^2}4\|\mathbb{E}^T -\mathbb{E}\|_{L^2}^2 + C_1^2\|
   \nabla\varrho\|_{L^2}^2 + \frac{2C_2^2}{\alpha^2}\|
   \nabla{\bf u}\|_{L^2}^2
   \notag
   \\
   & \qquad+C\int_0^t(\eta_0^{-2}\|\nabla^3({\bf u}^M, \vartheta^M)\|_{L^2}^2 +
   \eta_0^{4}\|\nabla^4({\bf u}^H, \vartheta^H)\|_{L^2}^2)\,d\tau
   \notag
   \\
   &\quad\le CC_0^2 +\frac{\bar{P_\rho'} +\alpha^2}{4\bar\rho^2}\|\varrho\|_{L^2}^2
   + \frac38\|{\bf u}\|_{L^2}^2
   + \frac{\alpha^2}4\|\mathbb{E}^T -\mathbb{E}\|_{L^2}^2
   + C\eta_0^{-4}\|\nabla^3(\varrho^M, {\bf u}^M)\|_{L^2}^2
   + C\eta_0^{4}\|\nabla^3(\varrho^H, {\bf u}^H)\|_{L^2}^2
   \notag
   \\
   &\qquad+C\int_0^t(\eta_0^{-2}\|\nabla^3({\bf u}^M, \vartheta^M)\|_{L^2}^2 +
   \eta_0^{4}\|\nabla^4({\bf u}^H, \vartheta^H)\|_{L^2}^2)\,d\tau,
   \notag
   \end{align}
 where we have let $\eta_0\le \min\left\{\frac{\sqrt{\bar{P_\rho'} +\alpha^2}}{2C_1\bar\rho}, \frac{\alpha}{4C_2}\right\}$ and used Lemma \ref{es-L-M-H1} again. This together with $\| {\bf u}\|_{L^2} \le \|d\|_{L^2} + \|\mathbb{C}\|_{L^2}$ and \eqref{es-E-order-k} with $k=0$ implies that \eqref{es-low-order-en1} holds for $(\bar{P_\theta'} - \beta)(\bar{P} - \beta\bar\theta) >0 $.\\

  \textbf{Case 2: $(\bar{P_\theta'} - \beta)(\bar{P} - \beta\bar\theta) <0 $.}

First we consider $\bar{P_\theta'} - \beta > 0 >\bar{P} - \beta\bar\theta$.
By taking $C_3\times\eqref{es-varrho-0} +\eqref{es-d-0} +C_4 \times\eqref{es-vartheta-0} +C_5\times\eqref{es-varrho-vartheta-0} +C_6\times\eqref{es-nabla-varrho-u-0}$ with four positive numbers $C_i(i=3,4,5,6)$ to be determined later, one has
\begin{equation}\nonumber
 \begin{split}
  &\frac{d}{dt}\left\{\frac{C_3}{2}\|\varrho\|_{L^2}^2 +\frac12\|d\|_{L^2}^2
  + \frac{C_4}2\|\vartheta\|_{L^2}^2  +C_5\langle\varrho, \vartheta\rangle
  + C_6\langle\nabla\varrho, {\bf u}\rangle\right\}
  + \left(\frac{2\mu +\nu}{\bar\rho} - \bar\rho C_6\right)\|\nabla d\|_{L^2}^2
  \\
  & + \frac{\kappa}{c_v \bar\rho}C_4\|\nabla\vartheta\|_{L^2}^2
  + \frac{\bar{P_\rho'} +\alpha^2}{\bar\rho} C_6\|\nabla\varrho\|_{L^2}^2
  + \left( \bar\rho C_3 -\frac{\bar{P_\rho'} +\alpha^2}{\bar\rho}
  + \frac{\bar{P} - \beta\bar\theta}{c_v\bar\rho}C_5\right)\langle \diver {\bf u}, \varrho\rangle
  \\
  & +\left(-\frac{\bar{P_\theta'} - \beta}{\bar\rho}
  + \frac{\bar{P} - \beta\bar\theta}{c_v\bar\rho}C_4
  + \bar\rho C_5\right)\langle \diver {\bf u}, \vartheta\rangle
  + \left(\frac{\kappa}{c_v \bar\rho}C_5
  + \frac{\bar{P_\theta'} - \beta}{\bar\rho}C_6\right)\langle\nabla\varrho, \nabla\vartheta\rangle
  \\
  & \quad\le C\varepsilon(\|\nabla(\varrho, {\bf u}, \vartheta, \mathbb{E})\|_{L^2}^2
  + \|\nabla^2({\bf u}, \vartheta)\|_{L^2}^2)
  + \frac\mu{\bar\rho}C_6\langle\Delta{\bf u}, \nabla\varrho\rangle
  + \frac{\mu +\nu}{\bar\rho}C_6\langle\nabla\diver {\bf u}, \nabla\varrho\rangle.
  \end{split}
 \end{equation}
We claim that there exist four positive constants $C_i(i=3,4,5,6)$, such that
\begin{align}\label{ineq-C-1234}
 \begin{cases}
 C_5^2 - C_3 C_4 < 0, \smallskip
 \\
 \frac{2\mu +\nu}{\bar\rho} - \bar\rho C_6 >0, \smallskip
  \\
  \bar\rho C_3 -\frac{\bar{P_\rho'} +\alpha^2}{\bar\rho}
  + \frac{\bar{P} - \beta\bar\theta}{c_v\bar\rho}C_5 = 0, \smallskip
  \\
  -\frac{\bar{P_\theta'} - \beta}{\bar\rho}
  + \frac{\bar{P} - \beta\bar\theta}{c_v\bar\rho}C_4
+\bar\rho C_5 = 0, \smallskip
\\
 \big(\frac{\kappa}{c_v \bar\rho}C_5 +\frac{\bar{P_\theta'} - \beta}{\bar\rho}C_6\big)^2
 - \frac{4\kappa(\bar{P_\rho'} +\alpha^2)}{c_v\bar\rho^2} C_4C_6 < 0,
 \end{cases}
\end{align}
where the first and last inequalities guarantee the positive definiteness of the energy and dissipation quadratic forms, respectively; the two equalities cancel the terms involving $\langle \diver {\bf u}, \varrho\rangle$ and $\langle \diver {\bf u}, \vartheta\rangle$, while the remaining inequality preserves the viscous dissipation of $d$.

Due to the conditions that $S_c > -1$ and $\bar{P_\theta'} - \beta > 0 >\bar{P} - \beta\bar\theta$, if we let
\begin{equation}\label{de-C5}
C_5 = \frac{2c_v^2(2\mu +\nu)}{\kappa}\frac{\bar{P_\rho'} +\alpha^2}{-(\bar{P} - \beta\bar\theta)} - \frac{c_v(2\mu +\nu)}{\kappa\bar\rho^2}(\bar{P_\theta'} - \beta),
\end{equation}
 then we can derive $C_3, C_4$ from \eqref{ineq-C-1234}$_3$, \eqref{ineq-C-1234}$_4$, respectively, and one can check that such $C_3$, $C_4$ also satisfy \eqref{ineq-C-1234}$_1$. Define
\begin{equation}\nonumber
G(C_4, C_5, C_6):= \left(\frac{\kappa}{c_v \bar\rho}C_5 +\frac{\bar{P_\theta'} - \beta}{\bar\rho}C_6\right)^2
 - \frac{4\kappa(\bar{P_\rho'} +\alpha^2)}{c_v\bar\rho^2} C_4C_6.
\end{equation}
It is straightforward to check that $G(C_4, C_5, \frac{2\mu +\nu}{\bar\rho^2}) < 0$ with $C_4$ satisfying \eqref{ineq-C-1234}$_4$ and $C_5$ taken in \eqref{de-C5}. As a result, by the continuity of $G(C_4, C_5, C_6)$, there exists some positive constant $C_6$ satisfying both \eqref{ineq-C-1234}$_2$ and \eqref{ineq-C-1234}$_5$.

As a result, with the help of \eqref{ineq-C-1234}$_5$ and the Cauchy inequality, there exist positive constants $C_i(i=7,8,9)$ such that
\begin{align}
 &\frac{d}{dt}\left\{\frac{C_3}{2}\|\varrho\|_{L^2}^2 +\frac12\|d\|_{L^2}^2 +\frac{C_4}2\|\vartheta\|_{L^2}^2
 + C_5\langle\varrho, \vartheta\rangle +C_6\langle\nabla\varrho, {\bf u}\rangle\right\}
 + C_7\|\nabla d\|_{L^2}^2
 + C_8\|\nabla\vartheta\|_{L^2}^2
 + C_9\|\nabla\varrho\|_{L^2}^2\notag
  \\
  &\quad \le C\varepsilon(\|\nabla(\varrho, {\bf u}, \vartheta, \mathbb{E})\|_{L^2}^2
  + \|\nabla^2({\bf u}, \vartheta)\|_{L^2}^2)
  + \frac\mu{\bar\rho}C_6\langle\Delta{\bf u}, \nabla\varrho\rangle
  + \frac{\mu +\nu}{\bar\rho}C_6\langle\nabla\diver {\bf u}, \nabla\varrho\rangle\notag
  \\
  &\quad\le C\varepsilon(\|\nabla(\varrho, {\bf u}, \vartheta, \mathbb{E}^T - \mathbb{E})\|_{L^2}^2
  + \|\nabla^2({\bf u}, \vartheta)\|_{L^2}^2)
  + \frac{C_9}4\|\nabla\varrho\|_{L^2}^2 + \frac{(2\mu +\nu)^2C_6^2}{\bar\rho^2 C_9}\|\nabla^2{\bf u}\|_{L^2}^2.
  \label{es-messy-1-04}
  \end{align}

If $\bar{P} - \beta\bar\theta > 0 > \bar{P_\theta'} - \beta$, we can take the summation $C_3\times\eqref{es-varrho-0} +\eqref{es-d-0} +C_4 \times\eqref{es-vartheta-0} - C_{10}\times\eqref{es-varrho-vartheta-0} +C_6\times\eqref{es-nabla-varrho-u-0}$ with a positive constant $C_{10}$ defined as
$$C_{10} = \frac{2c_v^2(2\mu +\nu)}{\kappa}\frac{\bar{P_\rho'} +\alpha^2}{\bar{P} - \beta\bar\theta} + \frac{c_v(2\mu +\nu)}{\kappa\bar\rho^2}(\bar{P_\theta'} - \beta).$$
 Then by using the same arguments as above, we can also obtain \eqref{es-messy-1-04}.

The estimates for $\|\mathbb{C}\|_{L^2}$ and $\|\mathbb{E}\|_{L^2}$ can be obtained from the summation $\eqref{es-omega-0} +\alpha^2\times\eqref{es-E-alpha-0}$ as
 \begin{equation}\label{es-omega-E-0-1}
 \begin{split}
  \frac{d}{dt}\left(\frac{1}{2}\|\mathbb{C}\|_{L^2}^2 + \frac{\alpha^2}2\|\mathbb{E}^T -\mathbb{E}\|_{L^2}^2\right)
  +\frac{\mu}{\bar\rho}\|\nabla\mathbb{C}\|_{L^2}^2
  \lesssim \varepsilon(\|\nabla(\varrho, {\bf u}, \vartheta, \mathbb{E}^T - \mathbb{E})\|_{L^2}^2
  + \|\nabla^2{\bf u}\|_{L^2}^2),
  \end{split}
  \end{equation}
  where \eqref{es-E-order-k} with $k=1$ is used again.

  Therefore, by taking $C_{11} = \min\left\{C_7, \frac{\mu}{\bar\rho}\right\}$, we have from  \eqref{es-messy-1-04} and \eqref{es-omega-E-0-1} that
\begin{equation}\label{es-messy-1-4}
\begin{split}
 &\frac{d}{dt}\left\{\frac{C_3}{2}\|\varrho\|_{L^2}^2 +\frac12\|(d, \mathbb{C})\|_{L^2}^2 +\frac{C_4}2\|\vartheta\|_{L^2}^2
 + C_5\langle\varrho, \vartheta\rangle +C_6\langle\nabla\varrho, {\bf u}\rangle
 + \frac{\alpha^2}2\|\mathbb{E}^T -\mathbb{E}\|_{L^2}^2\right\}
 + C_{11}|\nabla {\bf u}\|_{L^2}^2
 \\
 &
 + \frac{C_8}2\|\nabla\vartheta\|_{L^2}^2
 + \frac{C_9}2\|\nabla\varrho\|_{L^2}^2
 \\
 &\quad \le C\varepsilon(\|\nabla({\bf u}, \mathbb{E}^T -\mathbb{E})\|_{L^2}^2
 + \|\nabla^2({\bf u}, \vartheta)\|_{L^2}^2)
 + \frac{(2\mu +\nu)^2C_6^2}{\bar\rho^2 C_9}\|\nabla^2{\bf u}\|_{L^2}^2
 \\
 & \quad\le C\varepsilon\|\nabla({\bf u}, \mathbb{E}^T -\mathbb{E})\|_{L^2}^2
 + C\varepsilon(\eta_0^2\|\nabla({\bf u}^L, \vartheta^L)\|_{L^2}^2
 + \eta_0^{-2}\|\nabla^3({\bf u}^M, \vartheta^M)\|_{L^2}^2
 + \eta_0^{4}\|\nabla^4({\bf u}^H, \vartheta^H)\|_{L^2}^2)
 \\
 &\qquad
 + \frac{(2\mu +\nu)^2C_6^2}{\bar\rho^2 C_9}(\eta_0^2\|\nabla{\bf u}^L\|_{L^2}^2
 + \eta_0^{-2}\|\nabla^3{\bf u}^M\|_{L^2}^2 +\eta_0^{4}\|\nabla^4{\bf u}^H\|_{L^2}^2),
 \end{split}
 \end{equation}
 where we  have used \eqref{es-LMH-u-theta2}, the fact that $\|{\bf u}\|_{L^2} \le \|d\|_{L^2} + \|\mathbb{C}\|_{L^2}$ and the smallness of $\varepsilon$.
 By letting $\eta_0\le \frac{\bar\rho \sqrt{C_9 C_{11}}}{4(2\mu+\nu)C_6}$ and using the smallness of $\varepsilon$ again, one has from \eqref{es-messy-1-4} that
\begin{equation}\label{es-messy-1-05}
\begin{split}
 &\frac{d}{dt}\left\{\frac{C_3}{2}\|\varrho\|_{L^2}^2 +\frac12\|(d, \mathbb{C})\|_{L^2}^2 +\frac{C_4}2\|\vartheta\|_{L^2}^2
 + C_5\langle\varrho, \vartheta\rangle +C_6\langle\nabla\varrho, {\bf u}\rangle
  + \frac{\alpha^2}2\|\mathbb{E}^T -\mathbb{E}\|_{L^2}^2\right\}
 \\
 & + \frac{C_{11}}2\|\nabla {\bf u}\|_{L^2}^2
 + \frac{C_8}4\|\nabla\vartheta\|_{L^2}^2
 + \frac{C_9}2\|\nabla\varrho\|_{L^2}^2
 \\
 &\quad\lesssim \varepsilon\|\nabla(\mathbb{E}^T - \mathbb{E})\|_{L^2}^2
 + \eta_0^{-2}\|\nabla^3({\bf u}^M, \vartheta^M)\|_{L^2}^2
 + \eta_0^{4}\|\nabla^4({\bf u}^H, \vartheta^H)\|_{L^2}^2.
 \end{split}
 \end{equation}
 Hence, multiplying \eqref{es-curl-E-0} with $\frac{C_{11} }{8}$, and then adding the resulting equality to \eqref{es-messy-1-05} yields
\begin{align}
 &\frac{d}{dt}\Bigg\{\frac{C_3}{2}\|\varrho\|_{L^2}^2 +\frac12\|(d, \mathbb{C})\|_{L^2}^2
 + \frac{C_4}2\|\vartheta\|_{L^2}^2 +C_5\langle\varrho, \vartheta\rangle
 + C_6\langle\nabla\varrho, {\bf u}\rangle
 + \frac{\alpha^2}2\|\mathbb{E}^T -\mathbb{E}\|_{L^2}^2\notag
 - \frac{C_{11} }{8} \langle\cur{\bf u}, \mathbb{E}^T - \mathbb{E}\rangle \Bigg\}
 \\
 &
 + \frac{C_{11} }{8}\|\nabla {\bf u}\|_{L^2}^2
 + \frac{C_8}4\|\nabla\vartheta\|_{L^2}^2
 + \frac{C_9}2\|\nabla\varrho\|_{L^2}^2
 + \frac{3\alpha^2 C_{11}}{32}\|\nabla(\mathbb{E}^T - \mathbb{E})\|_{L^2}^2\notag
 \\
 &\quad\le
 \frac{3\mu^2C_{11}\eta_0^2}{8\alpha^2\bar\rho^2}\|\nabla{\bf u}^L\|_{L^2}^2
   +C\varepsilon\|\nabla(\varrho, \vartheta, \mathbb{E}^T - \mathbb{E})\|_{L^2}^2
 + C(\eta_0^{-2}\|\nabla^3({\bf u}^M, \vartheta^M)\|_{L^2}^2
+ C\eta_0^{4}\|\nabla^4({\bf u}^H, \vartheta^H)\|_{L^2}^2,\notag
  \end{align}
  where we have used \eqref{es-E-order-k} with $k=1$ again.
 Subsequently, by letting $\eta_0\le \frac{\alpha\bar\rho}{\sqrt{6}\mu}$, one can get
 \begin{align}
 &\frac{d}{dt}\Bigg\{\frac{C_3}{2}\|\varrho\|_{L^2}^2 +\frac12\|(d, \mathbb{C})\|_{L^2}^2
 + \frac{C_4}2\|\vartheta\|_{L^2}^2 +C_5\langle\varrho, \vartheta\rangle
 + C_6\langle\nabla\varrho, {\bf u}\rangle
 + \frac{\alpha^2}2\|\mathbb{E}^T -\mathbb{E}\|_{L^2}^2
 - \frac{C_{11} }{8} \langle\cur{\bf u}, \mathbb{E}^T - \mathbb{E}\rangle \Bigg\}\notag
 \\
 &
 + \frac{C_{11}}{16}\|\nabla {\bf u}\|_{L^2}^2
 + \frac{C_8}8\|\nabla\vartheta\|_{L^2}^2
 + \frac{C_9}4\|\nabla\varrho\|_{L^2}^2
 + \frac{\alpha^2 C_{11}}{16}\|\nabla(\mathbb{E}^T - \mathbb{E})\|_{L^2}^2
 \notag
 \\
 &\quad\lesssim \eta_0^{-2}\|\nabla^3({\bf u}^M, \vartheta^M)\|_{L^2}^2
 + \eta_0^{4}\|\nabla^4({\bf u}^H, \vartheta^H)\|_{L^2}^2.\notag
  \end{align}
By integrating the above inequality on the interval $[0,t]$, and using the inequality \eqref{ineq-C-1234}$_1$, the Cauchy inequality and integrating by parts again, one can obtain that there exist two positive constants $C_{12}$ and $C_{13}$, such that
\begin{align}
& C_{12}\|\varrho\|_{L^2}^2 +\frac12\|(d, \mathbb{C})\|_{L^2}^2
 + C_{13}\|\vartheta\|_{L^2}^2
 + \frac{\alpha^2}2\|\mathbb{E}^T -\mathbb{E}\|_{L^2}^2
 + C\int_0^t\|\nabla (\varrho, {\bf u}, \vartheta, \mathbb{E}^T - \mathbb{E})\|_{L^2}^2\,d\tau
\notag \\
 &\quad \le CC_0^2
 + C_6\langle\varrho, \diver {\bf u}\rangle
 + \frac{C_{11} }{8} \langle\cur{\bf u}, \mathbb{E}^T - \mathbb{E}\rangle
 + C\int_0^t(\eta_0^{-2}\|\nabla^3({\bf u}^M, \vartheta^M)\|_{L^2}^2
 + \eta_0^{4}\|\nabla^4({\bf u}^H, \vartheta^H)\|_{L^2}^2)\,d\tau
 \notag\\
 &\quad\le CC_0^2 + \frac{C_{12}}{2}\|\varrho\|_{L^2}^2
 + \frac{\alpha^2}4\|\mathbb{E}^T -\mathbb{E}\|_{L^2}^2
 + \left(\frac{C_6^2}{C_{12}} +\frac{C_{11}^2}{\alpha^2}\right)\eta_0^2\|{\bf u}^L\|_{L^2}^2
 + C\eta_0^{-4}\|\nabla^3{\bf u}^M\|_{L^2}^2
 +C\eta_0^{4}\|\nabla^3{\bf u}^H\|_{L^2}^2
 \notag\\
 &\qquad+ C\int_0^t(\eta_0^{-2}\|\nabla^3({\bf u}^M, \vartheta^M)\|_{L^2}^2
 + \eta_0^{4}\|\nabla^4({\bf u}^H, \vartheta^H)\|_{L^2}^2)\,d\tau.\notag
  \end{align}
 Hence by using the relationship $\|{\bf u}\|_{L^2} \le \|d\|_{L^2} + \|\mathbb{C}\|_{L^2}$ again and letting $\displaystyle\eta_0\le \tfrac{1}{2\sqrt{\tfrac{C_6^2}{C_{12}} +\tfrac{C_{11}^2}{\alpha^2}}}$, one can conclude that \eqref{es-low-order-en1} holds for $(\bar{P_\theta'} - \beta)(\bar{P} - \beta\bar\theta) <0 $.\\

 \textbf{Case 3: $(\bar{P_\theta'} - \beta)(\bar{P} - \beta\bar\theta) =0 $.}

We only focus on the case when $\bar{P_\theta'} - \beta > 0 $ and $\bar{P} - \beta\bar\theta =0$, since the other cases can be proved in a similar way. First, due to the condition that $\bar{P} - \beta\bar\theta =0$, we can slightly modify \eqref{ineq-C-1234} as
\begin{align}\nonumber
 \begin{cases}
 C_5^2 - C_3 C_4 < 0, \smallskip
  \\
  \bar\rho C_3 -\frac{\bar{P_\rho'} +\alpha^2}{\bar\rho} = 0, \smallskip
  \\
  -\frac{\bar{P_\theta'} - \beta}{\bar\rho}
+\bar\rho C_5 = 0, \smallskip
 \\
 \frac{2\mu +\nu}{\bar\rho} - \bar\rho C_6 >0, \smallskip
\\
 \left(\frac{\kappa}{c_v \bar\rho}C_5 +\frac{\bar{P_\theta'} - \beta}{\bar\rho}C_6\right)^2
 - \frac{4\kappa(\bar{P_\rho'} +\alpha^2)}{c_v\bar\rho^2} C_4C_6 < 0.
 \end{cases}
\end{align}
 Then by taking $C_4$ large enough and using the similar arguments in the proof of Case 2, we can obtain that \eqref{es-low-order-en1} also holds for Case 3. Therefore, we finish the proof of Lemma \ref{es-stab-low-order-en}.
\end{proof}

The next lemma is devoted to investigating the energy and dissipative estimates on the third-order derivatives of the medium-frequency components of the solutions.
\begin{lemma}\label{es-stab--medium-order-en}  Let $\bar{P_\rho'} +\alpha^2>0$ and $S_c > -1$. Assume that \eqref{id-f} and the a priori assumption \eqref{E-t-priori} hold. Then we have
 \begin{equation}\label{es-mid-order-en1}
  \begin{split}
   &\|\nabla^3(\varrho^M, {\bf u}^M, \vartheta^M, \mathbb{E}^M)\|_{L^2}^2
  \le CC_0^2 + C(\eta_0)\varepsilon\sup_{0\le \tau\le t}\left(\|(\varrho, {\bf u}, \vartheta,
   \mathbb{E})(\tau)\|_{L^2}^2
   + \|\nabla^3(\varrho^H, {\bf u}^H, \vartheta^H, \mathbb{E}^H)(\tau)\|_{L^2}^2\right)
  \end{split}
 \end{equation}
 and
 \begin{equation}\label{es-mid-order-en2}
 \int_0^t\|\nabla^3(\varrho^M, {\bf u}^M, \vartheta^M, \mathbb{E}^M)(\tau)\|_{L^2}^2\,d\tau
  \le CC_0^2
   + C(\eta_0)\varepsilon \int_0^t\left[\int_0^se^{-c_6(s-\tau)}\|\nabla^3(\varrho, {\bf
   u}, \vartheta, \mathbb{E})(\tau)\|_{L^2}\,d\tau\right]^2\,ds.
 \end{equation}
 Here $c_6 = \min\{c_1, c_2\}$ and $c_1, c_2$ are defined in Lemma \ref{le-mi-ei}.
\end{lemma}
\begin{proof}
Applying the operator $\mathcal{F}^{-1}[\psi_M(\bm\xi)\mathcal{F}(\cdot)]$ to the systems \eqref{4eq-com-d} and \eqref{4eq-incom-omega} yields
\begin{align}\label{4eq-com-d-M}
 \begin{cases}
  \varrho^M_t + \bar\rho\Lambda d^M = N_1^M, \smallskip
  \\
  d^M_t - \frac{\bar{P_\rho'} +\alpha^2}{\bar\rho}\Lambda \varrho^M
  - \frac{\bar{P_\theta'} - \beta}{\bar\rho}\Lambda\vartheta^M - \frac{2\mu +\nu}{\bar\rho}\Delta d^M
  = \Lambda^{-1}\diver {\bf N}_2^M -\frac{\alpha^2}{\bar\rho}\Lambda^{-1}\diver \diver \left(\varrho\mathbb{E}\right)^M, \smallskip
  \\
  \vartheta^M_t +\frac{\bar{P} - \beta\bar\theta}{c_v \bar\rho}\Lambda d^M
  - \frac\kappa{c_v\bar\rho}\Delta \vartheta^M
  = N_3^M, \smallskip
  \\
  (\varrho^M, d^M, \vartheta^M)({\bf x},0) = (\varrho^M_0, d^M_0, \vartheta^M_0)({\bf x})
 \end{cases}
\end{align}
and
\begin{align}\label{4eq-incom-omega-M}
 \begin{cases}
  \mathbb{C}^M_t -\alpha^2\Lambda(\mathbb{E}^T -\mathbb{E})^M
  - \frac\mu{\bar\rho} \Delta \mathbb{C}^M
  = \Lambda^{-1} \cur {\bf N}_2^M
  + \alpha^2\Lambda^{-1}\mathbb{S}^M,
  \\
  (\mathbb{E}^T -\mathbb{E})^M_t +\Lambda\mathbb{C}^M
  = ({\mathbb{N}_4}^T - \mathbb{N}_4)^M,
  \\
  (\mathbb{C}^M, \mathbb{E}^M)({\bf x},0) = (\mathbb{C}^M_0, \mathbb{E}^M_0)({\bf x}).
 \end{cases}
\end{align}

By using the estimate \eqref{es-de-rho-d-theta-mid1} in Lemma \ref{li-de-L-H}, we have from \eqref{4eq-com-d-M} and \eqref{so-ex} that
\begin{equation}\label{es-M1}
\begin{split}
 & \|\nabla^3(\varrho^M, d^M, \vartheta^M)\|_{L^2}
 \\
 &\quad\lesssim e^{-c_1t} \|\nabla^3(\varrho_0^M, d_0^M, \vartheta_0^M)\|_{L^2}
+ \int_0^t e^{-c_1(t-\tau)}\|\nabla^3(N_1^M, \Lambda^{-1}\diver {\bf N}_2^M
 - \frac{\alpha^2}{\bar\rho}\Lambda^{-1}\diver \diver \left(\varrho\mathbb{E} \right)^M, N_3^M)\|_{L^2}\,d\tau.
 \end{split}
 \end{equation}
Next we estimate the nonlinear terms on the right-hand side of \eqref{es-M1} as follows. First by Lemma \ref{es-product}, Lemma \ref{infty} and Lemma \ref{es-L-M-H1}, we have
\begin{equation}\label{es-M2}
 \|\nabla^3N_1^M\|_{L^2}
 =\|\nabla^3\diver (\varrho{\bf u})^M\|_{L^2}
\le \eta_0^{-1}\|\nabla^3(\varrho{\bf u})\|_{L^2}
\lesssim \eta_0^{-1}\|(\varrho, {\bf u})\|_{L^\infty}\|\nabla^3(\varrho, {\bf u})\|_{L^2},
 \end{equation}

\begin{equation}\label{es-M3}
\begin{split}
 &\|\nabla^3(\Lambda^{-1}\diver {\bf N}_2^M -\frac{\alpha^2}{\bar\rho}\Lambda^{-1}\diver \diver \left(\varrho\mathbb{E}\right)^M)\|_{L^2}
 \\
 &\quad\lesssim \eta_0^{-1}\left\|\nabla^2\left( {\bf u}\cdot\nabla{\bf u}, \left(\frac{P_\rho'}{\rho}
 - \frac{\bar{P_\rho'}}{\bar\rho}\right)\nabla\varrho, \left(\beta\left(\frac{1}{\rho} - \frac{1}{\bar\rho}\right)
 - \left(\frac{P_\theta'}{\rho}
 - \frac{\bar{P_\theta'}}{\bar\rho}\right)\right)\nabla\vartheta, \mathbb{E}:\nabla\mathbb{E}\right) \right\|_{L^2}
 \\
 &\qquad+ \eta_0^{-2} \left\|\nabla\left(\left(\frac{1}{\rho}-\frac{1}{\bar\rho}\right)\Delta{\bf u}, \left(\frac{1}{\rho}-\frac{1}{\bar\rho}\right)\nabla\diver {\bf u} \right)\right\|_{L^2}
 +  \eta_0^{-1}\|\nabla^3(\varrho\mathbb{E})\|_{L^2}
 \\
 &\quad\lesssim (\eta_0^{-1} + \eta_0^{-2} )(\|(\varrho, {\bf u}, \vartheta, \mathbb{E})\|_{L^\infty}\|\nabla^3(\varrho, {\bf u}, \vartheta, \mathbb{E})\|_{L^2}
 + \|\nabla(\varrho, {\bf u}, \vartheta, \mathbb{E})\|_{L^3}\|\nabla^2(\varrho, {\bf u}, \vartheta, \mathbb{E})\|_{L^6})
 \\
 &\quad\le C(\eta_0)(\|(\varrho, {\bf u}, \vartheta, \mathbb{E})\|_{L^\infty} +\|\nabla(\varrho, {\bf u}, \vartheta, \mathbb{E})\|_{L^3})\|\nabla^3(\varrho, {\bf u}, \vartheta, \mathbb{E})\|_{L^2},
 \end{split}
 \end{equation}
 and similarly
 \begin{align}
 \|\nabla^3N_3^M\|_{L^2}
 &\lesssim \eta_0^{-1}\left\|\nabla^2\left( {\bf u}\cdot\nabla\vartheta, \left(\frac{\beta}{c_v}\left(\frac{\theta}{\rho}
  - \frac{\bar\theta}{\bar\rho}\right) - \frac{1}{c_v}\left(\frac{P}{\rho}
  - \frac{\bar{P}}{\bar\rho}\right)\right)\diver {\bf u}, \frac{1}{\rho}|\diver {\bf u}|^2, \frac{1}{\rho}\mathbb{D}({\bf u}):\mathbb{D}({\bf u})\right)\right\|_{L^2}\notag
 \\
 &
 \quad+ \eta_0^{-2}\left\|\nabla\left(\frac{1}{\rho}-\frac{1}{\bar\rho}\right)\Delta\vartheta\right\|_{L^2}\label{es-M4}
 \\
 &\le C(\eta_0)(\|(\varrho, {\bf u}, \vartheta)\|_{L^\infty} +\|\nabla(\varrho, {\bf u}, \vartheta)\|_{L^3})\|\nabla^3(\varrho, {\bf u}, \vartheta)\|_{L^2}.\notag
 \end{align}
 Plugging \eqref{es-M2}--\eqref{es-M4} into \eqref{es-M1} implies
 \begin{align}
   &\|\nabla^3(\varrho^M, d^M, \vartheta^M)\|_{L^2}
   \notag
    \\
   &\quad\le Ce^{-c_1t} \|\nabla^3(\varrho_0^M, d_0^M, \vartheta_0^M)\|_{L^2}
   \notag
   \\
   &\qquad+ C(\eta_0)\int_0^t e^{-c_1(t-\tau)}(\|(\varrho, {\bf u}, \vartheta, \mathbb{E})(\tau)\|_{L^\infty} +\|\nabla(\varrho, {\bf u}, \vartheta, \mathbb{E})(\tau)\|_{L^3})
   \|\nabla^3(\varrho, {\bf u}, \vartheta, \mathbb{E})(\tau)\|_{L^2}\,d\tau
   \label{es-M5}
   \\
   &\quad\le C\|\nabla^3(\varrho_0^M, d_0^M, \vartheta_0^M)\|_{L^2}
   + C(\eta_0)\varepsilon\sup_{0\le \tau\le t}\|\nabla^3(\varrho, {\bf u}, \vartheta, \mathbb{E})
   (\tau)\|_{L^2}(1 - e^{-c_1t})
   \notag
   \\
   &\quad\le CC_0
   + C(\eta_0)\varepsilon\sup_{0\le \tau\le t}\|\nabla^3(\varrho, {\bf u}, \vartheta, \mathbb{E})(\tau)\|_{L^2}.
   \notag
  \end{align}

 Similarly, by using the estimate \eqref{es-de-Omega-E-mid1} in Lemma \ref{li-de-L-H}, we
 have from \eqref{4eq-incom-omega-M} and \eqref{so-ex2} that
 \begin{align}
   &\|\nabla^3(\mathbb{C}^M, (\mathbb{E}^T -\mathbb{E})^M)\|_{L^2}\notag
   \\
   &\quad\le Ce^{-c_2t} \|\nabla^3(\mathbb{C}_0^M, \mathbb{E}_0^M)\|_{L^2}
 + C(\eta_0)\int_0^t e^{-c_2(t-\tau)} \|\nabla^3(\Lambda^{-1}\cur{\bf N}_2^M +
   \alpha^2\Lambda^{-1}\mathbb{S}^M, (\mathbb{N}_4^T - \mathbb{N}_4)^M)\|_{L^2}\,d\tau\notag
   \\
   &\quad\le CC_0 e^{-c_2t}
   + C(\eta_0)\int_0^t e^{-c_2(t-\tau)}(\|(\varrho, {\bf u}, \vartheta, \mathbb{E})(\tau)\|_{L^\infty} +\|\nabla(\varrho, {\bf u}, \vartheta, \mathbb{E})(\tau)\|_{L^3})\|
   \nabla^3(\varrho, {\bf u}, \vartheta, \mathbb{E})(\tau)\|_{L^2}\,d\tau\notag
   \\
   &\quad\le CC_0
   + C(\eta_0)\varepsilon\sup_{0\le \tau\le t}\|\nabla^3(\varrho, {\bf u}, \vartheta, \mathbb{E})(\tau)\|_{L^2}.\label{es-M6}
  \end{align}

 By using \eqref{es-E-order3-H-mid}, we derive from \eqref{es-M5} and \eqref{es-M6} that
 \begin{align}
   \|\nabla^3(\varrho^M, {\bf u}^M, \vartheta^M, \mathbb{E}^M)\|_{L^2}
   &\le\|\nabla^3(\varrho^M, {\bf u}^M, \vartheta^M, (\mathbb{E}^T -\mathbb{E})^M)\|_{L^2}
   + C\varepsilon\|\nabla^3(\varrho^{L+H}, \mathbb{E}^{L+H})\|_{L^2}\notag
   \\
   &\le\|\nabla^3(\varrho^M, d^M, \vartheta^M)\|_{L^2}
   +\|\nabla^3(\mathbb{C}^M, (\mathbb{E}^T -\mathbb{E})^M)\|_{L^2}
   + C\varepsilon\|\nabla^3(\varrho, \mathbb{E})\|_{L^2}\notag
   \\
   &\le CC_0
   + C(\eta_0)\varepsilon\sup_{0\le \tau\le t}\|\nabla^3(\varrho, {\bf u}, \vartheta, \mathbb{E})(\tau)\|_{L^2}\notag
   \\
   &\lesssim C_0
   + C(\eta_0)\varepsilon\sup_{0\le \tau\le t}(\|(\varrho, {\bf u}, \vartheta, \mathbb{E})(\tau)\|_{L^2} +\|\nabla^3(\varrho^{M+H}, {\bf u}^{M+H}, \vartheta^{M+H}, \mathbb{E}^{M+H})(\tau)\|_{L^2}),\notag
 \end{align}
 which leads to \eqref{es-mid-order-en1}.

 Furthermore, it follows from the estimates in \eqref{es-M5} and \eqref{es-M6} that
 \begin{align}
   &\int_0^t\|\nabla^3(\varrho^M, {\bf u}^M, \vartheta^M, \mathbb{E}^M)(\tau)\|_{L^2}^2\,d\tau
   \notag
   \\
   &\quad\le \int_0^t(\|\nabla^3(\varrho^M, d^M, \vartheta^M)(\tau)\|_{L^2}
   ^2 + \|\nabla^3(\mathbb{C}^M, \mathbb{E}^M)(\tau)\|_{L^2}^2)\,d\tau
   \notag
   \\
   &\quad\le C\int_0^te^{-c_6\tau} \|\nabla^3(\varrho_0^M, {\bf u}_0^M, \vartheta_0^M, \mathbb{E}
   _0^M)(\tau)\|_{L^2}^2\,d\tau
   \notag
   \\
   &\qquad + C(\eta_0)\int_0^t\left[\int_0^se^{-c_6(s-\tau)}(\|(\varrho, {\bf u}, \vartheta, \mathbb{E})(\tau)\|_{L^\infty} +\|\nabla(\varrho, {\bf u}, \vartheta, \mathbb{E})(\tau)\|_{L^3})\|\nabla^3(\varrho, {\bf
   u}, \vartheta, \mathbb{E})(\tau)\|_{L^2}d\tau\right]^2\,ds
   \notag
   \\
   &\quad\le CC_0^2
   + C(\eta_0)\varepsilon\int_0^t\left[\int_0^se^{-c_6(s-\tau)}\|\nabla^3(\varrho, {\bf
   u}, \vartheta, \mathbb{E})(\tau)\|_{L^2}d\tau\right]^2\,ds,
   \notag
\end{align}
which gives \eqref{es-mid-order-en2}.
\end{proof}

\subsection{Energy Estimates $\mbox{\uppercase\expandafter{\romannumeral 2}}$ under $S_c\neq-1$}

\
In this subsection, we estimate the high-frequency part of the highest-order derivative of the solution, which will be applied to proving both stability and the instability to the nonlinear system.

\begin{lemma}\label{es-stab--high-order-en}  Let $\bar{P_\rho'} +\alpha^2>0$. Assume that \eqref{id-f} and the a priori assumption \eqref{E-t-priori} hold. Then we have \begin{equation}\label{es-high-order-en1}
 \begin{split}
 &\|\nabla^3(\varrho^H, {\bf u}^H, \vartheta^H, (\mathbb{E}^T -\mathbb{E})^H)\|_{L^2}^2
 +C\int_0^t(\|\nabla^3(\varrho^H, (\mathbb{E}^T -\mathbb{E})^H)(\tau)\|_{L^2}^2 + \|\nabla^4({\bf u}^H, \vartheta^H)(\tau)\|_{L^2}^2)\,d\tau
\\
&\quad\lesssim C_0^2 + \varepsilon\int_0^t\|\nabla(\varrho, {\bf u}, \vartheta, \mathbb{E})(\tau)\|_{L^2}^2\,d\tau
  \end{split}
 \end{equation}
 and
 \begin{equation}\label{es-high-order-en0-1}
 \begin{split}
 \|\nabla^3(\varrho^H, {\bf u}^H, \vartheta^H, (\mathbb{E}^T - \mathbb{E})^H)\|_{L^2}^2
\lesssim e^{-Ct}\|\nabla^2(\varrho_0^H, {\bf u}_0^H, \vartheta_0^H, \mathbb{E}_0^H)\|_{1}^2
  + \varepsilon\int_0^te^{-C(t-\tau)}\|(\varrho, {\bf u}, \vartheta, \mathbb{E})\|_{L^2}^2\,d\tau.
  \end{split}
 \end{equation}

\end{lemma}

\begin{proof}

Applying the operator $\mathcal{F}^{-1}[\psi_H(\bm\xi)\mathcal{F}(\cdot)]$ to the system \eqref{4eq-com-d} yields
\begin{align}\label{3eq-lineari-H}
 \begin{cases}
 \varrho^H_t + \bar\rho\Lambda d^H = N_1^H, \smallskip
 \\
 d^H_t - \frac{\bar{P_\rho'} +\alpha^2}{\bar\rho} \Lambda\varrho^H -\frac{\bar{P_\theta'} - \beta}{\bar\rho}\Lambda\vartheta^H - \frac{2\mu +\nu}{\bar\rho}\Delta d^H = \Lambda^{-1}\diver {\bf N}_2^H -\frac{\alpha^2}{\bar\rho}\Lambda^{-1}\diver \diver (\varrho\mathbb{E})^H, \smallskip
 \\
 \vartheta^H_t +\frac{\bar{P} - \beta\theta}{c_v \bar\rho}\Lambda d^H -\frac{\kappa}{c_v\bar\rho}\Delta\vartheta^H = N_3^H, \smallskip
 \\
 (\varrho^H, d^H, \vartheta^H)({\bf x},0) =(\varrho_{0}^H, d_0^H, \vartheta_0^H)({\bf x}).
 \end{cases}
\end{align}

Taking the summation $\tfrac{\bar{P_\rho'} +\alpha^2}{\bar\rho^2}\times\langle \nabla^3\eqref{3eq-lineari-H}_1, \nabla^3\varrho^H\rangle +\langle \nabla^3\eqref{3eq-lineari-H}_2, \nabla^3d^H\rangle +\langle \nabla^3\eqref{3eq-lineari-H}_3, \nabla^3\vartheta^H\rangle $ gives
\begin{align}
 &\frac{d}{dt}\left\{\frac{\bar{P_\rho'}+\alpha^2}{2\bar\rho^2}\|\nabla^3\varrho^H\|_{L^2}^2
 + \frac12\|\nabla^3d^H\|_{L^2}^2
 + \frac12 \|\nabla^3\vartheta^H\|_{L^2}^2\right\}
  +\frac{2\mu +\nu}{\bar\rho}\|\nabla^4d^H\|_{L^2}^2
 + \frac{\kappa}{c_v \bar\rho}\|\nabla^4\vartheta^H\|_{L^2}^2
 \notag
 \\
 &
 - \left(\frac{\bar{P_\theta'} - \beta}{\bar\rho}
 - \frac{\bar{P} - \beta\theta}{c_v \bar\rho} \right)\langle\nabla^3\vartheta^H, \nabla^3\Lambda d^H\rangle
 \label{es-3eq-H1}
 \\
 &\quad\le \frac{\bar{P_\rho'} +\alpha^2}{\bar\rho^2}\langle \nabla^3N_1^H, \nabla^3\varrho^H\rangle
 + \langle \nabla^3[\Lambda^{-1}\diver {\bf N}_2^H -\frac{\alpha^2}{\bar\rho}\Lambda^{-1}\diver \diver (\varrho\mathbb{E})^H], \nabla^3d^H\rangle
 + \langle \nabla^3N_3^H, \nabla^3\vartheta^H\rangle.\notag
\end{align}
Next we estimate the inner products in \eqref{es-3eq-H1} as follows. First by the Cauchy inequality and the definition \eqref{f-H}, we have the following key estimate
\begin{equation}\label{es-3eq-H2}
\begin{split}
 &\left(\frac{\bar{P_\theta'} - \beta}{\bar\rho} - \frac{\bar{P} - \beta\theta}{c_v \bar\rho} \right)\langle\nabla^3\vartheta^H, \nabla^3\Lambda d^H\rangle \\
 &\quad\le \frac{2\mu +\nu}{4\bar\rho}\|\nabla^4 d^H\|_{L^2}^2
 +\frac{\bar\rho}{2\mu +\nu}\left(\frac{\bar{P_\theta'} - \beta}{\bar\rho} - \frac{\bar{P} - \beta\theta}{c_v \bar\rho} \right)^2\eta_0^2\|\nabla^4\vartheta^H\|_{L^2}^2
 \\
 &\quad\le \frac{2\mu +\nu}{4\bar\rho}\|\nabla^4 d^H\|_{L^2}^2
 +\frac{\kappa}{4c_v \bar\rho}\|\nabla^4\vartheta^H\|_{L^2}^2,
\end{split}
\end{equation}
where we have taken $\eta_0\le \tfrac{\sqrt{ c_v(2\mu +\nu) \kappa}}{2|c_v(\bar{P_\theta'} - \beta) - (\bar{P} - \beta\bar\theta)| +1}$. Then with the help of integrating by parts, Lemma \ref{es-product}, Lemma \ref{1commutator} and Lemma \ref{es-L-M-H1}, we can obtain
\begin{align}
  &\langle\nabla^3N_1^H, \nabla^3\varrho^H\rangle
   \notag
  \\
  &\quad= -\langle\nabla^3(\varrho\diver {\bf u})^H, \nabla^3\varrho^H\rangle
  -\langle\nabla^3({\bf u}\cdot\nabla\varrho)^H, \nabla^3\varrho^H\rangle
   \notag
  \\
  &\quad= -\langle\nabla^3(\varrho\diver {\bf u})^H, \nabla^3\varrho^H\rangle
  -\langle\nabla^3({\bf u}\cdot\nabla\varrho), \nabla^3\varrho\rangle
  +\langle\nabla^3({\bf u}\cdot\nabla\varrho), \nabla^3\varrho^{L+M}\rangle
 +\langle\nabla^3({\bf u}\cdot\nabla\varrho)^{L+M}, \nabla^3\varrho^H\rangle
   \notag
  \\
  &\quad\le \|\nabla^3(\varrho\diver {\bf u})\|_{L^2}\|\nabla^3\varrho\|_{L^2}
  - \langle{\bf u}\cdot\nabla(\nabla^3\varrho), \nabla^3\varrho\rangle -\langle[\nabla^3, {\bf u}]
  \cdot\nabla\varrho, \nabla^3\varrho\rangle
  -\langle\nabla^2({\bf u}\cdot\nabla\varrho), \diver \nabla^3\varrho^{L+M}\rangle
   \notag
  \\
  &\qquad +\|\nabla^3({\bf u}\cdot\nabla\varrho)^{L+M}\|_{L^2}\|\nabla^3\varrho^H\|_{L^2}
   \notag
  \\
  &\quad\le (\|\varrho\|_{L^\infty} + \|\nabla\varrho\|_{L^\infty})\|\nabla^3\varrho\|_{L^2}\|\nabla^3{\bf u}
  \|_{1}
   +\frac12\langle\diver {\bf u}, |\nabla^3\varrho|
  ^2\rangle
  + 2(\eta_0 +\eta_0^{-1})\times \|\nabla^2({\bf u}\cdot\nabla\varrho)\|_{L^2}\|\nabla^3\varrho\|_{L^2}
   \notag
  \\
  &\quad\le C(\eta_0)\varepsilon(\|\nabla^3(\varrho^{L+M}, {\bf u}^{L+M})\|_{L^2}^2
  +\| \nabla^3\varrho^H\|_{L^2}^2 +\|\nabla^4{\bf u}^H\|_{L^2}^2),
   \label{es-3eq-H3}
 \end{align}
where $[\nabla^3, {\bf u}]\cdot\nabla\varrho = [\nabla^3, {\bf u}^j]\nabla_j\varrho$ represents a commutator defined in Lemma \ref{1commutator}.
Furthermore, by \eqref{es-E-order3-H-high}, Lemma \ref{es-product} and Lemma \ref{infty}, we have
\begin{align}
 &\langle \nabla^3[\Lambda^{-1}\diver {\bf N}_2^H -\frac{\alpha^2}{\bar\rho}\Lambda^{-1}\diver \diver (\varrho\mathbb{E})^H], \nabla^3d^H\rangle\notag
 \\
 &\quad= -\langle\nabla^2[\Lambda^{-1}\diver {\bf N}_2^H -\frac{\alpha^2}{\bar\rho}\Lambda^{-1}\diver \diver (\varrho\mathbb{E})^H], \diver \nabla^3d^H\rangle \label{es-3eq-H4}
 \\
 &\quad\le C\|(\varrho, {\bf u}, \vartheta, \mathbb{E})\|_{3}(\|\nabla^3(\varrho, {\bf u}, \vartheta, \mathbb{E})\|_{L^2}^2
 + \|\nabla^4{\bf u}^H\|_{L^2}^2)\notag
  \\
 &\quad\le C(\eta_0)\varepsilon(\|\nabla^3(\varrho^{L+M}, {\bf u}^{L+M}, \vartheta^{L+M}, \mathbb{E}^{L+M})\|_{L^2}^2  + \|\nabla^3(\varrho^H, (\mathbb{E}^T - \mathbb{E})^H)\|_{L^2}^2
 + \|\nabla^4{\bf u}^H\|_{L^2}^2),\notag
\end{align}
and similarly
\begin{align}
 &\langle\nabla^3N_3^H, \nabla^3\vartheta^H\rangle\notag
 \\
 &\quad= -\langle\nabla^2N_3^H, \diver \nabla^3\vartheta^H\rangle \label{es-3eq-H6}
 \\
 &\quad\le C(\eta_0)\varepsilon(\|\nabla^3(\varrho^{L+M}, {\bf u}^{L+M}, \vartheta^{L+M}, \mathbb{E}^{L+M})\|_{L^2}^2
 + \|\nabla^3(\varrho^H, (\mathbb{E}^T -\mathbb{E})^H)\|_{L^2}^2
 + \|\nabla^4\vartheta^H\|_{L^2}^2).\notag
\end{align}
Then plugging \eqref{es-3eq-H2}--\eqref{es-3eq-H6} into \eqref{es-3eq-H1} implies
\begin{equation}\label{es-3eq-H1-0}
\begin{split}
 &\frac{d}{dt}\left\{\frac{\bar{P_\rho'}+\alpha^2}{2\bar\rho^2}\|\nabla^3\varrho^H\|_{L^2}^2
 + \frac12\|\nabla^3d^H\|_{L^2}^2 + \frac12\|\nabla^3\vartheta^H\|_{L^2}^2\right\}
 + \frac{3(2\mu +\nu)}{4\bar\rho}\|\nabla^4d^H\|_{L^2}^2
 + \frac{3\kappa}{4c_v \bar\rho}\|\nabla^4\vartheta^H\|_{L^2}^2
 \\
 &\quad\le C(\eta_0)\varepsilon(\|\nabla^3(\varrho^{L+M}, {\bf u}^{L+M}, \vartheta^{L+M}, \mathbb{E}^{L+M})\|_{L^2}^2 + \|\nabla^3(\varrho^H, (\mathbb{E}^T -\mathbb{E})^H)\|_{L^2}^2 +\|\nabla^4({\bf u}^H, \vartheta^H)\|_{L^2}^2).
 \end{split}
\end{equation}

Analogously, by applying the operator $\mathcal{F}^{-1}[\psi_H(\bm\xi)\mathcal{F}(\cdot)]$ to the system \eqref{4eq-incom-omega}, one yields
\begin{align}\label{4eq-incom-omega-H}
 \begin{cases}
  \mathbb{C}^H_t -\alpha^2\Lambda(\mathbb{E}^T -\mathbb{E})^H - \frac\mu{\bar\rho} \Delta \mathbb{C}^H
  = \Lambda^{-1} \cur {\bf N}_2^H +\alpha^2\Lambda^{-1}\mathbb{S}^H, \smallskip
  \\
  (\mathbb{E}^T -\mathbb{E})^H_t +\Lambda\mathbb{C}^H
  = (\mathbb{N}_4^T - \mathbb{N}_4)^H, \smallskip
  \\
  (\mathbb{C}^H, \mathbb{E}^H)({\bf x},0) = (\mathbb{C}^H_0, \mathbb{E}^H_0)({\bf x}).
\end{cases}
\end{align}
Hence taking the summation $\displaystyle\langle \nabla^3\eqref{4eq-incom-omega-H}_1, \nabla^3\mathbb{C}^H\rangle +\alpha^2\times\langle \nabla^3\eqref{4eq-incom-omega-H}_2, \nabla^3(\mathbb{E}^T -\mathbb{E})^H\rangle $ gives
\begin{align}
 &\frac{d}{dt}\left\{\frac12\|\nabla^3\mathbb{C}^H\|_{L^2}^2
 + \frac{\alpha^2}2\|\nabla^3(\mathbb{E}^T -\mathbb{E})^H\|_{L^2}^2\right\}
  +\frac{\mu}{\bar\rho}\|\nabla^4\mathbb{C}^H\|_{L^2}^2
  \notag
 \\
 &\quad = \langle \nabla^3[ \Lambda^{-1} \cur {\bf N}_2^H +\alpha^2\Lambda^{-1}\mathbb{S}^H], \nabla^3\mathbb{C}^H\rangle
 + \alpha^2\langle \nabla^3(\mathbb{N}_4^T - \mathbb{N}_4)^H, \nabla^3(\mathbb{E}^T -\mathbb{E})^H\rangle.
 \label{es-3eq-incom-H1}
\end{align}
As in the proof of \eqref{es-3eq-H4}, we can estimate the first term on the right-hand side of \eqref{es-3eq-incom-H1} as
\begin{equation}\label{es-3eq-incom-H2}
 \begin{split}
 &\langle \nabla^3[ \Lambda^{-1} \cur {\bf N}_2^H +\alpha^2\Lambda^{-1}\mathbb{S}^H], \nabla^3\mathbb{C}^H\rangle
 \\
 &\quad\le C(\eta_0)\varepsilon (\|\nabla^3(\varrho^{L+M}, {\bf u}^{L+M}, \vartheta^{L+M}, \mathbb{E}^{L+M})\|_{L^2}^2  + \|\nabla^3(\varrho^H, (\mathbb{E}^T - \mathbb{E})^H)\|_{L^2}^2
 + \|\nabla^4({\bf u}^H, \vartheta^H)\|_{L^2}^2 ).
 \end{split}
\end{equation}
And similarly by \eqref{es-E-order3-H-high}, Lemma \ref{es-product}, Lemma \ref{1commutator} and Lemma \ref{es-L-M-H1},  we have
\begin{align}
  &\langle \nabla^3(\mathbb{N}_4^T - \mathbb{N}_4)^H, \nabla^3(\mathbb{E}^T -\mathbb{E})^H\rangle
 \notag
  \\
  &\quad= -\langle\nabla^3({\bf u}\cdot\nabla(\mathbb{E}^T -\mathbb{E}))^H, \nabla^3(\mathbb{E}^T -\mathbb{E})^H\rangle
  +\langle\nabla^3((\nabla{\bf u}\mathbb{E})^T - \nabla{\bf u}\mathbb{E})^H, \nabla^3(\mathbb{E}^T -\mathbb{E})^H\rangle
  \notag
  \\
  &\quad= -\langle\nabla^3({\bf u}\cdot\nabla(\mathbb{E}^T -\mathbb{E})), \nabla^3(\mathbb{E}^T -\mathbb{E})\rangle
  +\langle\nabla^3({\bf u}\cdot\nabla(\mathbb{E}^T -\mathbb{E})), \nabla^3(\mathbb{E}^T -\mathbb{E})^{L+M}\rangle
  \notag
  \\
  &\qquad
  +\langle\nabla^3({\bf u}\cdot\nabla(\mathbb{E}^T -\mathbb{E}))^{L+M}, \nabla^3(\mathbb{E}^T -\mathbb{E})^H\rangle
  +\langle\nabla^3((\nabla{\bf u}\mathbb{E})^T - \nabla{\bf u}\mathbb{E})^H, \nabla^3(\mathbb{E}^T -\mathbb{E})^H\rangle
  \notag
  \\
  &\quad\le \langle\diver {\bf u}, |\nabla^3(\mathbb{E}^T -\mathbb{E})|^2\rangle -\langle[\nabla^3, {\bf u}]
  \cdot\nabla(\mathbb{E}^T -\mathbb{E}), \nabla^3(\mathbb{E}^T -\mathbb{E})\rangle
 \notag
  \\
  &\qquad- \langle\nabla^2({\bf u}
  \cdot\nabla(\mathbb{E}^T -\mathbb{E})), \diver \nabla^3(\mathbb{E}^T -\mathbb{E})^{L+M}\rangle
  +4\|\nabla^3({\bf u}\cdot\nabla\mathbb{E})^{L+M}\|_{L^2}\|\nabla^3\mathbb{E}^H\|
  _{L^2}
  \notag
  \\
  &\qquad
   +4\|\nabla^3(\nabla{\bf u}\mathbb{E})\|_{L^2}\|\nabla^3\mathbb{E}\|_{L^2}
  \notag
   \\
   &\quad
   \le C(\eta_0)\|({\bf u}, \mathbb{E})\|_{3}(\|\nabla^3({\bf u}, \mathbb{E})\|_{L^2}^2
   +\|\nabla^4{\bf u}\|_{L^2}^2)
   \notag
   \\
   &\quad
   \le C(\eta_0)\varepsilon(\|\nabla^3(\varrho^{L+M}, {\bf u}^{L+M}, \mathbb{E}^{L+M})\|
   _{L^2}^2
   +\|\nabla^3(\varrho^H, (\mathbb{E}^T -\mathbb{E})^H)\|_{L^2}^2
   +\|\nabla^4{\bf u}^H\|_{L^2}^2).
  \label{es-3eq-incom-H3}
  \end{align}
Then combining \eqref{es-3eq-incom-H1} with \eqref{es-3eq-incom-H2}--\eqref{es-3eq-incom-H3} leads to
\begin{equation}\label{es-3eq-incom-H4}
\begin{split}
 &\frac{d}{dt}\left\{\frac{1}{2}\|\nabla^3\mathbb{C}^H\|_{L^2}^2
 + \frac{\alpha^2}{2}\|\nabla^3(\mathbb{E}^T -\mathbb{E})^H\|_{L^2}^2\right\}
  +\frac{\mu}{\bar\rho}\|\nabla^4\mathbb{C}^H\|_{L^2}^2
 \\
 &\quad\le C(\eta_0)\varepsilon(\|\nabla^3(\varrho^{L+M}, {\bf u}^{L+M}, \vartheta^{L+M}, \mathbb{E}^{L+M})\|_{L^2}^2  + \|\nabla^3(\varrho^H, (\mathbb{E}^T - \mathbb{E})^H)\|_{L^2}^2
 + \|\nabla^4({\bf u}^H, \vartheta^H)\|_{L^2}^2).
\end{split}
\end{equation}

Next we turn to do the dissipation estimates on $\nabla^3\varrho^H$ and $\nabla^3\mathbb{E}^H$. Taking the summation $\langle\nabla^2\Lambda\eqref{3eq-lineari-H}_1, \newline\nabla^2 d^H\rangle + \langle\nabla^2\eqref{3eq-lineari-H}_2, \nabla^2\Lambda\varrho^H\rangle$ yields
\begin{align}\label{3eq-varrho-high-H}
 &-\frac{d}{dt}\langle\nabla^2\Lambda\varrho^H, \nabla^2d^H\rangle
 + \frac{\bar{P_\rho'} +\alpha^2}{\bar\rho}\|\nabla^2\Lambda\varrho^H\|_{L^2}^2\nonumber\\
 &\quad=
 \bar\rho\langle \nabla^2\Lambda^2d^H, \nabla^2d^H\rangle
 - \frac{\bar{P_\theta'} - \beta}{\bar\rho}\langle \nabla^2\Lambda\vartheta^H, \nabla^2\Lambda\varrho^H\rangle
 - \frac{2\mu +\nu}{\bar\rho}\langle \nabla^2\Delta d^H, \nabla^2\Lambda\varrho^H\rangle
 - \langle\nabla^2\Lambda N_1^H, \nabla^2d^H\rangle\nonumber\\
 &\qquad - \langle\nabla^2[\Lambda^{-1}\diver {\bf N}_2^H - \frac{\alpha^2}{\bar\rho}\Lambda^{-1}\diver \diver (\varrho\mathbb{E})^H], \nabla^2\Lambda\varrho^H\rangle.
\end{align}
Similarly as in the proof of \eqref{es-3eq-H3} and \eqref{es-3eq-H4}, by integrating by parts, the Cauchy inequality, \eqref{es-E-order3-H-high}, Lemmas \ref{es-product}--\ref{infty} and Lemma \ref{es-L-M-H1}, we can estimate the terms of the right-hand side of \eqref{3eq-varrho-high-H} as
\begin{align}
 &\bar\rho\langle \nabla^2\Lambda^2d^H, \nabla^2d^H\rangle = \bar\rho\|\nabla^3d^H\|_{L^2}^2
 \le \bar\rho\eta_0^2\|\nabla^4d^H\|_{L^2}^2
 \le \bar\rho\eta_0^2\|\nabla^4{\bf u}^H\|_{L^2}^2, \label{3eq-varrho-high-H2}
 \\
 &- \frac{\bar{P_\theta'} - \beta}{\bar\rho}\langle \nabla^2\Lambda\vartheta^H, \nabla^2\Lambda\varrho^H\rangle
 \le \frac{\bar{P_\rho'}+\alpha^2}{4\bar\rho}\|\nabla^3\varrho^H\|_{L^2}^2
 + \frac{(\bar{P_\theta'} - \beta)^2\eta_0^2}{\bar\rho(\bar{P_\rho'}+\alpha^2)}\|\nabla^4\vartheta^H\|_{L^2}^2, \label{3eq-varrho-high-H3}
 \\
 &- \frac{2\mu +\nu}{\bar\rho}\langle \nabla^2\Delta d^H, \nabla^2\Lambda\varrho^H\rangle
\le \frac{\bar{P_\rho'} +\alpha^2}{4\bar\rho}\|\nabla^3\varrho^H\|_{L^2}^2
+ \frac{(2\mu +\nu)^2}{\bar\rho (\bar{P_\rho'}+\alpha^2)}\|\nabla^4{\bf u}^H\|_{L^2}^2, \label{3eq-varrho-high-H4}
\\
&
 - \langle\nabla^2\Lambda N_1^H, \nabla^2d^H\rangle
  = \langle \nabla\Lambda N_1^H, \diver \nabla^2d^H\rangle
  \notag
  \\
  &\qquad\qquad\quad\qquad \ \ \le \|\nabla^2\diver (\varrho{\bf u})^H\|_{L^2}\|\nabla^3{\bf u}^H\|_{L^2}
  \label{3eq-varrho-high-H6}
  \\
  &\qquad\qquad\quad\qquad \ \ \le C\varepsilon(\|\nabla^3(\varrho^{L+M}, {\bf u}^{L+M})\|_{L^2}^2
  + \|\nabla^3\varrho^H\|_{L^2}^2
  + \|\nabla^4 {\bf u}^H\|_{L^2}^2),
  \notag
  \\
  &\mathllap{\mbox{ and}}
  \notag
  \\
  &
  - \langle\nabla^2[\Lambda^{-1}\diver {\bf N}_2^H - \frac{\alpha^2}{\bar\rho}\Lambda^{-1}\diver \diver (\varrho\mathbb{E})^H], \nabla^2\Lambda\varrho^H\rangle
  \notag
  \\  &\quad\le C(\eta_0)\varepsilon (\|\nabla^3(\varrho^{L+M}, {\bf u}^{L+M}, \vartheta^{L+M},
  \mathbb{E}^{L+M})\|_{L^2}^2
  + \|\nabla^3(\varrho^H, (\mathbb{E}^T - \mathbb{E})^H )\|_{L^2}^2
  + \|\nabla^4({\bf u}^H, \vartheta^H)\|_{L^2}^2 ).
  \label{3eq-varrho-high-H7}
 \end{align}
Plugging \eqref{3eq-varrho-high-H2}--\eqref{3eq-varrho-high-H7} into \eqref{3eq-varrho-high-H} and then applying the smallness of $\varepsilon$ implies
\begin{align}
  &-\frac{d}{dt}\langle\nabla^2\Lambda\varrho^H, \nabla^2d^H\rangle
 + \frac{\bar{P_\rho'} +\alpha^2}{4\bar\rho}\|\nabla^3\varrho^H\|_{L^2}^2
 \notag \\
  &\quad\le \left(\bar\rho \eta_0^2+ \frac{(2\mu+\nu)^2}{\bar\rho(\bar{P_\rho'} +\alpha^2)} + C\varepsilon\right)\|
  \nabla^4{\bf u}^H\|_{L^2}^2
  +\left(\frac{(\bar{P_\theta'} - \beta)^2\eta_0^2}{\bar\rho(\bar{P_\rho'} +\alpha^2)} + C\varepsilon\right)
  \|\nabla^4\vartheta^H\|_{L^2}^2
  \label{3eq-varrho-high-H8}
  \\
  &\qquad+C(\eta_0)\varepsilon (\|\nabla^3(\varrho^{L+M}, {\bf u}^{L+M}, \vartheta^{L+M},
  \mathbb{E}^{L+M})\|_{L^2}^2
  +\|\nabla^3(\mathbb{E}^T - \mathbb{E})^H\|_{L^2}^2 ).\notag
 \end{align}

Furthermore, applying the operator $\mathcal{F}^{-1}[\psi_H(\bm\xi)\mathcal{F}(\cdot)]$ to the equations \eqref{eq-curl-u1} and \eqref{eq-trans-E1} gives
\begin{equation}\label{eq-curl-u1-H}
 (\cur{\bf u}^H)_t - \frac{\mu}{\bar\rho}\Delta \cur{\bf u}^H + \alpha^2 \Delta(\mathbb{E}^T - \mathbb{E})^H = \cur{\bf N}_2^H +\alpha^2 \mathbb{S}^H
\end{equation}
and
\begin{equation}\label{eq-trans-E1-H}
 (\mathbb{E}^T - \mathbb{E})^H_t + \cur{\bf u}^H = (\mathbb{N}_4^T - \mathbb{N}_4)^H.
\end{equation}

With the aid of integrating by parts, one has from the summation $\langle \nabla^2\eqref{eq-curl-u1-H}, \nabla^2(\mathbb{E}^T - \mathbb{E})^H\rangle + \langle\nabla^2\cur{\bf u}^H, \newline\nabla^2\eqref{eq-trans-E1-H}\rangle$ that
\begin{equation}\nonumber
 \begin{split}
  &-\frac{d}{dt}\langle\nabla^2\cur{\bf u}^H, \nabla^2(\mathbb{E}^T
  -  \mathbb{E})^H\rangle
  +\alpha^2\|\nabla^3(\mathbb{E}^T - \mathbb{E})^H\|_{L^2}^2
  \\
  &\quad= -\frac{\mu}{\bar\rho}\langle\nabla^2\Delta \cur{\bf u}^H, \nabla^2(\mathbb{E}^T -
  \mathbb{E})^H\rangle
  + \|\nabla^2\cur{\bf u}^H\|_{L^2}^2
  - \langle\nabla^2\cur{\bf N}_2^H, \nabla^2(\mathbb{E}^T - \mathbb{E})^H\rangle
  \\
  & \qquad -\alpha^2\langle\nabla^2\mathbb{S}^H, \nabla^2(\mathbb{E}^T -
  \mathbb{E})^H\rangle - \langle\nabla^2\cur{\bf u}^H, \nabla^2(\mathbb{N}_4^T - \mathbb{N}_4)^H\rangle
  \\
  &\quad= \frac{\mu}{\bar\rho}\langle\nabla^3 \cur{\bf u}^H, \nabla^3(\mathbb{E}^T -
  \mathbb{E})^H\rangle
  + \|\nabla^2\cur{\bf u}^H\|_{L^2}^2
  + \langle\nabla\cur{\bf N}_2^H, \diver \nabla^2(\mathbb{E}^T - \mathbb{E})^H\rangle
  \\
  & \qquad +\alpha^2\langle\nabla\mathbb{S}^H, \diver \nabla^2(\mathbb{E}^T -
  \mathbb{E})^H\rangle - \langle\nabla^2\cur{\bf u}^H, \nabla^2(\mathbb{N}_4^T - \mathbb{N}_4)^H\rangle
  \\
  &\quad\le \frac{3\alpha^2}{4}\|\nabla^3(\mathbb{E}^T - \mathbb{E})^H\|_{L^2}^2
  + \frac{2\mu^2}{\alpha^2\bar\rho^2}\|\nabla^4{\bf u}^H\|_{L^2}^2 + 4\|\nabla^3{\bf u}^H\|_{L^2}^2
  + \frac{2}{\alpha^2}\|\nabla^2{\bf N}_2^H\|_{L^2}^2
  + \alpha^2\|\nabla\mathbb{S}^H\|_{L^2}^2
  + 2\|\nabla^2\mathbb{N}_4^H\|_{L^2}^2
  \\
  &\quad\le \frac{3\alpha^2}{4}\|\nabla^3(\mathbb{E}^T - \mathbb{E})^H\|_{L^2}^2
  + \left(\frac{2\mu^2}{\alpha^2\bar\rho^2} + 4\eta_0^2 +C\varepsilon\right)\|\nabla^4{\bf u}^H\|_{L^2}^2
  + C\varepsilon\|\nabla^4\vartheta^H\|_{L^2}^2
  \\
  &\qquad+ C(\eta_0)\varepsilon (\|\nabla^3(\varrho^{L+M}, {\bf u}^{L+M}, \vartheta^{L+M},
  \mathbb{E}^{L+M})\|_{L^2}^2 +\|\nabla^3 (\varrho^H, (\mathbb{E}^T -
  \mathbb{E})^H )\|_{L^2}^2 ),
 \end{split}
\end{equation}
where we have estimated the nonlinear terms similarly as in the proof of \eqref{es-3eq-H4} and \eqref{es-3eq-incom-H3}. Letting $\eta_0\le \frac{\mu}{2\alpha\bar\rho}$ implies that
\begin{align}
 &-\frac{d}{dt}\langle\nabla^2\cur{\bf u}^H, \nabla^2(\mathbb{E}^T - \mathbb{E})^H\rangle
  +\frac{\alpha^2}4\|\nabla^3(\mathbb{E}^T - \mathbb{E})^H\|_{L^2}^2\notag
  \\
 &\quad\le \left(\frac{3\mu^2}{\alpha^2\bar\rho^2} +C\varepsilon\right)\|\nabla^4{\bf u}^H\|_{L^2}^2
 + C\varepsilon\|\nabla^4\vartheta^H\|_{L^2}^2\label{es-trans-E-H}
 \\
 &
  \qquad+ C(\eta_0)\varepsilon (\|\nabla^3(\varrho^{L+M}, {\bf u}^{L+M}, \vartheta^{L+M},
  \mathbb{E}^{L+M})\|_{L^2}^2 +\|\nabla^3 (\varrho^H, (\mathbb{E}^T -
  \mathbb{E})^H )\|_{L^2}^2 ).\notag
 \end{align}

Taking the summation $\eqref{es-3eq-H1-0} +\eqref{es-3eq-incom-H4} + C_{14} \times \eqref{3eq-varrho-high-H8} + \frac{\alpha^2\bar\rho}{16\mu}\times\eqref{es-trans-E-H}$ with $C_{14} = \min\left\{1, \frac{\mu(\bar{P_\rho'} +\alpha^2)}{32(2\mu +\nu)^2}\right\}$ gives
\begin{align}
  &\frac{d}{dt}\left\{\frac{\bar{P_\rho'} +\alpha^2}{2\bar\rho^2}\|\nabla^3\varrho^H\|_{L^2}^2
  + \frac12\|\nabla^3d^H\|_{L^2}^2 + \frac12\|\nabla^3\vartheta^H\|_{L^2}^2
  + \frac12\|\nabla^3\mathbb{C}^H\|_{L^2}^2
  + \frac{\alpha^2}{2}\|\nabla^3(\mathbb{E}^T -\mathbb{E})^H\|_{L^2}^2\right.
  \notag
  \\
  &\left.\qquad
  - C_{14}\langle \nabla^2\Lambda\varrho^H, \nabla^2d^H\rangle
  - \frac{\alpha^2\bar\rho}{16\mu}\langle\nabla^2\cur{\bf u}^H, \nabla^2(\mathbb{E}^T - \mathbb{E})^H\rangle\right\}
  \notag
  \\
  &
  +\frac{\mu}{2\bar\rho}\|\nabla^4{\bf u}^H\|_{L^2}^2
  +\frac{\kappa}{2c_v \bar\rho}\|\nabla^4\vartheta^H\|_{L^2}^2
  +\frac{(\bar{P_\rho'} +\alpha^2)C_{14}}{8\bar\rho}\|\nabla^3\varrho^H\|_{L^2}^2
  +\frac{\alpha^4\bar\rho}{128\mu}\|\nabla^3(\mathbb{E}^T - \mathbb{E})^H\|_{L^2}^2
  \notag
  \\
  &\quad\lesssim \varepsilon\|\nabla^3(\varrho^{L+M}, {\bf u}^{L+M}, \vartheta^{L+M}, \mathbb{E}
  ^{L+M})\|_{L^2}^2,
  \label{es-3eq-high-H10}
 \end{align}
where we have let $\eta_0\le \min\left\{\tfrac{\sqrt{\mu}}{8\bar\rho}, \tfrac{\sqrt{\kappa(\bar{P_\rho'} +\alpha^2)}}{4\sqrt{c_v}(|\bar{P_\theta'}-\beta| +1)}\right\}$, and used $\|\nabla^4{\bf u}\|_{L^2}^2 \le \|\nabla^4d\|_{L^2}^2 +\|\nabla^4\mathbb{C}\|_{L^2}^2$.

Integrating \eqref{es-3eq-high-H10} over the interval $[0,t]$ yields
\begin{align}
  &\frac{\bar{P_\rho'} +\alpha^2}{2\bar\rho^2}\|\nabla^3\varrho^H\|_{L^2}^2
  + \frac12\|\nabla^3({\bf u}^H, \vartheta^H)\|_{L^2}^2
  + \frac{\alpha^2}{2}\|\nabla^3(\mathbb{E}^T - \mathbb{E})^H\|_{L^2}^2
   +C\int_0^t \|\nabla^3(\varrho^H, (\mathbb{E}^T - \mathbb{E})^H, \nabla{\bf u}^H, \nabla\vartheta^H)\|_{L^2}^2d\tau\notag
  \\
  &\quad\le C\|\nabla^2(\varrho_0^H, {\bf u}_0^H, \vartheta_0^H, \mathbb{E}_0^H)\|_{1}^2
  + C_{14}\langle \nabla^2\Lambda \varrho^H, \nabla^2{\bf u}^H\rangle
  + \frac{\alpha^2\bar\rho}{16\mu}\langle\nabla^2\cur{\bf u}^H, \nabla^2(\mathbb{E}^T - \mathbb{E})^H\rangle\notag
  \\
  &\qquad
  +C\varepsilon\int_0^t\|\nabla^3(\varrho^{L+M}, {\bf u}^{L+M}, \vartheta^{L+M}, \mathbb{E}
  ^{L+M})\|_{L^2}^2\,d\tau\notag
  \\
  &\quad\le CC_0^2
   +\frac14\|\nabla^3{\bf u}^H\|_{L^2}^2 + 2C_{14}^2\eta_0^2\|\nabla^3\varrho^H\|_{L^2}^2 + \frac{\alpha^4\bar\rho^2\eta_0^2}{32\mu^2}\|\nabla^3(\mathbb{E}^T - \mathbb{E})^H\|_{L^2}^2
+C(\eta_0)\varepsilon\int_0^t\|\nabla(\varrho, {\bf u}, \vartheta, \mathbb{E})\|_{L^2}^2\,d\tau,\notag
\\ \label{es-3eq-high-H1}
 \end{align}
which by letting $\eta_0\le \min\left\{\tfrac{\sqrt{\bar{P_\rho'} +\alpha^2}}{4\bar\rho C_{14}}, \frac{\mu}{\alpha\bar\rho}\right\}$ implies \eqref{es-high-order-en1}.

\

Now we turn to prove \eqref{es-high-order-en0-1}. Define
\begin{equation}\nonumber
 \begin{split}
  \mathcal{L}(t):= &\frac{\bar{P_\rho'} +\alpha^2}{2\bar\rho^2}\|\nabla^3\varrho^H\|_{L^2}^2
  + \frac12\|\nabla^3d^H\|_{L^2}^2 + \frac12\|\nabla^3\vartheta^H\|_{L^2}^2
  + \frac12\|\nabla^3\mathbb{C}^H\|_{L^2}^2
  + \frac{\alpha^2}{2}\|\nabla^3(\mathbb{E}^T -\mathbb{E})^H\|_{L^2}^2
  \\
  &
  - C_{14}\langle \nabla^2\Lambda\varrho^H, \nabla^2d^H\rangle
  - \frac{\alpha^2\bar\rho}{16\mu}\langle\nabla^2\cur{\bf u}^H, \nabla^2(\mathbb{E}^T - \mathbb{E})^H\rangle.
 \end{split}
\end{equation}
Then by the Cauchy inequality or using the estimates in \eqref{es-3eq-high-H1}, one can easily check that
\begin{equation}\label{L-app}
 \mathcal{L}(t) \approx \|\nabla^3(\varrho^H, {\bf u}^H, \vartheta^H, (\mathbb{E}^T - \mathbb{E})^H)\|_{L^2}^2.
\end{equation}
Moreover, by virtue of the fact that $\|\nabla^3({\bf u}^H, \vartheta^H)\|_{L^2} \lesssim \|\nabla^4({\bf u}^H, \vartheta^H)\|_{L^2}$, we derive from \eqref{es-3eq-high-H10} that
\begin{equation}\nonumber
 \begin{split}
  \frac{d}{dt}\mathcal{L}(t) + C\mathcal{L}(t)
  \lesssim \varepsilon\|\nabla^3(\varrho^{L+M}, {\bf u}^{L+M}, \vartheta^{L+M}, \mathbb{E}
  ^{L+M})\|_{L^2}^2.
 \end{split}
\end{equation}
By applying the Gronwall inequality, one can arrive at
\begin{equation}\label{es-3eq-high-H7}
 \begin{split}
  \mathcal{L}(t)
  &\le e^{-Ct}\mathcal{L}(0) +
  C\varepsilon\int_0^te^{-C(t-\tau)}\|\nabla^3(\varrho^{L+M}, {\bf u}^{L+M}, \vartheta^{L+M}, \mathbb{E}
  ^{L+M})(\tau)\|_{L^2}^2\,d\tau
  \\
  &
  \le e^{-Ct}\mathcal{L}(0) +
  C(\eta_0)\varepsilon\int_0^te^{-C(t-\tau)}\|(\varrho, {\bf u}, \vartheta, \mathbb{E})(\tau)\|_{L^2}^2\,d\tau,
 \end{split}
\end{equation}
which yields \eqref{es-high-order-en0-1}.
\end{proof}

\subsection{Energy Estimates $\mbox{\uppercase\expandafter{\romannumeral 3}}$ under $S_c<-1$}

\
In order to prove the instability of the nonlinear system, we need the following energy estimate:
\begin{lemma}\label{le-es-instab-en}  Let $\bar{P_\rho'} +\alpha^2>0$. Assume that \eqref{id-f} and the a priori assumption \eqref{E-t-priori} hold. Then we have
 \begin{equation}\label{es-high-order-en5}
  \|(\varrho, {\bf u}, \vartheta, \mathbb{E})\|_{3}^2
 +\int_0^t (\|\nabla(\varrho, \mathbb{E})(\tau)\|_{2}^2 + \|\nabla({\bf u}, \vartheta)(\tau)\|_{3}^2 )\,d\tau
\le CC_0^2 + C(\eta_0)\int_0^t\|(\varrho, {\bf u}, \vartheta, \mathbb{E})(\tau)\|_{L^2}^2\,d\tau.
 \end{equation}
\begin{proof}
 By taking the summation $\eqref{es-varrho-0} +\eqref{es-u-0} + \eqref{es-vartheta-0} +
 \eqref{es-E-0}$ and using the Cauchy  inequality to estimate the inner product, one can arrive at
 \begin{equation}\nonumber
  \frac12\frac{d}{dt}\|(\varrho, {\bf u}, \vartheta, \mathbb{E})\|_{L^2}^2
  \lesssim \|(\varrho, {\bf u}, \vartheta, \mathbb{E})\|_{2}^2,
 \end{equation}
 and then integrating the resulting inequality over the interval $[0, t]$ implies
\begin{equation}\label{es-high-order-en001}
\|(\varrho, {\bf u}, \vartheta, \mathbb{E})\|_{L^2}^2\lesssim C_0^2 + \int_0^t\|(\varrho, {\bf u}, \vartheta, \mathbb{E})(\tau)\|_{2}^2\,d\tau.
\end{equation}
By Lemma \ref{1interpolation}, Lemma \ref{es-L-M-H1} and \eqref{es-E-order3-H-high}, one has
 \begin{align}
   \|(\varrho, {\bf u}, \vartheta, \mathbb{E})\|_{3}^2
   &\le C\|(\varrho, {\bf u}, \vartheta, \mathbb{E})\|_{L^2}^2 + C\|\nabla^3(\varrho, {\bf u}, \vartheta, \mathbb{E})\|_{L^2}^2
   \notag
    \\
   &\le C(\eta_0)\|(\varrho, {\bf u}, \vartheta, \mathbb{E})\|_{L^2}^2
   + C\|\nabla^3(\varrho^H, {\bf u}^H, \vartheta^H, (\mathbb{E}^T - \mathbb{E})^H)\|_{L^2}^2,\label{es-high-order-en002}
  \end{align}
and similarly
 \begin{equation}\label{es-high-order-en003}
  \begin{split}
   &\int_0^t (\|\nabla(\varrho, \mathbb{E})(\tau)\|_{2}^2 + \|\nabla({\bf u}, \vartheta)(\tau)\|_{3}^2 )\,d\tau
    \\
   &\quad\le C(\eta_0)\int_0^t\|(\varrho, {\bf u}, \vartheta, \mathbb{E})(\tau)\|_{L^2}^2\,d\tau
   + C(\eta_0)\int_0^t (\|\nabla^3(\varrho^H, \mathbb{E}^H)(\tau)\|_{L^2}^2 + \|\nabla^4({\bf u}^H, \vartheta^H)(\tau)\|_{L^2}^2 )\,d\tau.
  \end{split}
 \end{equation}
By \eqref{es-high-order-en1} and \eqref{es-high-order-en001}--\eqref{es-high-order-en003}, one has
 \begin{equation}\nonumber
  \begin{split}
   &\|(\varrho, {\bf u}, \vartheta, \mathbb{E})\|_{3}^2
 +\int_0^t (\|\nabla(\varrho, \mathbb{E})(\tau)\|_{2}^2 + \|\nabla({\bf u}, \vartheta)(\tau)\|_{3}^2 )\,d\tau   \\
   &\quad\le C(\eta_0)\|(\varrho, {\bf u}, \vartheta, \mathbb{E})\|_{L^2}^2
   + C\|\nabla^3(\varrho^H, {\bf u}^H, \vartheta^H, (\mathbb{E}^T - \mathbb{E})^H)\|_{L^2}^2
   \\
   &
   \qquad +C\int_0^t\|(\varrho, {\bf u}, \vartheta, \mathbb{E})(\tau)\|_{L^2}^2\,d\tau
   + C\int_0^t (\|\nabla^3(\varrho^H, \mathbb{E}^H)(\tau)\|_{L^2}^2 + \|\nabla^4({\bf u}^H, \vartheta^H)(\tau)\|_{L^2}^2 )\,d\tau
   \\
   &\quad\le CC_0^2 + C\int_0^t\|(\varrho, {\bf u}, \vartheta, \mathbb{E})(\tau)\|_{2}^2d\tau+ C\varepsilon \int_0^t\|\nabla(\varrho, {\bf u}, \vartheta, \mathbb{E})(\tau)\|_{L^2}^2\,d\tau
   \\
   &\quad\le CC_0^2 +C(\eta_0) \int_0^t\|(\varrho, {\bf u}, \vartheta, \mathbb{E})(\tau)\|_{L^2}
   ^2d\tau
   + C\eta_0^2\int_0^t(\|\nabla^3(\varrho^H, \mathbb{E}^H)(\tau)\|_{L^2}^2 + \|\nabla^4({\bf u}^H,
   \vartheta^H) (\tau)\|_{L^2}^2)\,d\tau,
  \end{split}
 \end{equation}
 which gives rise to \eqref{es-high-order-en5} by letting $\eta_0$ be small enough.
\end{proof}

\end{lemma}

\section{Global Well-posedness under $S_c>-1$}

This section is devoted to showing the global existence and time decay rates of the solution stated in Theorem \ref{1mainth}. It is well known that the global existence of solutions can be established by combining the local existence result with a priori estimates. Local strong solutions can be obtained by a standard argument as in \cite{K, KK}. Global solutions then follow from the local existence and the a priori estimate via the standard continuity argument. Furthermore, we will show time decay rates for the solution and its derivatives up to the third order by applying the low-, medium-, and high-frequency decomposition of the solution, along with the spectral analysis of the linear systems and the energy estimates. In summary, we will present the a priori estimates and the optimal decay rates in the following subsections, and then complete the proof of Theorem \ref{1mainth}.

\subsection{Global Solutions}

\
In order to prove the a priori estimates on the solution, besides the energy and dissipation estimates in Lemma \ref{es-stab-low-order-en}, Lemma \ref{es-stab--medium-order-en} and Lemma \ref{es-stab--high-order-en} of the previous section, we need more precise estimates of the right-hand side of \eqref{es-mid-order-en2} in Lemma \ref{es-stab--medium-order-en}. To this end, we intend to derive the time decay rates of $\|\nabla^3(\varrho, \mathbb{E})(\tau)\|_{L^2}$.
Define the time-weighted energy functional
\begin{equation}\label{M0-1}
 \mathcal{M}_1(t)
 = \sup_{0\le \tau\le t}(1+\tau)^{\frac 32}\|\nabla^3(\varrho, {\bf u},
 \vartheta, \mathbb{E})(\tau)\|_{L^2}.
\end{equation}
Moreover, we obtain the decay rates for the third-order derivatives of the solution as follows:
\begin{lemma}\label{es-stab-low-order-en-mid} Suppose that $\bar{P_\rho'} +\alpha^2>0$, $S_c > -1$ and \eqref{id-f} holds.
 Under the a priori assumption \eqref{E-t-priori}, we have that
 \begin{equation}\label{3-order-decay1-M}
  \mathcal{M}_1(t)
   \lesssim C_0 +\int_0^t\|\nabla(\varrho, {\bf u}, \vartheta, \mathbb{E})(\tau)\|_{2}\|\nabla(\varrho, {\bf u}, \vartheta, \mathbb{E})(\tau)\|_{L^2}\,d\tau
 \lesssim C_0 + \varepsilon\int_0^t\|\nabla(\varrho, {\bf u},
 \vartheta, \mathbb{E})(\tau)\|_{L^2}\,d\tau.
 \end{equation}
 Here $C_0$ is defined in \eqref{id-delta0}.
\end{lemma}
\begin{proof}
According to the different frequencies, we divide the proof into three parts.
First by applying the estimates \eqref{es-de-rho-d-theta-low1} with $k=1$ and \eqref{es-de-rho-d-theta-low1-L2} with $k=3$ in Lemma \ref{li-de-L-H}, we have from \eqref{so-ex} that
\begin{equation}\label{le-es-highorder-L-rho-d-theta1-L2}
 \begin{split}
  \|\nabla^3(\varrho^L, d^L, \vartheta^L)\|_{L^2}
  &
  \lesssim (1+t)^{-\frac32}\|(\varrho_0^L, d_0^L, \vartheta_0^L)\|_{L^2}
  +\int_0^t\|\nabla^3(e^{(t-\tau)\mathbb{A}}\ast \mathcal{N}_1^L(\tau))\|_{L^2}\,d\tau
  \\
  &
  \lesssim C_0(1+t)^{-\frac32}
  + \int_0^\frac{t}{2} (1+t-\tau)^{-\frac32}\|\mathcal{N}_1^L(\tau)\|_{L^2}\,d\tau
  + \int_\frac{t}{2}^t (1+t-\tau)^{-\frac54}\|\widehat{\nabla^2\mathcal{N}_1^L}(\tau)\|_{L^\infty}\,d\tau,
  \end{split}
  \end{equation}
where we have used $\nabla^me^{(t-\tau)\mathbb{A}}\ast\mathcal{N}_1(\tau) = \nabla^ke^{(t-\tau)\mathbb{A}}\ast\nabla^{m-k}\mathcal{N}_1(\tau)$ for $1\le k\le m$.
By Lemma \ref{1interpolation} and Lemma \ref{es-product}, we have from the definition \eqref{def-N1} of $\mathcal{N}_1$ that
\begin{equation}\label{le-es-highorder-L-rho-d-theta1-L2-1}
 \begin{split}
  \|\mathcal{N}_1^L(\tau)\|_{L^2}
  &\lesssim \|(N_1^L, {\bf N}_2^L, \diver (\varrho\mathbb{E})^L, N_3^L)\|_{L^2}
  \\
  &
  \lesssim \|(\varrho, {\bf u}, \vartheta, \mathbb{E})\|_{L^\infty}
  (\|\nabla(\varrho, {\bf u}, \vartheta, \mathbb{E})\|_{L^2} +\|\nabla^2({\bf u}, \vartheta)\|_{L^2})
  \\
  &\lesssim \|\nabla(\varrho, {\bf u}, \vartheta, \mathbb{E})\|_{2}\|\nabla(\varrho, {\bf u}, \vartheta, \mathbb{E})\|_{L^2}.
  \end{split}
  \end{equation}
And by the Hausdorff--Young inequality, the H\"older inequality, Lemma \ref{1interpolation} and Lemma \ref{infty}, we have
\begin{equation}\label{le-es-highorder-L-rho-d-theta1-L2-2}
 \begin{split}
  \|\widehat{\nabla^2\mathcal{N}_1^L}(\tau)\|_{L^\infty}
    &\lesssim \|\nabla^2(N_1^L, {\bf N}_2^L, \diver (\varrho\mathbb{E})^L, N_3^L)\|_{L^1}
  \\
  &
  \lesssim \|\nabla^2(\varrho\nabla\varrho, {\bf u}\nabla\varrho, \vartheta\nabla\varrho, \varrho\nabla{\bf u}, {\bf u}\nabla{\bf u}, \vartheta\nabla{\bf u}, \mathbb{E}\nabla{\bf u}, \varrho\nabla\vartheta, {\bf u}\nabla\vartheta, \vartheta\nabla\vartheta, {\bf u}\nabla\mathbb{E}, \mathbb{E}\nabla\mathbb{E})\|_{L^1}
  \\
  &\quad +\|\nabla(\varrho\nabla^2{\bf u}, \varrho\nabla^2\vartheta, |\nabla{\bf u}|^2)\|_{L^1}
  \\
  &
  \lesssim \varepsilon\|\nabla^3(\varrho, {\bf u}, \vartheta, \mathbb{E})\|_{L^2}.
  \end{split}
  \end{equation}
Then plugging \eqref{le-es-highorder-L-rho-d-theta1-L2-1}--\eqref{le-es-highorder-L-rho-d-theta1-L2-2} into \eqref{le-es-highorder-L-rho-d-theta1-L2}, one can arrive at
\begin{align}
  \|\nabla^3(\varrho^L, d^L, \vartheta^L)\|_{L^2}
  &
  \lesssim C_0(1+t)^{-\frac32}
  + (1+t)^{-\frac32}\int_0^\frac{t}{2}\|\nabla(\varrho, {\bf u}, \vartheta, \mathbb{E})(\tau)\|_{2}\|\nabla(\varrho, {\bf u}, \vartheta, \mathbb{E})(\tau)\|_{L^2}\,d\tau\notag
  \\
  &\quad
  + \int_\frac{t}{2}^t (1+t-\tau)^{-\frac54}\varepsilon\|\nabla^3(\varrho, {\bf u}, \vartheta, \mathbb{E})(\tau)\|_{L^2}\,d\tau\notag
  \\
  &
  \lesssim C_0(1+t)^{-\frac32}
  + (1+t)^{-\frac32}\int_0^\frac{t}{2}\|\nabla(\varrho, {\bf u}, \vartheta, \mathbb{E})(\tau)\|_{2}\|\nabla(\varrho, {\bf u}, \vartheta, \mathbb{E})(\tau)\|_{L^2}\,d\tau\label{le-es-highorder-L-rho-d-theta1-L2-3}
  \\
  &\quad  + \varepsilon\int_\frac{t}{2}^t (1+t-\tau)^{-\frac54} (1+\tau)^{-\frac32}\mathcal{M}_1(\tau)\,d\tau \notag
   \\
  &
  \lesssim (1+t)^{-\frac32} (C_0
  +\int_0^t\|\nabla(\varrho, {\bf u}, \vartheta, \mathbb{E})(\tau)\|_{2}\|\nabla(\varrho, {\bf u}, \vartheta, \mathbb{E})(\tau)\|_{L^2}\,d\tau+ \varepsilon\mathcal{M}_1(t)),\notag
  \end{align}
 where the definition \eqref{M0-1} and the monotonicity of $\mathcal{M}_1(t)$ are used.

 Similarly as in the proof of \eqref{le-es-highorder-L-rho-d-theta1-L2}--\eqref{le-es-highorder-L-rho-d-theta1-L2-2}, by using the estimates \eqref{es-de-Omega-E-low1} and \eqref{es-de-Omega-E-low1-L2} in Lemma \ref{li-de-L-H}, the definition \eqref{def-N2} of $\mathcal{N}_2$ and the definition \eqref{def-S} of $\mathbb{S}$, we have from \eqref{so-ex2} that
\begin{align}
  &\|\nabla^3(\mathbb{C}^L, (\mathbb{E}^T - \mathbb{E})^L)\|_{L^2}\notag
  \\
  &\quad
  \lesssim (1+t)^{-\frac32}\|(\mathbb{C}_0^L, \mathbb{E}_0^L)\|_{L^2}
 + \int_0^\frac{t}{2} (1+t-\tau)^{-\frac32}\|\mathcal{N}_2^L(\tau)\|
  _{L^2}\,d\tau
  + \int_\frac{t}{2}^t (1+t-\tau)^{-\frac54}\|\widehat{\nabla^2\mathcal{N}_2^L}(\tau)\|_{L^\infty}\,d\tau\notag
  \\
  &\quad
  \lesssim C_0(1+t)^{-\frac32}
  + \int_0^\frac{t}{2} (1+t-\tau)^{-\frac32}\|({\bf N}_2^L, \Lambda^{-1}\mathbb{S}^L, \mathbb{N}_4^L)(\tau)\|_{L^2}\,d\tau\notag
  \\
  &\qquad
  + \int_\frac{t}{2}^t (1+t-\tau)^{-\frac54}\|\nabla^3[{\bf N}_2, \mathbb{E}^{li}\nabla_l\mathbb{E}^{jk}, \mathbb{N}_4](\tau)\|
  _{L^1}\,d\tau\notag
  \\
  &\quad\lesssim (1+t)^{-\frac32} (C_0
  +\int_0^t\|\nabla(\varrho, {\bf u}, \vartheta, \mathbb{E})(\tau)\|_{2}\|\nabla(\varrho, {\bf u}, \vartheta, \mathbb{E})(\tau)\|_{L^2}\,d\tau + \varepsilon\mathcal{M}_1(t)).
  \label{le-es-highorder-L-Omega-E1-L2}
   \end{align}

Consequently, it follows from \eqref{le-es-highorder-L-rho-d-theta1-L2-3} and \eqref{le-es-highorder-L-Omega-E1-L2} that
\begin{align}
  &\|\nabla^3(\varrho^L, {\bf u}^L, \vartheta^L, (\mathbb{E}^T - \mathbb{E})^L)\|_{L^2}
  \notag
  \\
  &
  \lesssim \|\nabla^3(\varrho^L, d^L, \vartheta^L)\|_{L^2}
  + \|\nabla^3(\mathbb{C}^L, (\mathbb{E}^T - \mathbb{E})^L)\|_{L^2}
  \label{le-es-highorder-low-L2}
  \\
  &\lesssim (1+t)^{-\frac32} (C_0
  +\int_0^t\|\nabla(\varrho, {\bf u}, \vartheta, \mathbb{E})(\tau)\|_{2}\|\nabla(\varrho, {\bf u}, \vartheta, \mathbb{E})(\tau)\|_{L^2}\,d\tau + \varepsilon\mathcal{M}_1(t)).\notag
 \end{align}

In order to get the medium-frequency estimates, from the estimates in \eqref{es-M5} and \eqref{es-M6}, we can derive that
\begin{equation}\label{es-de-highorder-mid1-L2}
 \begin{split}
  \|\nabla^3(\varrho^M, {\bf u}^M, \vartheta^M, (\mathbb{E}^T - \mathbb{E})^M)\|_{L^2}
  &\lesssim \|\nabla^3(\varrho^M, d^M, \vartheta^M)\|_{L^2}
  + \|\nabla^3(\mathbb{C}^M, (\mathbb{E}^T - \mathbb{E})^M)\|_{L^2}
  \\
  &
  \lesssim C_0e^{-c_6t}
   + \int_0^t e^{-c_6(t - \tau)}\|
  \nabla(\varrho, {\bf u}, \vartheta, \mathbb{E})(\tau)\|_{1}\|
  \nabla^3(\varrho, {\bf u}, \vartheta, \mathbb{E})(\tau)\|_{L^2}\,d\tau
  \\
  &\lesssim C_0 (1+t)^{-\frac32}+ \varepsilon\int_0^t(1+t-\tau)^{-\frac32}(1+\tau)^{-\frac32}\mathcal{M}_1(\tau)\,d\tau
  \\
  &\lesssim (1+t)^{-\frac32}(C_0 + \varepsilon\mathcal{M}_1(t))
 \end{split}
\end{equation}
with $c_6$ defined in Lemma \ref{es-stab--medium-order-en}. Here we have used the fact that $e^{-c_6t}\lesssim (1+t)^{-\frac32}$, and Lemma \ref{s1s2}, the definition \eqref{M0-1} and the monotonicity of $\mathcal{M}_1(t)$ are used again.

Moreover, from \eqref{L-app} and \eqref{es-3eq-high-H7}, the high-frequency can be estimated as
\begin{align}
  \|\nabla^3(\varrho^H, {\bf u}^H, \vartheta^H, (\mathbb{E}^T - \mathbb{E})^H)\|_{L^2}^2
 &\approx \mathcal{L}(t)\notag
  \\
  &\le e^{-Ct}\mathcal{L}(0)
  + C\varepsilon\int_0^te^{-C(t-\tau)}\|\nabla^3(\varrho^{L+M}, {\bf u}^{L+M},
  \vartheta^{L+M}, \mathbb{E}^{L+M})(\tau)\|_{L^2}^2\,d\tau\notag
  \\
  &
  \lesssim (1+t)^{-3}C_0^2
  + \varepsilon\int_0^t(1+t -\tau)^{-3}(1+\tau)^{-3}\mathcal{M}_1^2(\tau)\,d\tau\label{es-de-highorder-high1-L2}
  \\
  &
  \lesssim (1+t)^{-3}(C_0^2 +  \varepsilon\mathcal{M}_1^2(t)).\notag
 \end{align}

Finally, by applying \eqref{es-E-order-k} with $k=3$, we can obtain from \eqref{le-es-highorder-low-L2}--\eqref{es-de-highorder-high1-L2} that
\begin{equation}\nonumber
 \begin{split}
  (1+ t)^{\frac 32}\|\nabla^3(\varrho, {\bf u},
 \vartheta, \mathbb{E})\|_{L^2}
 &\lesssim (1+ t)^{\frac 32}\|\nabla^3(\varrho, {\bf u},
 \vartheta, \mathbb{E}^T -\mathbb{E})\|_{L^2}
  \\
  &\lesssim C_0  + \varepsilon\mathcal{M}_1(t) + \varepsilon^\frac12\mathcal{M}_1(t)
  + \int_0^t\|\nabla(\varrho, {\bf u}, \vartheta, \mathbb{E})(\tau)\|_{2}\|\nabla(\varrho, {\bf u}, \vartheta, \mathbb{E})(\tau)\|_{L^2}\,d\tau,
 \end{split}
 \end{equation}
 which, combining with the definition \eqref{M0-1} and the smallness of $\varepsilon$, leads to \eqref{3-order-decay1-M}.
\end{proof}

With the aid of Lemma \ref{es-stab-low-order-en-mid}, we can improve the estimate \eqref{es-mid-order-en2} in Lemma \ref{es-stab--medium-order-en} as
\begin{lemma}\label{es-stab--medium-order-en-L2} Suppose that $\bar{P_\rho'} +\alpha^2>0$, $S_c > -1$ and \eqref{id-f} holds.
 Under the a priori assumption \eqref{E-t-priori}, we have that
 \begin{equation}\label{3-order-decay1-mid-L2-im}
  \int_0^t\|\nabla^3(\varrho^M, {\bf u}^M, \vartheta^M, \mathbb{E}^M)(\tau)\|_{L^2}^2\,d\tau
   \le C(\eta_0)C_0^2+ C(\eta_0)\varepsilon\int_0^t\|\nabla(\varrho, {\bf u}, \vartheta, \mathbb{E})(\tau)\|_{L^2}^2\,d\tau.
 \end{equation}
\end{lemma}
\begin{proof}
By making use of Lemma \ref{M0-1}, Lemma \ref{s1s2} and the H\"older inequality, we can derive from \eqref{es-mid-order-en2} that
 \begin{align}
   &\int_0^t\|\nabla^3(\varrho^M, {\bf u}^M, \vartheta^M, \mathbb{E}^M)(\tau)\|_{L^2}^2\,d\tau\notag
   \\
   &\quad\le CC_0^2
   + C(\eta_0)\varepsilon\int_0^t\left[\int_0^se^{-c_6(s-\tau)}(1+\tau)^{-\frac32}\left(C_0 + \varepsilon\int_0^\tau\|\nabla(\varrho, {\bf u},
 \vartheta, \mathbb{E})(r)\|_{L^2}\,dr\right)\,d\tau\right]^2\,ds\notag
   \\
   &\quad\le CC_0^2
   + C(\eta_0)\varepsilon\int_0^t\left[\int_0^s(1+s-\tau)^{-\frac32}(1+\tau)^{-\frac32}\left(C_0 + \tau^\frac12\left(\int_0^\tau\|\nabla(\varrho, {\bf u},
 \vartheta, \mathbb{E})(r)\|_{L^2}^2\,dr\right)^\frac12\right)\,d\tau\right]^2\,ds\notag
 \\
 &\quad\le CC_0^2
   + C(\eta_0)\varepsilon C_0^2\int_0^t\left[\int_0^s(1+s-\tau)^{-\frac32}(1+\tau)^{-\frac32}\,d\tau\right]^2\,ds\notag
  \\
  &\qquad + C(\eta_0)\varepsilon\int_0^t\|\nabla(\varrho, {\bf u},
 \vartheta, \mathbb{E})(r)\|_{L^2}^2\,dr\times\int_0^t\left[\int_0^s(1+s-\tau)^{-\frac32}(1+\tau)^{-1}\,d\tau\right]^2\,ds\notag
 \\
 &\quad\le C(\eta_0)C_0^2
   + C(\eta_0)\varepsilon\int_0^t\|\nabla(\varrho, {\bf u},
 \vartheta, \mathbb{E})(r)\|_{L^2}^2\,dr,\notag
  \end{align}
 which gives rise to \eqref{3-order-decay1-mid-L2-im}.
\end{proof}

Now we are in a position to close the energy estimates for the solution and its derivatives.
\begin{Proposition}\label{priori1}
 \textbf{(A priori estimate)} Suppose that $\bar{P_\rho'} +\alpha^2>0$, $S_c > -1$ and \eqref{id-f} holds.
 Under the a priori assumption \eqref{E-t-priori}, it holds that
 \begin{equation}\label{es-priori1}
 \|(\varrho, {\bf u}, \vartheta, \mathbb{E})\|_{3}^2+C\int_0^t\left(\|\nabla(\varrho, \mathbb{E})(\tau)\|_{2}^2 +\|\nabla({\bf u}, \vartheta)(\tau)\|_{3}^2 \right)\,d\tau
  \lesssim C_0^2.
 \end{equation}
 \end{Proposition}

\begin{proof}
Taking the summation $\eqref{es-low-order-en1} + \eta_0^{-5}\eqref{es-mid-order-en1}  + \eqref{es-high-order-en1} + \eta_0^{-3}\eqref{3-order-decay1-mid-L2-im}$, one yields
 \begin{align}\label{es-total-ener201}
  &\|(\varrho, {\bf u}, \vartheta, \mathbb{E})\|_{L^2}^2
  +\eta_0^{-5}\|\nabla^3(\varrho^M, {\bf u}^M, \vartheta^M, \mathbb{E}^M)(\tau)\|_{L^2}^2
  +\|\nabla^3(\varrho^H, {\bf u}^H, \vartheta^H, (\mathbb{E}^T - \mathbb{E})^H)(\tau)\|_{L^2}^2\nonumber\\
&\qquad+C\int_0^t\|\nabla(\varrho, {\bf u}, \vartheta, \mathbb{E})(\tau)\|_{L^2}^2\,d\tau
+ \eta_0^{-3}\int_0^t\|\nabla^3(\varrho^M, {\bf u}^M, \vartheta^M, \mathbb{E}^M)(\tau)\|_{L^2}^2\,d\tau
\nonumber\\
&\qquad+C\int_0^t (\|\nabla^3(\varrho^H, (\mathbb{E}^T - \mathbb{E})^H)(\tau)\|_{L^2}^2 +\|\nabla^4({\bf u}^H, \vartheta^H)(\tau)\|_{L^2}^2 )\,d\tau\nonumber\\
&\quad\le C(\eta_0)C_0^2 + C\eta_0^{-4}\|\nabla^3(\varrho^M, {\bf u}^M)\|
   _{L^2}^2
   + C\eta_0^{4}\|\nabla^3(\varrho^H, {\bf u}^H)\|_{L^2}^2\nonumber\\
   &\qquad
   +C\int_0^t (\eta_0^{-2}\|\nabla^3({\bf u}^M, \vartheta^M)\|_{L^2}^2 +
   \eta_0^{4}\|\nabla^4({\bf u}^H, \vartheta^H)\|_{L^2}^2)\,d\tau\nonumber\\
   &\qquad +C(\eta_0)\varepsilon\sup_{0\le \tau\le t} (\|(\varrho, {\bf u}, \vartheta,
   \mathbb{E})(\tau)\|_{L^2}^2
   + \|\nabla^3(\varrho^H, {\bf u}^H, \vartheta^H, \mathbb{E}^H)(\tau)\|_{L^2}^2)\nonumber\\
   &\qquad+C(\eta_0)\varepsilon\int_0^t\|\nabla(\varrho, {\bf u},
 \vartheta, \mathbb{E})(\tau)\|_{L^2}^2\,d\tau.
  \end{align}
  First by letting $\eta_0$ be small enough, and then using the smallness of $\varepsilon$, one has from \eqref{es-total-ener201}, \eqref{es-E-order3-H-high} and Lemma \ref{es-L-M-H1} that
 \begin{align}
  &\frac12\sup_{0\le \tau\le t}(\|(\varrho, {\bf u}, \vartheta, \mathbb{E})(\tau)\|_{L^2}^2
  +\eta_0^{-5}\|\nabla^3(\varrho^M, {\bf u}^M, \vartheta^M, \mathbb{E}^M)(\tau)\|_{L^2}^2
  +\|\nabla^3(\varrho^H, {\bf u}^H, \vartheta^H, \mathbb{E}^H)(\tau)\|_{L^2}^2)\notag
\\
& +C\int_0^t\|\nabla(\varrho, {\bf u}, \vartheta, \mathbb{E})(\tau)\|_{L^2}^2\,d\tau
+\frac{\eta_0^{-3}}{2}\int_0^t\|\nabla^3(\varrho^M, {\bf u}^M, \vartheta^M, \mathbb{E}^M)(\tau)\|_{L^2}^2\,d\tau\notag
\\
& +C\int_0^t(\|\nabla^3(\varrho^H, \mathbb{E}^H)(\tau)\|_{L^2}^2 +\|\nabla^4({\bf u}^H, \vartheta^H)(\tau)\|_{L^2}^2)\,d\tau
\le C(\eta_0)C_0^2,\notag
  \end{align}
which, together with \eqref{es-E-order3-H-high}, Lemma \ref{1interpolation} and Lemma \ref{es-L-M-H1}, implies \eqref{es-priori1}.
\end{proof}

Therefore, by using the standard continuity argument, we finish the proof of the global existence part of Theorem \ref{1mainth} through the local existence and the a priori estimates Proposition \ref{priori1}.

\subsection{Time Decay Rates}

\
Next we intend to obtain the optimal decay rates of the solution to finish the proof of Theorem \ref{1mainth}.
Define the time-weighted energy functional
\begin{equation}\label{M1}
 \mathcal{M}_2(t)
 = \sup_{0\le \tau\le t}\sum_{k=0}^3(1+\tau)^{\frac34+\frac k2}\|\nabla^k(\varrho, {\bf u},
 \vartheta, \mathbb{E})(\tau)\|_{L^2}.
\end{equation}

The following proposition is crucial to achieve the optimal decay rates part of Theorem \ref{1mainth}.
\begin{Proposition}\label{es-thm-M}
 Under the assumptions of Theorem \ref{1mainth}, it holds that
 \begin{equation}\label{es-thm-M1}
  \mathcal{M}_2(t) \le C(C_0, K_0)
 \end{equation}
 with $K_0$ defined in Theorem \ref{1mainth}.
\end{Proposition}

Due to the Sobolev inequality, here we only estimate the optimal decay rates on the solution and its highest-order derivatives separately. First we have
\begin{lemma}\label{es-fre-op}
 Assume that the assumptions of Proposition \ref{es-thm-M} are in force. Then it holds that
 \begin{equation}\label{low-fre-varrho-varphi1}
  \|(\varrho, {\bf u}, \vartheta, \mathbb{E})\|_{L^2}
  \lesssim \left(C_0 + K_0 + \varepsilon \mathcal{M}_2(t) \right)(1+t)^{-\frac34}.
 \end{equation}
\end{lemma}
\begin{proof}

From \eqref{es-E-order-k} with $k=0$, we have that
\begin{equation}\label{es-de-low1}
\begin{split}
 \|(\varrho, {\bf u}, \vartheta, \mathbb{E})\|_{L^2}
 &\lesssim \|(\varrho, {\bf u}, \vartheta, (\mathbb{E}^T - \mathbb{E}))\|_{L^2}
 \\
 &\lesssim \|(\varrho^L, d^L, \vartheta^L)\|_{L^2}
 +\|(\mathbb{C}^L, (\mathbb{E}^T - \mathbb{E})^L)\|_{L^2}
 + \|(\varrho^{M+H}, {\bf u}^{M+H}, \vartheta^{M+H}, (\mathbb{E}^T - \mathbb{E})^{M+H})\|_{L^2}.
\end{split}
\end{equation}
Now we estimate the three terms on the right-hand side of \eqref{es-de-low1}, respectively. By using the estimate \eqref{es-de-rho-d-theta-low1} in Lemma \ref{li-de-L-H}, we have from \eqref{so-ex} that
\begin{align}
 &\|(\varrho^L, d^L, \vartheta^L)\|_{L^2}\notag
 \\&\quad
 \lesssim (1+t)^{-\frac34}\|(\widehat{\varrho_0^L}, \widehat{d_0^L}, \widehat{\vartheta_0^L})\|_{L^\infty}
 + \int_0^t (1+t-\tau)^{-\frac34}\|\widehat{\mathcal{N}_1^L}(\tau)\|_{L^\infty}\,d\tau\notag
 \\
 &\quad\lesssim (1+t)^{-\frac34}\|(\varrho_0, {\bf u}_0, \vartheta_0)\|_{L^1}
 + \int_0^t (1+t-\tau)^{-\frac34}\|(N_1, {\bf N}_2, \diver (\varrho\mathbb{E}), N_3)(\tau)\|_{L^1}\,d\tau\notag
\\
&\quad\lesssim K_0(1+t)^{-\frac34}
 + \int_0^t (1+t-\tau)^{-\frac34}\|(\varrho, {\bf u}, \vartheta, \mathbb{E})(\tau)\|_{L^2}(\|\nabla(\varrho, {\bf u}, \vartheta, \mathbb{E})(\tau)\|_{L^2} +\|\nabla^2({\bf u}, \vartheta)(\tau)\|_{L^2})\,d\tau\label{es-de-low1-rho-d-theta1}
 \\
 &\quad
 \lesssim K_0(1+t)^{-\frac34}
 + \varepsilon\int_0^t(1+t-\tau)^{-\frac34}(1+\tau)^{-\frac54}\mathcal{M}_2(\tau)\,d\tau\notag
 \\
 &\quad\lesssim \left(K_0 + \varepsilon\mathcal{M}_2(t)\right)(1+t)^{-\frac34},\notag
 \end{align}
 where the Hausdorff--Young inequality, the H\"older inequality, Lemma \ref{s1s2}, the definition \eqref{M1} and the monotonicity of $\mathcal{M}_2(t)$ are used. Similarly, by using the estimate \eqref{es-de-Omega-E-low1} in Lemma \ref{li-de-L-H}, we can derive from \eqref{so-ex2} that
\begin{align}
 &\|(\mathbb{C}^L, (\mathbb{E}^T - \mathbb{E})^L)\|_{L^2}\notag
 \\
 &\quad
 \lesssim (1+t)^{-\frac34}\|(\widehat{\mathbb{C}_0^L}, \widehat{\mathbb{E}_0^L})\|_{L^\infty}
 + \int_0^t (1+t-\tau)^{-\frac34}\|\widehat{\mathcal{N}_2^L}(\tau)\|_{L^\infty}\,d\tau\notag
 \\
 &\quad\lesssim (1+t)^{-\frac34}\|({\bf u}_0, \mathbb{E}_0)\|_{L^1}
 + \int_0^t (1+t-\tau)^{-\frac34}\|({\bf N}_2, \mathbb{E}^{li}\nabla_l\mathbb{E}^{jk}, \mathbb{N}_4)(\tau)\|_{L^1}\,d\tau\notag
 \\
 &\quad\lesssim \left(K_0 + \varepsilon\mathcal{M}_2(t)\right)(1+t)^{-\frac34}.\label{es-de-low1-Omega-E1}
 \end{align}
 Next by applying the estimates \eqref{es-de-rho-d-theta-mid1}, \eqref{es-de-rho-d-theta-high1}, \eqref{es-de-Omega-E-mid1} and \eqref{es-de-Omega-E-high1} in Lemma \ref{li-de-L-H}, we can obtain from \eqref{so-ex} and \eqref{so-ex2} that
\begin{align}
 &\|(\varrho^{M+H}, {\bf u}^{M+H}, \vartheta^{M+H}, (\mathbb{E}^T - \mathbb{E})^{M+H})\|_{L^2}
 \notag
 \\
 &\quad
 \lesssim \|(\varrho^{M+H}, d^{M+H}, \vartheta^{M+H})\|_{L^2}
 +\|(\mathbb{C}^{M+H}, (\mathbb{E}^T - \mathbb{E})^{M+H})\|_{L^2}
 \notag
 \\
 &\quad
 \lesssim e^{-c_7t}\|(\varrho_0, {\bf u}_0, \vartheta_0, \mathbb{E}_0)\|_{L^2}
 + \int_0^t e^{-c_7(t-\tau)}\|(N_1, {\bf N}_2, N_3, \mathbb{N}_4, \diver (\varrho\mathbb{E}), \Lambda^{-1}\mathbb{S})(\tau)\|_{L^2}\,d\tau
 \label{es-de-mid-high1}
 \\
 &\quad\lesssim C_0e^{-c_7t}
 + \int_0^t (1+t-\tau)^{-2}\|(\varrho, {\bf u}, \vartheta, \mathbb{E})(\tau)\|_{L^\infty}(\|\nabla(\varrho, {\bf u}, \vartheta, \mathbb{E})(\tau)\|_{L^2} +\|\nabla^2({\bf u}, \vartheta)(\tau)\|_{L^2})\,d\tau
 \notag \\
 &\quad\lesssim \left(C_0 + \varepsilon\mathcal{M}_2(t)\right)(1+t)^{-\frac54}
 \notag
 \end{align}
 with $c_7 = \min\{c_1, c_2, c_3, c_4\}$.
Then plugging \eqref{es-de-low1-rho-d-theta1}--\eqref{es-de-mid-high1} into \eqref{es-de-low1} yields \eqref{low-fre-varrho-varphi1}.
\end{proof}

As in the proof of Lemma \ref{es-stab-low-order-en-mid}, we can show the decay rates on the highest-order derivatives of the solution in the following:
\begin{lemma}\label{le-es-highorder-L1}
 Assume that the assumptions of Proposition \ref{es-thm-M} are in force. Then it holds that
 \begin{equation}\label{es-highorder-L1-0}
  \|\nabla^3(\varrho, {\bf u}, \vartheta, \mathbb{E})(t)\|_{L^2}
  \lesssim (1+t)^{-\frac94}(C_0 +K_0 + \varepsilon^\frac12\mathcal{M}_2(t) + \varepsilon\mathcal{M}_2(t)).
 \end{equation}
\end{lemma}
\begin{proof}
First similarly as in \eqref{le-es-highorder-L-rho-d-theta1-L2} and \eqref{es-de-low1-rho-d-theta1}, by applying the estimate \eqref{es-de-rho-d-theta-low1} in Lemma \ref{li-de-L-H} and the estimates in  \eqref{le-es-highorder-L-rho-d-theta1-L2-2}, we can derive from \eqref{so-ex} that
\begin{align}
  &\|\nabla^3(\varrho^L, d^L, \vartheta^L)\|_{L^2}\notag
  \\
  &\quad
  \lesssim (1+t)^{-\frac94}\|(\widehat{\varrho_0^L}, \widehat{d_0^L}, \widehat{\vartheta_0^L})\|_{L^\infty}
  + \int_0^\frac{t}{2} (1+t-\tau)^{-\frac94}\|\widehat{\mathcal{N}_1^L}(\tau)\|_{L^\infty}\,d\tau
  + \int_\frac{t}{2}^t (1+t-\tau)^{-\frac54}\|\widehat{\nabla^2\mathcal{N}_1^L}(\tau)\|_{L^\infty}\,d\tau\notag
  \\
  &\quad
  \lesssim K_0(1+t)^{-\frac94}
  + \varepsilon\int_0^\frac{t}{2} (1+t-\tau)^{-\frac94}\|\nabla(\varrho, {\bf u}, \vartheta, \mathbb{E})(\tau)\|
  _{1}\,d\tau
  + \varepsilon\int_\frac{t}{2}^t (1+t-\tau)^{-\frac54}\|\nabla^3(\varrho, {\bf u}, \vartheta, \mathbb{E})(\tau)\|
  _{2}\,d\tau\notag
   \\
  &\quad\lesssim K_0(1+t)^{-\frac94}
  + \varepsilon(1+t)^{-\frac94}\int_0^\frac{t}{2}(1+ \tau)^{-\frac54}\mathcal{M}_2(\tau)\,d\tau
  + \varepsilon\int_\frac t2^t (1+t-\tau)^{-\frac54}(1+ \tau)^{-\frac94}\mathcal{M}_2(\tau)\,d\tau\notag
  \\
  &\quad\lesssim \left(K_0 + \varepsilon\mathcal{M}_2(t)\right)(1+t)^{-\frac94},\label{le-es-highorder-L-rho-d-theta1}
 \end{align}
where we have used $\nabla^me^{(t-\tau)\mathbb{A}}\ast\mathcal{N}_1(\tau) = \nabla^ke^{(t-\tau)\mathbb{A}}\ast\nabla^{m-k}\mathcal{N}_1(\tau)$ for $1\le k\le m$. Analogously as in \eqref{le-es-highorder-L-Omega-E1-L2}, by using the estimate \eqref{es-de-Omega-E-low1} in Lemma \ref{li-de-L-H}, we have from \eqref{so-ex2} that
\begin{align}
  &\|\nabla^3(\mathbb{C}^L, (\mathbb{E}^T - \mathbb{E})^L)\|_{L^2}\notag
  \\
  &\quad
  \lesssim (1+t)^{-\frac94}\|(\widehat{\mathbb{C}_0^L}, \widehat{\mathbb{E}_0^L})\|_{L^\infty}
  + \int_0^\frac{t}{2} (1+t-\tau)^{-\frac94}\|\widehat{\mathcal{N}_2^L}(\tau)\|_{L^\infty}\,d\tau
  + \int_\frac{t}{2}^t (1+t-\tau)^{-\frac54}\|\widehat{\nabla^2\mathcal{N}_2^L}(\tau)\|_{L^\infty}\,d\tau\notag
  \\
  &\quad\lesssim \left(K_0 + \varepsilon\mathcal{M}_2(t)\right)(1+t)^{-\frac94}.\label{le-es-highorder-L-Omega-E1}
 \end{align}

Hence, it follows from \eqref{le-es-highorder-L-rho-d-theta1}--\eqref{le-es-highorder-L-Omega-E1} that
\begin{equation}\label{le-es-highorder-low-fre-L1}
  \|\nabla^3(\varrho^L, {\bf u}^L, \vartheta^L, (\mathbb{E}^T - \mathbb{E})^L)\|
  _{L^2}
  \lesssim \|\nabla^3(\varrho^L, d^L, \vartheta^L)\|_{L^2}
  + \|\nabla^3(\mathbb{C}^L, (\mathbb{E}^T - \mathbb{E})^L)\|_{L^2}
   \lesssim \left(K_0 + \varepsilon\mathcal{M}_2(t)\right)(1+t)^{-
  \frac94}.
\end{equation}

Now we turn to estimate the decay rates on the medium and high frequency of the derivative of the solution. From the estimates in \eqref{es-de-highorder-mid1-L2}, we have
\begin{equation}\label{es-de-highorder-mid1-L2-L1}
 \begin{split}
  &\|\nabla^3(\varrho^M, {\bf u}^M, \vartheta^M, (\mathbb{E}^T - \mathbb{E})^M)\|_{L^2}
  \\
  &\quad
  \lesssim e^{-c_6t}\|(\varrho_0^M, d_0^M, \vartheta_0^M, \mathbb{C}_0^M, \mathbb{E}_0^M)\|_{L^2}
   +\int_0^t e^{-c_6(t - \tau)} \|
  \nabla(\varrho, {\bf u}, \vartheta, \mathbb{E})(\tau)\|_{1}\|
  \nabla^3(\varrho, {\bf u}, \vartheta, \mathbb{E})(\tau)\|_{L^2}\,d\tau
  \\
  &\quad\lesssim (1+t)^{-\frac94}(C_0 + \varepsilon\mathcal{M}_2(t)).
 \end{split}
\end{equation}
And similarly from \eqref{es-de-highorder-high1-L2}, we can get
\begin{equation}\label{es-de-highorder-high1-L2-L1}
 \begin{split}
  \|\nabla^3(\varrho^H, {\bf u}^H, \vartheta^H, (\mathbb{E}^T - \mathbb{E})^H)\|_{L^2}^2
 &\le e^{-Ct}\mathcal{L}(0)
  + C\varepsilon\int_0^te^{-C(t-\tau)}\|\nabla^3(\varrho^{L+M}, {\bf u}^{L+M},
  \vartheta^{L+M}, \mathbb{E}^{L+M})(\tau)\|_{L^2}^2\,d\tau
  \\
  &
  \lesssim (1+t)^{-\frac92}C_0^2
  + \varepsilon\int_0^t(1+t -\tau)^{-\frac92}(1+\tau)^{-\frac92}\mathcal{M}_2^2(\tau)\,d\tau
  \\
  &
  \lesssim (1+t)^{-\frac92}(C_0^2 +  \varepsilon\mathcal{M}_2^2(t)).
 \end{split}
\end{equation}

Consequently, by using \eqref{es-E-order-k} with $k=3$, we can conclude from \eqref{le-es-highorder-low-fre-L1}--\eqref{es-de-highorder-high1-L2-L1} that
\begin{equation}\nonumber
  \|\nabla^3(\varrho, {\bf u}, \vartheta, \mathbb{E})(t)\|_{L^2}
  \lesssim \|\nabla^3(\varrho, {\bf u}, \vartheta, \mathbb{E}^T - \mathbb{E})(t)\|_{L^2}
  \lesssim (1+t)^{-\frac94}(C_0 + K_0 + \varepsilon^\frac12\mathcal{M}_2(t)
  + \varepsilon\mathcal{M}_2(t)),
\end{equation}
which gives rise to \eqref{es-highorder-L1-0}.
\end{proof}

{\it Proof of Proposition \ref{es-thm-M}}.

By using Lemmas \ref{es-fre-op}--\ref{le-es-highorder-L1}, the definition \eqref{M1} of $\mathcal{M}_2(t)$, Lemma \ref{1interpolation}, and the smallness of $\varepsilon$, one can finally obtain
\begin{equation}\nonumber
 \mathcal{M}_2(t) \lesssim C_0 + K_0 + \varepsilon^\frac12\mathcal{M}_2(t)
  + \varepsilon\mathcal{M}_2(t).
\end{equation}
Hence by using the smallness of $\varepsilon$, we can get \eqref{es-thm-M1}. This completes the proof of Proposition \ref{es-thm-M}.

\section{Linear Instability under $S_c<-1$}

This section is devoted to showing the instability of the linear system \eqref{eq-li}.

Due to Lemma \ref{xi0}, we can conclude that if $\bar{P_\rho'} +\alpha^2 >0$ and $S_c<-1$, then at the point $\bar{{\bm\xi}}= (\bar\xi_1, \bar\xi_2, \bar\xi_3)^T$, the real part of one of the eigenvalues of system \eqref{4eq-com-d}, denoted as $\lambda_0(|{\bm\xi}|)$, achieves the maximum value $\Theta$, which is also the maximum of the real parts of all eigenvalues. Without loss of generality, we assume that $\max\{|\bar{\xi}_1|, |\bar{\xi}_2|, |\bar{\xi}_3|\} = |\bar{\xi}_3|$. Therefore, by continuity of ${\rm Re}[\lambda_0(|{\bm\xi}|)]$, for any $\bar{\Theta} \in \left(0, \frac{\Theta}{2}\right)$, there exists a positive constant $\bar{r} = \bar{r}(\bar{\Theta})< \frac{|\bar{\xi}_3|}{2}$, such that
 \begin{equation}\label{lambda0-r}
{\rm Re}[\lambda_0(|{\bm\xi}|)] \geq \Theta - \bar{\Theta} > \frac{\Theta}{2}
 \end{equation}
holds for any point ${\bm\xi}$ satisfying $|{\bm\xi} - \bar{{\bm\xi}}|\le 2\bar{r}$.

The maximal growth rate may be attained either by a real eigenvalue
or by a pair of nonreal complex conjugate eigenvalues. We next construct two sets of initial data for these two cases, respectively.

 \textbf{Case 1:
$\lambda_0(|\bm\xi|)$ is real near the point $\bar{\bm\xi}$.}

Let $\Psi\in C_0^\infty(\mathbb{R}^3_{\bm\xi})$ be an even function
such that $0\leq\Psi\leq1$, $\Psi(\bm\xi)=1$ when
$|{\bm\xi} -\bar{{\bm\xi}}| < \bar{r}$ or $|{\bm\xi} +\bar{{\bm\xi}}| < \bar{r}$,
and $\Psi(\bm\xi)=0$ when
$|{\bm\xi} -\bar{{\bm\xi}}| > 2\bar{r}$ and $|{\bm\xi} +\bar{{\bm\xi}}| > 2\bar{r}$.

Define the initial data for the compressible part as
\begin{equation}\label{li-varrho-u-varphi-1}
\begin{split}
&\varrho_{0,\bar\Theta}^\ell := \mathcal{F}^{-1}\left[ \dfrac{\Psi(\bm\xi)}{\|\Psi\|_{L^2}} \right], \\
&d_{0,\bar\Theta}^\ell :=
-\mathcal{F}^{-1}\left[
\dfrac{\lambda_0(|\bm\xi|) \Psi(\bm\xi)}
{\bar\rho \, |\bm\xi| \, \|\Psi\|_{L^2}}
\right],\\
&\vartheta_{0,\bar\Theta}^\ell :=
\mathcal{F}^{-1}\left[
\dfrac{(\bar P - \beta\bar\theta) \, \lambda_0(|\bm\xi|) \, \Psi(\bm\xi)}
{\bar\rho \bigl( c_v\bar\rho \, \lambda_0(|\bm\xi|) + \kappa|\bm\xi|^2 \bigr) \|\Psi\|_{L^2}}
\right].\\
\end{split}
\end{equation}

 \textbf{Case 2: $\lambda_0(|\bm\xi|) = \lambda_\pm(|\bm\xi|)$ is a pair of complex conjugate eigenvalues near
the point $\bar{\bm\xi}$.}

By continuity of ${\rm Im}[\lambda_0(|{\bm\xi}|)]$, there exist constants $0<\Xi_1 < \Xi_2$, such that, upon possibly shrinking $\bar{r}$ if necessary,
 \begin{equation}\label{lambda0-r-im}
\Xi_1\le |{\rm Im}[\lambda_0(|{\bm\xi}|)]| \le \Xi_2\qquad \mbox{for}\ |{\bm\xi} - \bar{{\bm\xi}}|\le 2\bar{r}.
 \end{equation}

Let $\Psi_+\in C_0^\infty(\mathbb{R}^3_{\bm\xi})$ be radially symmetric with respect to $\bar{\bm\xi}$ such that $0\leq\Psi_+\leq1$, $\Psi_+(\bm\xi)=1$ when
$|{\bm\xi} -\bar{{\bm\xi}}| < \bar{r}$,
and $\Psi_+(\bm\xi)=0$ when
$|{\bm\xi} -\bar{{\bm\xi}}| > 2\bar{r}$. We further define $\Psi_-(\bm\xi) :=\Psi_+(-\bm\xi)$. Then $\Psi_-$ is supported near $-\bar{\bm\xi}$ and $\Psi_+(\bm\xi) + \Psi_-(\bm\xi)$ is an even function.

We now define the initial data for the compressible part in this case as
\begin{equation}\label{li-varrho-u-varphi-1-im1}
\begin{split}
&\varrho_{0,\bar\Theta}^\ell := \varrho_{0,\bar\Theta}^{\ell,+} + \varrho_{0,\bar\Theta}^{\ell,-} := \mathcal{F}^{-1}\left[ \dfrac{\Psi_+(\bm\xi)}{\|\Psi_+\|_{L^2}} \right]
+ \mathcal{F}^{-1}\left[ \dfrac{\Psi_-(\bm\xi)}{\|\Psi_-\|_{L^2}} \right], \\
&d_{0,\bar\Theta}^\ell := d_{0,\bar\Theta}^{\ell,+} + d_{0,\bar\Theta}^{\ell,-} :=
- \mathcal{F}^{-1}\left[
\dfrac{ \lambda_+(|\bm\xi|) \Psi_+(\bm\xi)}
{\bar\rho \, |\bm\xi| \, \|\Psi_+\|_{L^2}}
\right]
- \mathcal{F}^{-1}\left[
\dfrac{ \lambda_-(|\bm\xi|) \Psi_-(\bm\xi)}
{\bar\rho \, |\bm\xi| \, \|\Psi_-\|_{L^2}}
\right], \\
&\vartheta_{0,\bar\Theta}^\ell := \vartheta_{0,\bar\Theta}^{\ell,+} + \vartheta_{0,\bar\Theta}^{\ell,-} :=
 \mathcal{F}^{-1}\left[
\dfrac{(\bar P - \beta\bar\theta) \lambda_+(|\bm\xi|)\Psi_+(\bm\xi)}
{ \bar\rho(c_v\bar\rho \, \lambda_+(|\bm\xi|) + \kappa|\bm\xi|^2 )\|\Psi_+\|_{L^2}}
\right]
+ \mathcal{F}^{-1}\left[
\dfrac{(\bar P - \beta\bar\theta) \lambda_-(|\bm\xi|)\Psi_-(\bm\xi)}
{ \bar\rho(c_v\bar\rho \, \lambda_-(|\bm\xi|) + \kappa|\bm\xi|^2 )\|\Psi_-\|_{L^2}}
\right].
\end{split}
\end{equation}

It follows from \eqref{li-varrho-u-varphi-1} and \eqref{li-varrho-u-varphi-1-im1} that $(\varrho_{0, \bar\Theta}^l, d_{0, \bar\Theta}^l, \vartheta_{0, \bar\Theta}^l)\in H^3(\mathbb{R}^3) $ and
\begin{equation}\nonumber
 \|\varrho_{0, \bar\Theta}^l\|_{L^2(|{\bm\xi} - \bar{{\bm\xi}}|\le \bar{r})}, \|d_{0, \bar\Theta}^l\|_{L^2(|{\bm\xi} - \bar{{\bm\xi}}|\le \bar{r})}, \|\vartheta_{0, \bar\Theta}^l\|_{L^2(|{\bm\xi} - \bar{{\bm\xi}}|\le \bar{r})} >0.
\end{equation}
By virtue of the characteristic equation $F(|\bm\xi|, \lambda_0(|\bm\xi|))=0$ (see \eqref{eq-eigenvalue}), the functions defined below are solutions to the linear system \eqref{5eq-semigp-A} with the initial data from \eqref{li-varrho-u-varphi-1} and \eqref{li-varrho-u-varphi-1-im1}, respectively:
\begin{equation}\nonumber
(\varrho^l, d^l, \vartheta^l):=
 \mathcal{F}^{-1}\left[e^{t\lambda_0(|{\bm\xi}|)}(\widehat{\varrho_{0, \bar\Theta}^l}, \widehat{d_{0, \bar\Theta}^l}, \widehat{\vartheta_{0, \bar\Theta}^l})\right]
\end{equation}
for real $\lambda_0(|\bm\xi|)$, and
\begin{equation}\nonumber
(\varrho^l, d^l, \vartheta^l):=
 \mathcal{F}^{-1}\left[(e^{t\lambda_+(|{\bm\xi}|)}\widehat{\varrho_{0, \bar\Theta}^{l,+}} +e^{t\lambda_-(|{\bm\xi}|)}\widehat{\varrho_{0, \bar\Theta}^{l,-}},
 e^{t\lambda_+(|{\bm\xi}|)}\widehat{d_{0, \bar\Theta}^{l,+}} +e^{t\lambda_-(|{\bm\xi}|)}\widehat{d_{0, \bar\Theta}^{l,-}}, e^{t\lambda_+(|{\bm\xi}|)}\widehat{\vartheta_{0, \bar\Theta}^{l,+}} +e^{t\lambda_-(|{\bm\xi}|)}\widehat{\vartheta_{0, \bar\Theta}^{l,-}})\right]
\end{equation}
for $\lambda_0(|\bm\xi|) = \lambda_\pm(|\bm\xi|)$.

Furthermore, we have to construct the initial datum of the deformation gradient satisfying the compatibility conditions \eqref{id-f}, or the conditions \eqref{id-f}$_2$ and \eqref{id-f2}, as described in Lemma \ref{le-constraints3}.

Since $\bar{r}<\frac{|\bar{\bm\xi|}}{2}$, we have $|\xi_3|> 0$ on $\operatorname{supp}\Psi$ in the real-root case and on $\operatorname{supp}\Psi_+\cup\operatorname{supp}\Psi_-$ in the complex-root case. Set
 \begin{equation}\label{F-0}
  \begin{split}
  \mathbb{F}_{0, \bar\Theta}^l
  =
  \begingroup
   \renewcommand*{\arraystretch}{1.8}
   \left[\begin{array}{cccc}
   1
   & 0
   & 0
   \\
   0
   & 1
   & 0
   \\
   -\frac{\nabla_1\Phi }{\nabla_3\Phi  +1}
   & -\frac{\nabla_2\Phi }{\nabla_3\Phi  +1}
   & \frac{1}{\nabla_3\Phi  +1}
   \end{array}\right]
   \endgroup
  \end{split}
 \end{equation}
with
\begin{equation}\label{phi-re-im1}
\widehat{\Phi } =
\begin{cases}
 -\frac{i\Psi({\bm\xi})}{\xi_3\bar\rho\|\Psi\|_{L^2}}, & \text{if } \lambda_0(|\bm\xi|) \text{ is real}, \\[1.5em]
 -\frac{i(\Psi_+({\bm\xi}) +\Psi_-({\bm\xi}))}{\xi_3\bar\rho\|\Psi_+\|_{L^2}}, & \text{if } \lambda_0(|\bm\xi|) = \lambda_\pm(|\bm\xi|).
\end{cases}
\end{equation}
Then we can check that such $\mathbb{F}_{0, \bar\Theta}^l$ satisfies \eqref{id-f}$_2$ and \eqref{id-f2} in Appendix A, and
 \begin{equation}\label{E-0}
  \begin{split}
  \mathbb{E}_{0, \bar\Theta}^l
  =
  \mathbb{F}_{0, \bar\Theta}^l - \mathbb{I}
  =
   \begingroup
   \renewcommand*{\arraystretch}{1.8}
   \left[\begin{array}{cccc}
   0
   & 0
   & 0
   \\
   0
   & 0
   & 0
   \\
   -\frac{\nabla_1\Phi }{\nabla_3\Phi  +1}
   & -\frac{\nabla_2\Phi }{\nabla_3\Phi  +1}
   & -\frac{\nabla_3\Phi }{\nabla_3\Phi  +1}
   \end{array}\right].
   \endgroup
  \end{split}
 \end{equation}

Based on the above discussions and the equivalent relationship between the system \eqref{eq-li} and the system \eqref{5eq-semigp-A}--\eqref{5eq-semigp-B}, we can conclude the following results, and then finish the proof of Theorem \ref{2mainth}.

\begin{Proposition}\label{li-insta2} \textbf{(Linear instability)}
 Assume that $\bar{P_\rho'} +\alpha^2>0$ and $S_c<-1$.
 Let $(\varrho_{0, \bar\Theta}^l +\bar\rho, -\Lambda^{-1}\nabla d_{0, \bar\Theta}^l, \vartheta_{0, \bar\Theta}^l +\bar\theta, \mathbb{E}_{0, \bar\Theta}^l +\mathbb{I})$ be the initial data for the linear system \eqref{eq-li}, where $\widehat{\varrho_{0, \bar\Theta}^l}$, $\widehat{\varrho_{0, \bar\Theta}^{l, \pm}}$, $\widehat{d_{0, \bar\Theta}^l}$, $\widehat{d_{0, \bar\Theta}^{l, \pm}}$, $\widehat{\vartheta_{0, \bar\Theta}^l}$, $\widehat{\vartheta_{0, \bar\Theta}^{l, \pm}}$ and $\widehat{\mathbb{E}_{0, \bar\Theta}^l}$ are defined in \eqref{li-varrho-u-varphi-1}, \eqref{li-varrho-u-varphi-1-im1} and \eqref{E-0}. Then there exists a solution $(\varrho_{\bar\Theta}^l, {\bf u}_{\bar\Theta}^l, \vartheta_{\bar\Theta}^l, \mathbb{E}_{\bar\Theta}^l)$ of the system \eqref{eq-li} satisfying
 \begin{equation}\label{es-li-instab0}
\begin{split}
& \varrho_{\bar\Theta}^l
  = \mathcal{F}^{-1}\left[e^{t\lambda_0(|{\bm\xi}|)}\widehat{\varrho_{0, \bar\Theta}^l}\right], \\
  &{\bf u}_{\bar\Theta}^l
  = -\Lambda^{-1}\nabla\mathcal{F}^{-1}\left[e^{t\lambda_0(|{\bm\xi}|)}\widehat{d_{0, \bar\Theta}^l}\right], \\
  & \vartheta_{\bar\Theta}^l
  =
\mathcal{F}^{-1}\left[e^{t\lambda_0(|{\bm\xi}|)}\widehat{\vartheta_{0, \bar\Theta}^l}\right] \\
\end{split}
 \end{equation}
 for real $\lambda_0(|\bm\xi|)$, and
 \begin{equation}\label{es-li-instab0-im1}
\begin{split}
&  \varrho_{\bar\Theta}^l
  = \mathcal{F}^{-1}\left[e^{t\lambda_+(|{\bm\xi}|)}\widehat{\varrho_{0, \bar\Theta}^{l,+}} +e^{t\lambda_-(|{\bm\xi}|)}\widehat{\varrho_{0, \bar\Theta}^{l,-}}\right],\\
&  {\bf u}_{\bar\Theta}^l
  =
- \Lambda^{-1}\nabla\mathcal{F}^{-1}\left[
 e^{t\lambda_+(|{\bm\xi}|)}\widehat{d_{0, \bar\Theta}^{l,+}} +e^{t\lambda_-(|{\bm\xi}|)}\widehat{d_{0, \bar\Theta}^{l,-}}
\right], \\
& \vartheta_{\bar\Theta}^l
  =
\mathcal{F}^{-1}\left[ e^{t\lambda_+(|{\bm\xi}|)}\widehat{\vartheta_{0, \bar\Theta}^{l,+}} +e^{t\lambda_-(|{\bm\xi}|)}\widehat{\vartheta_{0, \bar\Theta}^{l,-}}
\right], \\
\end{split}
 \end{equation}
 for $\lambda_0(|\bm\xi|) =\lambda_\pm(|\bm\xi|)$.
 Moreover, for any $\bar{\Theta} \in \left(0, \frac{\Theta}{2}\right)$, we have
  \begin{equation}\label{es-li-instab1}
 \left\{\begin{array}{lll}
  e^{(\Theta-\bar{\Theta})t}\|\widehat{\varrho_{0, \bar\Theta}^l}\|_{L^2(|{\bm\xi} -\bar{{\bm\xi}}| < \bar{r})}
  \le \|\varrho_{\bar\Theta}^l\|_{L^2}
  \le e^{\Theta t}\|\widehat{\varrho_{0, \bar\Theta}^l}\|_{L^2}, \vspace{1ex}
 \\
  e^{(\Theta-\bar{\Theta})t}\|\widehat{d_{0, \bar\Theta}^l} \|_{L^2(|{\bm\xi} -\bar{{\bm\xi}}| < \bar{r})}
  \le \|\Lambda^{-1}\diver {\bf u}_{\bar\Theta}^l\|_{L^2}
  \le e^{\Theta t}\|\widehat{d_{0, \bar\Theta}^l}\|_{L^2}, \vspace{1ex}
 \\
  e^{(\Theta-\bar{\Theta})t}\|\widehat{\vartheta_{0, \bar\Theta}^l}\|_{L^2(|{\bm\xi} -\bar{{\bm\xi}}| < \bar{r})}
  \le \|\vartheta_{\bar\Theta}^l\|_{L^2}
  \le e^{\Theta t}\|\widehat{\vartheta_{0, \bar\Theta}^l}\|_{L^2}.
  \end{array}\right.
 \end{equation}

\end{Proposition}

\begin{Remark}
$\mathbb{E}_{\bar\Theta}^l$ can be solved from the system \eqref{5eq-semigp-B} with the initial condition assumed in Proposition \ref{li-insta2}.  For brevity, we do not give its explicit expression. In any case, the instability can be established by the analysis of the density, velocity and temperature.
 \end{Remark}
 \begin{proof}
By a direct calculation, \eqref{es-li-instab1} can be derived from \eqref{lambda0-r}--\eqref{li-varrho-u-varphi-1-im1}, \eqref{es-li-instab0}--\eqref{es-li-instab0-im1} and the definitions of $\Psi({\bm\xi})$ and $\Psi_\pm({\bm\xi})$. Particularly in the complex-root case, the Fourier supports of
$\widehat m_{0,\bar\Theta}^{\,l,+}$ and
$\widehat m_{0,\bar\Theta}^{\,l,-}$ are disjoint for
$m=\varrho,d,\vartheta$. Hence
\[
\|m_{\bar\Theta}^l(t)\|_{L^2}^2
=
\|e^{t\lambda_+}\widehat m_{0,\bar\Theta}^{\,l,+}\|_{L^2}^2
+
\|e^{t\lambda_-}\widehat m_{0,\bar\Theta}^{\,l,-}\|_{L^2}^2.
\]
The estimates in \eqref{es-li-instab1} then follow from \eqref{lambda0-r}, the
definition of $\Theta$, \eqref{lambda0-r-im}, and the Plancherel theorem.
 \end{proof}

\

\section{Nonlinear Instability under $S_c<-1$}

This section is devoted to proving the instability of the nonlinear system \eqref{1eq} under the assumptions that $\bar{P_\rho'} +\alpha^2 >0$ and $S_c<-1$. Based on the growing mode solution to the linear system \eqref{eq-li} stated in the previous section, we show the nonlinear instability by virtue of energy estimates for the nonlinear system and interplay with the linear analysis.

We mention that the local existence of solutions to the system can be established by using the standard iteration argument as in \cite{K, KK}. Furthermore, with the help of the estimate \eqref{es-high-order-en5} in Lemma \ref{le-es-instab-en}, we can conclude that
\begin{Proposition}\label{nonli-insta2}
 Assume that the notations and hypotheses in Theorem \ref{3mainth} are in force. For any given initial data $(\varrho_0, {\bf u}_0, \vartheta_0, \mathbb{E}_0) \in H^3(\mathbb{R}^3)$, there exist a $T>0$ and a unique solution $(\varrho, {\bf u}, \vartheta, \mathbb{E}) \in C^0([0, T]; H^3(\mathbb{R}^3))$ to the Cauchy problem \eqref{3eq-lineari}. Moreover, there is a constant $\bar\delta_0\in (0,1]$, such that if $\mathcal{E}(t) \le \bar\delta_0$ on $[0,T]$, then the solution satisfies
 \begin{equation}\label{insta-E1}
   \mathcal{E}^2(t)
   \lesssim \mathcal{E}^2(0)
   + \int_0^t \|(\varrho, {\bf u}, \vartheta, \mathbb{E})(\tau)\|_{L^2}^2\,d\tau,
 \end{equation}
 where $\mathcal{E}(t)$ is defined in \eqref{E-t-priori}.
 \end{Proposition}

{\it Proof of Theorem \ref{3mainth}.} We only prove the real-root case for $\lambda_0(|{\bm\xi}|)$ near the point $\bar{\bm\xi}$. The complex-root case follows from the same argument by using \eqref{es-li-instab0-im1}--\eqref{es-li-instab1}, together with the bounds in \eqref{lambda0-r-im},
which provide the required upper and lower bounds for the coefficients involving $\lambda_\pm(|\bm\xi|)$. It follows from Proposition \ref{li-insta2} that, we can find a solution
$(\varrho_{\bar\Theta}^l +\bar\rho, {\bf u}_{\bar\Theta}^l, \vartheta_{\bar\Theta}^l +\bar\theta, \mathbb{E}_{\bar\Theta}^l +\mathbb{I})$ satisfying \eqref{es-li-instab0}
 which solves the linear system \eqref{eq-li} with the initial data
$$
 (\rho_{0, \bar\Theta}^l, {\bf u}_{0, \bar\Theta}^l, \theta_{0, \bar\Theta}^l, \mathbb{F}_{0,
 \bar\Theta}^l)
 := (\varrho_{0, \bar\Theta}^l +\bar\rho, -\Lambda^{-1}\nabla d_{0, \bar\Theta}^l,
 \vartheta_{0, \bar\Theta}^l +\bar\theta, \mathbb{E}_{0, \bar\Theta}^l +\mathbb{I}),
$$
where $\varrho_{0, \bar\Theta}^l, d_{0, \bar\Theta}^l,
 \vartheta_{0, \bar\Theta}^l$ and $\mathbb{E}_{0, \bar\Theta}^l$ are constructed in \eqref{li-varrho-u-varphi-1} and \eqref{E-0}.
 Moreover, $(\varrho_{0, \bar\Theta}^l, d_{0, \bar\Theta}^l,
 \vartheta_{0, \bar\Theta}^l)\in H^3( \mathbb{R}^3)$ satisfy
 \begin{equation}\nonumber
  \|\varrho_{0, \bar\Theta}^l\|_{L^2(|{\bm\xi} -\bar{{\bm\xi}}| < \bar{r})}
  \|d_{0, \bar\Theta}^l\|_{L^2(|{\bm\xi} -\bar{{\bm\xi}}| < \bar{r})}
  \|\vartheta_{0, \bar\Theta}^l\|_{L^2(|{\bm\xi} -\bar{{\bm\xi}}| < \bar{r})}
  >0
\end{equation}
and obviously $(\varrho_{0, \bar\Theta}^l, d_{0, \bar\Theta}^l, \vartheta_{0, \bar\Theta}^l, \mathbb{E}_{0, \bar\Theta}^l) \in H^3(\mathbb{R}^3)$.

Denote
$$(\varrho_0^\delta, {\bf u}_0^\delta, \vartheta_0^\delta, \mathbb{E}_0^\delta)
:= \delta (\varrho_{0, \bar\Theta}^l, {\bf u}_{0, \bar\Theta}^l, \vartheta_{0, \bar\Theta}^l, \mathbb{E}_{0, \bar\Theta}^l) \quad \mbox{and} \quad
D_0:= \|(\varrho_{0, \bar\Theta}^l, {\bf u}_{0, \bar\Theta}^l, \vartheta_{0, \bar\Theta}^l, \mathbb{E}_{0, \bar\Theta}^l)\|_3.$$
Due to Proposition \ref{nonli-insta2}, there is a
$\widetilde{\delta}\in (0,1)$, such that for any $\displaystyle\delta < \frac{\widetilde{\delta}}{D_0}$, there exist a $T>0$ and a unique  solution $(\varrho^\delta, {\bf u}^\delta, \vartheta^\delta, \mathbb{E}^\delta)\in C^0([0, T]; H^3(\mathbb{R}^3))$ to the system \eqref{3eq-lineari} with the initial data $(\varrho_0^\delta, {\bf u}_0^\delta, \vartheta_0^\delta, \mathbb{E}_0^\delta)$. Moreover, \eqref{insta-E1} holds for $(\varrho^\delta, {\bf u}^\delta, \vartheta^\delta, \mathbb{E}^\delta)$ provided that $\mathcal{E}((\varrho^\delta, {\bf u}^\delta, \vartheta^\delta, \mathbb{E}^\delta)(t)) \le \widetilde{\delta}$ on $[0, T]$.

Set
$$\displaystyle\delta_0 := \min\left\{\widetilde{\delta}, \frac{1}{2K_1}\right\}$$
 with some positive number $K_1$ to be determined. For any $\delta \in\left(0, \frac{\delta_0}{D_0}\right)$, we denote
\begin{equation}\nonumber
 T^\delta := \frac1\Theta \ln\frac{\epsilon_1}{\delta}, \quad \mbox{i.e.}, \quad \delta e^{\Theta
 T^\delta} = \epsilon_1, \quad \mbox{and} \quad \bar\Theta := \min\left\{\frac{\Theta}{2}, \frac{1}
 {T^\delta}\right\},
\end{equation}
where $\epsilon_1 = \min\Big\{ \frac{\delta_0}{2K_2D_0\sqrt{1 + \frac{1 }{2\Theta \delta_0^2}}}, \frac1{K_3^6D_0\delta_0^4}, \frac{\bar{r}^9}{(2K_1 +K_3 \delta_0^{-\frac13})^6D_0^7\|\Psi\|_{L^2}^6e^6}\Big\}$ with $\bar{r}$, $\Psi$ defined in Section 5, and $K_2$, $K_3$ to be determined. Moreover, we set
\begin{equation}\nonumber
 T^* = \sup \Big\{ t\in (0, T^{max}) \big | \sup_{0\le \tau\le t} \mathcal{E}((\varrho^\delta, {\bf
 u}^\delta, \vartheta^\delta, \mathbb{E}^\delta)(\tau)) \le \delta_0\Big\}
\end{equation}
and
\begin{equation}\nonumber
 T^{**} = \sup \Big\{ t\in (0, T^{max}) \big | \|(\varrho^\delta, {\bf u}
 ^\delta, \vartheta^\delta, \mathbb{E}^\delta)(\tau)\|_{L^2}\le D_0\delta \delta_0^{-1} e^{\Theta \tau}, \forall 0\le \tau\le t\Big\},
\end{equation}
 where $T^{max}$ denotes the maximal time of existence. Obviously, $T^* T^{**}>0$, and we have from Proposition \ref{nonli-insta2} and the solutions of continuous dependence on the initial data that
 \begin{equation}\label{T*2}
  \mathcal{E}((\varrho^\delta, {\bf u}^\delta, \vartheta^\delta, \mathbb{E}^\delta)(T^*))
  = \delta_0 \quad \mbox{if} \quad T^* <\infty,
 \end{equation}
 and
 \begin{equation}\label{T**2}
  \|(\varrho^\delta, {\bf u}^\delta, \vartheta^\delta, \mathbb{E}^\delta)(T^{**})\|_{L^2} = D_0\delta \delta_0^{-1} e^{\Theta T^{**}} \quad \mbox{if} \quad T^{**} < T^{max}.
 \end{equation}

 We claim that
  \begin{equation}\label{T-delta2}
  T^\delta = \min \{T^\delta, T^*, T^{**}\}.
 \end{equation}

 If $T^* = \min\{T^\delta, T^*, T^{**}\}$, then $T^*\le T^\delta <\infty$. Hence by \eqref{insta-E1}, and the definitions of $T^*$, $T^{**}$ and $T^\delta$, we have that there exists some positive constant $K_2$, such that
 \begin{align}
  \mathcal{E}((\varrho^\delta, {\bf u}^\delta, \vartheta^\delta, \mathbb{E}^\delta)(T^*))^2
  &
  \le C\mathcal{E}((\varrho^\delta, {\bf u}^\delta, \vartheta^\delta, \mathbb{E}^\delta)(0))^2
  + C\int_0^{T^*} \|(\varrho^\delta, {\bf u}^\delta, \vartheta^\delta, \mathbb{E}^\delta)(t)\|
  _{L^2}^2\,dt\notag
  \\
  &
  \le CD_0^2\delta^2
  +C\int_0^{T^*}(D_0\delta \delta_0^{-1} e^{\Theta t})^2\,dt\notag
  \\
  &
  \le CD_0^2\left(1 + \frac{1 }{2\Theta \delta_0^2}\right)e^{2\Theta T^\delta}\delta^2\notag
  \\
  &
  := K_2^2D_0^2\left(1 + \frac{1 }{2\Theta \delta_0^2}\right)\epsilon_1^2,\notag
 \end{align}
  which, together with $\epsilon_1\le \frac{\delta_0}{2K_2D_0\sqrt{1 + \frac{1 }{2\Theta \delta_0^2}}}$, implies
 \begin{equation}\nonumber
    \mathcal{E}((\varrho^\delta, {\bf u}^\delta, \vartheta^\delta, \mathbb{E}^\delta)(T^*))
    \le K_2D_0\sqrt{1 + \frac{1 }{2\Theta \delta_0^2}}\times \epsilon_1 \le \frac{\delta_0}2 < \delta_0.
  \end{equation}
This contradicts \eqref{T*2}.

 If $T^{**} = \min\{T^\delta, T^*, T^{**}\}$, then $T^{**} < T^{max}$.
From \eqref{so-ex},  \eqref{so-ex2}, \eqref{es-E-order-k} with $k=0$, Proposition \ref{pro-L2-theory}, Proposition \ref{pro-L2-theory-V} and Proposition \ref{li-insta2}, we can derive that
\begin{align}
  & \|(\varrho^\delta, {\bf u}^\delta, \vartheta^\delta, \mathbb{E}^\delta)(T^{**})\|_{L^2}\notag
  \\
  &\quad
  \lesssim \|(\widehat{\varrho^\delta}, \widehat{\Lambda^{-1}\diver {\bf u}^\delta},
  \widehat{\vartheta^\delta})(T^{**})\|_{L^2}
  +\|(\widehat{\Lambda^{-1}\cur{\bf u}^\delta}, {\widehat{\mathbb{E}^\delta}}^T -
  \widehat{\mathbb{E}^\delta})(T^{**})\|_{L^2} \notag
  \\
  &\quad
  \lesssim
  \delta \|e^{\lambda_0(|{\bm\xi}|)T^{**}}(\widehat{\varrho_{0, \bar\Theta}^l}, \widehat{d
  _{0, \bar\Theta}^l}, \widehat{\vartheta_{0, \bar\Theta}^l})\|_{L^2}
  + \int_0^{T^{**}}\|e^{(T^{**} - t) \widehat{\mathbb{A}}({\bm\xi})}\mathcal{F}[\mathcal{N}_1(\varrho^\delta, {\bf u}
  ^\delta, \vartheta^\delta, \mathbb{E}^\delta)(t)]\|_{L^2}\,dt \label{T**3}
  \\
  & \qquad +\delta\|e^{T^{**}  \widehat{\mathbb{B}}({\bm\xi})}(0, {\widehat{\mathbb{E}_{0, \bar\Theta}^l}}^T -
  \widehat{\mathbb{E}_{0, \bar\Theta}^l})\|_{L^2}
  + \int_0^{T^{**}}\|e^{(T^{**} - t) \widehat{\mathbb{B}}({\bm\xi})}\mathcal{F}[\mathcal{N}_2(\varrho^\delta,
  {\bf u}^\delta, \vartheta^\delta, \mathbb{E}^\delta)(t)]\|_{L^2}\,dt\notag
  \\
  &\quad
  \lesssim D_0\delta e^{\Theta T^{**}}
  +\int_0^{T^{**}} e^{\Theta(T^{**} - t)}(\|\mathcal{F}[\mathcal{N}_1(\varrho^\delta,
  {\bf u}^\delta, \vartheta^\delta, \mathbb{E}^\delta)(t)]\|_{L^2}
  +\|\mathcal{F}[\mathcal{N}_2(\varrho^\delta,
  {\bf u}^\delta, \vartheta^\delta, \mathbb{E}^\delta)(t)]\|_{L^2})\,dt.\notag
 \end{align}
By the definition \eqref{def-N1} of $\mathcal{N}_1$, the definition \eqref{def-N2} of $\mathcal{N}_2$, the Plancherel theorem, Lemma \ref{1interpolation} and Lemma \ref{es-product}, one has
\begin{align}
&\|\mathcal{F}[\mathcal{N}_1(\varrho^\delta, {\bf u}
  ^\delta, \vartheta^\delta, \mathbb{E}^\delta)]\|_{L^2}
  +\|\mathcal{F}[\mathcal{N}_2(\varrho^\delta, {\bf u}
  ^\delta, \vartheta^\delta, \mathbb{E}^\delta)]\|_{L^2}\notag
  \\
  & \quad\lesssim \|\mathcal{N}_1(\varrho^\delta, {\bf u}
  ^\delta, \vartheta^\delta, \mathbb{E}^\delta)\|_{L^2}
  +\|\mathcal{N}_2(\varrho^\delta, {\bf u}
  ^\delta, \vartheta^\delta, \mathbb{E}^\delta)\|_{L^2}\notag
  \\
  & \quad\lesssim \|(\varrho^\delta, {\bf u}^\delta, \vartheta^\delta, \mathbb{E}^\delta) \|_{L^2}\|\nabla(\varrho^\delta, {\bf u}^\delta, \vartheta^\delta, \mathbb{E}^\delta) \|_{L^\infty}
  + \|\varrho^\delta \|_{L^3}\|\nabla^2({\bf u}^\delta, \vartheta^\delta) \|_{L^6}\label{T**3-0-1}
  \\
  &\quad
  \lesssim \|(\varrho^\delta, {\bf u}^\delta, \vartheta^\delta, \mathbb{E}^\delta) \|_{L^2}^\frac76\|\nabla^3(\varrho^\delta, {\bf u}^\delta, \vartheta^\delta, \mathbb{E}^\delta) \|_{L^2}^\frac56 \notag
  \\
  &
  \qquad +\|\varrho^\delta \|_{L^2}^\frac56\|\nabla^3(\varrho^\delta, {\bf u}^\delta, \vartheta^\delta) \|_{L^2}^\frac56(\|\nabla^3(({\bf u}^\delta)^{L+M}, (\vartheta^\delta)^{L+M}) \|_{L^2}^\frac13
  + \|\nabla^3(({\bf u}^\delta)^{H}, (\vartheta^\delta)^{H}) \|_{L^2}^\frac13),\notag
 \end{align}
Moreover, by the Plancherel theorem again and Lemma \ref{es-L-M-H1}, we have
 \begin{align}
 \|\nabla^3(({\bf u}^\delta)^{L+M}, (\vartheta^\delta)^{L+M})\|_{L^2}
 &=\|\mathcal{F}[\nabla^3(({\bf u}^\delta)^{L+M}, (\vartheta^\delta)^{L+M})]\|_{L^2}\notag
 \\
 &\le (\eta_0^3 +\eta_0^{-3})\|(\widehat{({\bf u}^\delta)^{L+M}}, \widehat{(\vartheta^\delta)^{L+M}})\|_{L^2}\label{es-delta11}
 \\
 &\lesssim \|({\bf u}^\delta, \vartheta^\delta)\|_{L^2},\notag
 \end{align}
 and from \eqref{es-high-order-en0-1} we can obtain
 \begin{equation}\label{es-delta12}
 \begin{split}
 &\|\nabla^3(({\bf u}^\delta)^{H}, (\vartheta^\delta)^{H})\|_{L^2}
 \\
 &\quad\lesssim e^{-\frac{C}2t}\|\nabla^2((\varrho_0^\delta)^H, ({\bf u}_0^\delta)^H, (\vartheta_0^\delta)^H, (\mathbb{E}_0^\delta)^H)\|_{1}
  + \varepsilon^\frac12\sup_{0\le \tau\le t}\|(\varrho^\delta, {\bf u}^\delta, \vartheta^\delta, \mathbb{E}^\delta)\|_{L^2}\Big(\int_0^te^{-C(t-\tau)}\,d\tau\Big)^\frac12
  \\
  &\quad
  \le C(\eta_0)\delta\|(\varrho_{0, \bar\Theta}^l, {\bf u}_{0, \bar\Theta}^l, \vartheta_{0, \bar\Theta}^l, \mathbb{E}_{0, \bar\Theta}^l)\|_{3}
  + C\sup_{0\le \tau\le t}\|(\varrho^\delta, {\bf u}^\delta, \vartheta^\delta, \mathbb{E}^\delta)\|_{L^2}
  \\
  &\quad
  \lesssim  D_0\delta + \sup_{0\le \tau\le t}\|(\varrho^\delta, {\bf u}^\delta, \vartheta^\delta, \mathbb{E}^\delta)\|_{L^2}.
 \end{split}
 \end{equation}
 Then plugging \eqref{es-delta11}--\eqref{es-delta12} into \eqref{T**3-0-1}, one can obtain from \eqref{T**3} that there exist two positive constants $K_1$ and $K_3$, such that
 \begin{align}
  &\|(\varrho^\delta, {\bf u}^\delta, \vartheta^\delta, \mathbb{E}^\delta)(T^{**})\|_{L^2}
  \notag
  \\
  &\quad
  \le CD_0\delta e^{\Theta T^{**}}
  +C\int_0^{T^{**}} e^{\Theta(T^{**} - t)}\|(\varrho^\delta, {\bf u}^\delta, \vartheta^\delta, \mathbb{E}^\delta)(t)\|_{L^2}^\frac76\|\nabla^3(\varrho^\delta, {\bf u}^\delta, \vartheta^\delta, \mathbb{E}^\delta)(t)\|_{L^2}^\frac56\,dt
  \notag
  \\
  &
  \qquad +C(\eta_0)\int_0^{T^{**}} e^{\Theta(T^{**} - t)}\|\varrho^\delta(t)\|_{L^2}^\frac56\|\nabla^3(\varrho^\delta, {\bf u}^\delta, \vartheta^\delta)(t)\|_{L^2}^\frac56(\delta D_0 + \sup_{0\le \tau\le t}\|(\varrho^\delta, {\bf u}^\delta, \vartheta^\delta, \mathbb{E}^\delta)(t)\|_{L^2})^\frac13\,dt
  \notag
  \\
  &\quad
  \le CD_0\delta e^{\Theta T^{**}}
  +C\int_0^{T^{**}} e^{\Theta(T^{**} - t)}(D_0\delta \delta_0^{-1}e^{\Theta t})^\frac76\delta_0^\frac56\,dt
  + C\int_0^{T^{**}} e^{\Theta(T^{**} - t)}(D_0\delta \delta_0^{-1}e^{\Theta t})^\frac56\delta_0^\frac56\delta^\frac13 D_0^\frac13\,dt
  \notag
  \\
  &\quad
  \le \frac12D_0\delta \delta_0^{-1}e^{\Theta T^{**}}\left(2C\delta_0 +\frac{12C}{\Theta}D_0^\frac16\delta_0^\frac23\delta^\frac16e^{\frac{\Theta T^\delta}6}
  + \frac{12C}{\Theta}D_0^\frac16\delta^\frac16\delta_0\right)
  \notag
  \\
  &\quad
  \le \frac12D_0\delta \delta_0^{-1}e^{\Theta T^{**}}\left(K_1(1+D_0^\frac16\delta^\frac16)\delta_0 + \frac{K_3}{2}D_0^\frac16\delta_0^\frac23 \epsilon_1^{\frac16}\right)
  \notag
  \\
  &\quad
  \le \frac12D_0\delta \delta_0^{-1}e^{\Theta T^{**}},
  \label{T**4}
  \end{align}
  where $D_0\delta <1$, $\delta_0 \le \frac{1}{2K_1}$ and $\epsilon_1\le \frac1{K_3^6D_0\delta_0^4}$ are used.
  This contradicts \eqref{T**2}. Hence \eqref{T-delta2} holds.

 At last, by using the estimates on $\int_0^{t}\|e^{(t - \tau) \widehat{\mathbb{A}}({\bm\xi})}\mathcal{F}[\mathcal{N}_1(\varrho^\delta, {\bf u}^\delta, \vartheta^\delta, \mathbb{E}^\delta)(\tau)]\|_{L^2}\,d\tau$ in \eqref{T**3} and \eqref{T**4}, we have from \eqref{so-ex}, \eqref{li-varrho-u-varphi-1}, Proposition \ref{pro-L2-theory} and Proposition \ref{li-insta2} that
 \begin{align}
  \|\varrho^\delta(T^\delta)\|_{L^2}
  &
  \geq
  \|\delta\widehat{\varrho_{\bar\Theta}^l}(T^{\delta})\|_{L^2}
     - C\int_0^{T^\delta}\|e^{(T^{\delta} - t) \widehat{\mathbb{A}}({\bm\xi})}\mathcal{F}[\mathcal{N}_1(\varrho^\delta, {\bf u}^\delta, \vartheta^\delta, \mathbb{E}^\delta)]\|_{L^2}\,dt
     \notag
   \\
   &
   \geq \delta e^{(\Theta - \bar\Theta)T^\delta}\|\widehat{\varrho_{0, \bar\Theta}^l}\|_{L^2(|{\bm\xi} -\bar{{\bm\xi}}| < \bar{r})}
   - \frac{K_3}{4}D_0^\frac76\delta^\frac76\delta_0^{-\frac13}e^{\frac{7\Theta T^\delta}{6}}
   - \frac{K_1}{2}D_0^\frac76\delta^\frac76e^{\Theta T^\delta}
   \notag
   \\
   &
   \geq\delta e^{\Theta T^\delta}\left(e^{-\bar\Theta T^\delta}\frac{(\frac43\pi\bar{r}^3)^\frac12}{\|\Psi\|_{L^2}} -\frac{K_3}{4}\delta^\frac16e^{\frac{\Theta}{6}T^\delta}D_0^\frac76\delta_0^{-\frac13} -\frac{K_1}{2}D_0^\frac76\delta^\frac16\right)
   \label{es-rho-noli-ins}
   \\
   &
   \geq\delta e^{\Theta T^\delta}\left(e^{-1}\frac{2\bar{r}^\frac32}{\|\Psi\|_{L^2}}- \frac{\epsilon_1^\frac16}{4}D_0^\frac76(2K_1 +K_3 \delta_0^{-\frac13})\right)
   \notag
   \\
   &> \epsilon_1\times\frac{\bar{r}^\frac32}{e\|\Psi\|_{L^2}},
   \notag
   \end{align}
   where $\bar\Theta \le \frac{1}{T^\delta}$ and $\epsilon_1 \le \frac{\bar{r}^9}{(2K_1 +K_3 \delta_0^{-\frac13})^6D_0^7\|\Psi\|_{L^2}^6e^6}$ are used. Moreover, from \eqref{lambda0-r} and \eqref{li-varrho-u-varphi-1}, we have
   \begin{equation}\nonumber
    \|\widehat{d_{0, \bar\Theta}^l}\|_{L^2(|{\bm\xi} -\bar{{\bm\xi}}| < \bar{r})}= \left\|-\frac{\lambda_0(|{\bm\xi}|) \Psi({\bm\xi})}{\bar\rho|{\bm\xi}|\|\Psi\|_{L^2}}\right\|_{L^2(|{\bm\xi} -\bar{{\bm\xi}}| < \bar{r})}
    \geq \frac{\frac{\Theta}{2}(\frac43\pi\bar{r}^3)^\frac12}{\bar\rho\frac{3|\bar{\bm\xi}|}2\|\Psi\|_{L^2}}
    \geq \frac{2\bar{r}^\frac32\Theta}{3\bar\rho|\bar{\bm\xi}|\|\Psi\|_{L^2}},
    \end{equation}
   and similarly
   \begin{equation}\nonumber
    \| \widehat{\vartheta_{0, \bar\Theta}^l}\|_{L^2(|{\bm\xi} -\bar{{\bm\xi}}| < \bar{r})} = \left\|\frac{(\bar{P} - \beta\bar\theta)\lambda_0(|{\bm\xi}|) \Psi({\bm\xi})}{\bar\rho(c_v\bar\rho\lambda_0(|{\bm\xi}|) + \kappa|{\bm\xi}|^2)\|\Psi\|_{L^2}}
\right\|_{L^2(|{\bm\xi} -\bar{{\bm\xi}}| < \bar{r})}
 \geq \frac{|\bar{P} - \beta\bar\theta|\bar{r}^\frac32\Theta}{3\bar\rho(c_v\bar\rho\Theta + \kappa|\bar{\bm\xi}|^2)\|\Psi\|_{L^2}}.
    \end{equation}

    Set $\widetilde{c} = \widetilde{c}(\bar{r}, \Theta, \bar\rho, |\bar{\bm\xi}|, \|\Psi\|_{L^2}, \bar{P}, \beta, \bar\theta, c_v, \kappa) = \min\left\{\frac{\bar{r}^\frac32}{e\|\Psi\|_{L^2}}, \frac{\bar{r}^\frac32\Theta}{3e\bar\rho|\bar{\bm\xi}|\|\Psi\|_{L^2}}, \frac{|\bar{P} - \beta\bar\theta|\bar{r}^\frac32\Theta}{6e(c_v\bar\rho\Theta + \kappa|\bar{\bm\xi}|^2)\|\Psi\|_{L^2}}\right\}$. Therefore, from \eqref{es-rho-noli-ins} and as in the proof of \eqref{es-rho-noli-ins}, we can conclude that
   \begin{equation}\nonumber
   \|\varrho^\delta(T^\delta)\|_{L^2},  \|{\bf u}^\delta(T^\delta)\|_{L^2}, \ \|\vartheta^\delta(T^\delta)\|_{L^2} \geq \widetilde{c}\epsilon_1.
    \end{equation}
    This completes the proof of Theorem \ref{3mainth} by taking $\epsilon_0 = \widetilde{c}\epsilon_1$.

\appendix
\renewcommand{\appendixname}{Appendix~\Alph{section}}

\section{Identities Involving Deformation Gradients}\label{appendix A}

In this appendix, we focus on the following three identities in \eqref{id-f} and \eqref{id-f2}:
\begin{align}
 &\diver (\rho_0\mathbb{F}_0^T ) = {\bf 0}, \label{id-f3}
 \\
  &\mathbb{F}_0^{lk}\nabla_l\mathbb{F}_0^{ij} = \mathbb{F}_0^{lj}\nabla_l\mathbb{F}_0^{ik}, \label{id-f4}
  \\
 &  \rho_0 \det \mathbb{F}_0 = \bar\rho. \label{id-f5}
 \end{align}

The following intrinsic properties are essential to the proof of the global solutions for the compressible viscoelastic flows and the proof can be seen in \cite{HW2, QZ}:
\begin{lemma}\label{leA1}
The density $\rho$ and deformation gradient $\mathbb{F}$ in \eqref{1eq} satisfy the following assertion:
\begin{align}
 &\diver (\rho\mathbb{F}^T ) = {\bf 0}, \label{id-f6}
 \\
  &\mathbb{F}^{lk}\nabla_l\mathbb{F}^{ij} = \mathbb{F}^{lj}\nabla_l\mathbb{F}^{ik}, \label{id-f7}
  \\
 &  \rho \det \mathbb{F} = \bar\rho \label{id-f8}
 \end{align}
hold for $t\geq 0$ if the initial data $(\rho, \mathbb{F})|_{t=0} = (\rho_0, \mathbb{F}_0)$ satisfy \eqref{id-f3}--\eqref{id-f5}.
\end{lemma}
\begin{proof}
The authors in \cite{HW2, QZ} showed that \eqref{id-f6}--\eqref{id-f8} hold for the compressible isentropic viscoelastic flows by using the structure of the equations
\begin{equation}\nonumber
 \rho_t +\diver (\rho{\bf u}) = 0
  \end{equation}
and
\begin{equation}\nonumber
  \mathbb{F}_t+{\bf u}\cdot \nabla \mathbb{F}=\nabla {\bf u}\mathbb{F}.
  \end{equation}
Similarly, the conclusions also hold for the compressible viscoelastic heat-conducting flows \eqref{1.1'}.
\end{proof}

The following lemma reveals the relations during \eqref{id-f6}--\eqref{id-f8} for any $t\geq0$, and the proof can be seen in \cite{HZ2}:
\begin{lemma}\label{le-constraints3}
Assume that $(\rho - \bar\rho, \mathbb{F} - \mathbb{I}) \in H^2$ and $\rho \det \mathbb{F} =\bar\rho$ at infinity. Then

(i) \eqref{id-f6} and \eqref{id-f7} $ \Longrightarrow$ \eqref{id-f8};

(ii) \eqref{id-f7} and \eqref{id-f8}  $\Longrightarrow$ \eqref{id-f6}.

\end{lemma}

With the aid of \eqref{id-f7} for all $t \geq 0$, one can directly check that
\begin{lemma} Assume that $\mathbb{E} = \mathbb{F} - \mathbb{I}$. Then it holds that
 \begin{equation}\label{eq-curl-E}
  \nabla_k\mathbb{E}^{ij} + \mathbb{E}^{lk}\nabla_l\mathbb{E}^{ij}
  = \nabla_j\mathbb{E}^{ik} + \mathbb{E}^{lj}\nabla_l\mathbb{E}^{ik}.
 \end{equation}
\end{lemma}

We explore the ``compressible part" and ``incompressible part" of $\diver \mathbb{F}$ in the following lemma, and the proof can be also seen in \cite{HW3}:
\begin{lemma} Assume that $(\varrho, \mathbb{E}) = (\rho - \bar\rho, \mathbb{F} - \mathbb{I})$. Then it holds that
\begin{equation}\label{re-varrho-E}
 \diver \diver \mathbb{E}
 = -\frac{1}{\bar\rho}\Delta\varrho -\frac{1}{\bar\rho}\diver \diver (\varrho\mathbb{E})
 \end{equation}
 and
 \begin{equation}\label{eq-E-ellip1}
   \cur\diver \mathbb{E}
   = - \Delta(\mathbb{E}^T - \mathbb{E}) + \mathbb{S}
 \end{equation}
with the antisymmetric matrix $\mathbb{S}$ defined as
\begin{equation}\label{def-S}
 \mathbb{S}^{ij} := \nabla_k(\mathbb{E}^{lk}\nabla_l\mathbb{E}^{ij} - \mathbb{E}^{lj}\nabla_l\mathbb{E}^{ik}) - \nabla_k(\mathbb{E}^{lk}\nabla_l\mathbb{E}^{ji} - \mathbb{E}^{li}\nabla_l\mathbb{E}^{jk}).
\end{equation}
\end{lemma}
\begin{proof}
Since \eqref{id-f6} holds for $t\geq 0$, we have
\begin{equation}\nonumber
 \diver \diver (\rho\mathbb{F}^T)=0.
\end{equation}
Direct calculation implies
\begin{equation}\nonumber
 0= \nabla_i\nabla_j\left( (\varrho +\bar\rho)(\mathbb{E}^{ji} +\mathbb{I}^{ji})\right)
 = \nabla_i\nabla_j (\varrho \mathbb{E}^{ji} +\bar\rho \mathbb{E}^{ji} +\varrho\mathbb{I}^{ji})
 = \diver \diver (\varrho\mathbb{E}^T) +\bar\rho\diver \diver (\mathbb{E}^T) +\Delta\varrho,
 \end{equation}
 which leads to \eqref{re-varrho-E}.

 Due to \eqref{eq-curl-E}, one can deduce
  \begin{equation}\nonumber
  \begin{split}
   \left( \cur\diver \mathbb{E}\right)^{ij}
   & = \nabla_j\nabla_k\mathbb{E}^{ik} - \nabla_i\nabla_k\mathbb{E}^{jk}
   \\
   &= \nabla_k\nabla_j\mathbb{E}^{ik} -\nabla_k\nabla_i\mathbb{E}^{jk}
   \\
   &= \nabla_k(\nabla_k\mathbb{E}^{ij} + \mathbb{E}^{lk}\nabla_l\mathbb{E}^{ij} - \mathbb{E}
   ^{lj}\nabla_l\mathbb{E}^{ik})
   -\nabla_k(\nabla_k\mathbb{E}^{ji} + \mathbb{E}^{lk}\nabla_l\mathbb{E}^{ji} - \mathbb{E}
   ^{li}\nabla_l\mathbb{E}^{jk})
   \\
   & = \Delta(\mathbb{E}^{ij} - \mathbb{E}^{ji}) + (\nabla_k(\mathbb{E}^{lk}\nabla_l\mathbb{E}
   ^{ij} - \mathbb{E}^{lj}\nabla_l\mathbb{E}^{ik})
   - \nabla_k(\mathbb{E}^{lk}\nabla_l\mathbb{E}^{ji} - \mathbb{E}^{li}\nabla_l\mathbb{E}^{jk})),
  \end{split}
 \end{equation}
 which gives rise to \eqref{eq-E-ellip1}.
\end{proof}

At last, we verify the compatibility conditions for the initial datum of the deformation gradient constructed in Section 5.
\begin{lemma}
Suppose that $\mathbb{F}_{0, \bar\Theta}^l = (f^{ij})_{3\times3}$ with $\mathbb{F}_{0, \bar\Theta}^l$ defined in \eqref{F-0}. Then $\mathbb{F}_{0, \bar\Theta}^l$ satisfies \eqref{id-f4} and \eqref{id-f5}.
\end{lemma}
\begin{proof}
  When $k = j$ or $i=1,2$, we can easily deduce from \eqref{F-0} that $
f^{lk}\nabla_lf^{ij} = f^{lj}\nabla_lf^{ik}$.
Therefore, by the symmetry, we only prove the cases when $(i,j,k)= (3,1,2)$, $(3,1,3)$ or $(3,2,3)$.

When $(i,j,k)= (3,1,2)$, it is direct to check that
\begin{equation}\label{f-312-1}
\begin{split}
 f^{l2}\nabla_lf^{31}
 &= f^{12}\nabla_1f^{31} + f^{22}\nabla_2f^{31} + f^{32}\nabla_3f^{31}
 \\
 & = \nabla_2\left(-\frac{\nabla_1\Phi }{\nabla_3\Phi  +1}\right) +\left(-\frac{\nabla_2\Phi }{\nabla_3\Phi  +1}\right) \nabla_3\left(-\frac{\nabla_1\Phi }{\nabla_3\Phi  +1}\right)
 \\
 & = -\frac{\nabla_2\nabla_1\Phi }{\nabla_3\Phi  +1} +\frac{\nabla_1\Phi \nabla_2\nabla_3\Phi }{(\nabla_3\Phi  +1)^2}
 +\frac{\nabla_2\Phi \nabla_3\nabla_1\Phi }{(\nabla_3\Phi  +1)^2}
 -\frac{\nabla_2\Phi \nabla_1\Phi \nabla_3^2\Phi }{(\nabla_3\Phi  +1)^3}
 \end{split}
\end{equation}
and
\begin{equation}\label{f-312-2}
\begin{split}
 f^{l1}\nabla_lf^{32}
 &= f^{11}\nabla_1f^{32} + f^{21}\nabla_2f^{32} + f^{31}\nabla_3f^{32}
 \\
 & = \nabla_1\left(-\frac{\nabla_2\Phi }{\nabla_3\Phi  +1}\right) +\left(-\frac{\nabla_1\Phi }{\nabla_3\Phi  +1}\right) \nabla_3\left(-\frac{\nabla_2\Phi }{\nabla_3\Phi  +1}\right)
 \\
 & = -\frac{\nabla_1\nabla_2\Phi }{\nabla_3\Phi  +1} +\frac{\nabla_2\Phi \nabla_1\nabla_3\Phi }{(\nabla_3\Phi  +1)^2}
 +\frac{\nabla_1\Phi \nabla_3\nabla_2\Phi }{(\nabla_3\Phi  +1)^2}
 -\frac{\nabla_1\Phi \nabla_2\Phi \nabla_3^2\Phi }{(\nabla_3\Phi  +1)^3}.
 \end{split}
\end{equation}
From \eqref{f-312-1}--\eqref{f-312-2} and the smoothness of $\Phi $, we have that $f^{l2}\nabla_lf^{31} = f^{l1}\nabla_lf^{32}$.

When $(i,j,k)= (3,1,3)$, it holds that
\begin{equation}\label{f-313-1}
\begin{split}
 f^{l3}\nabla_lf^{31}
 &= f^{13}\nabla_1f^{31} + f^{23}\nabla_2f^{31} + f^{33}\nabla_3f^{31}
 \\
 & = \frac{1}{\nabla_3\Phi  +1} \nabla_3\left(-\frac{\nabla_1\Phi }{\nabla_3\Phi  +1}\right)
 \\
 & = -\frac{\nabla_3\nabla_1\Phi }{(\nabla_3\Phi  +1)^2}
 +\frac{\nabla_1\Phi \nabla_3^2\Phi }{(\nabla_3\Phi  +1)^3}
 \end{split}
\end{equation}
and
\begin{equation}\label{f-313-2}
\begin{split}
 f^{l1}\nabla_lf^{33}
 &= f^{11}\nabla_1f^{33} + f^{21}\nabla_2f^{33} + f^{31}\nabla_3f^{33}
 \\
 & = \nabla_1\left(\frac{1}{\nabla_3\Phi  +1}\right)
 +\left(-\frac{\nabla_1\Phi }{\nabla_3\Phi  +1}\right) \nabla_3\left(\frac{1}{\nabla_3\Phi  +1}\right)
 \\
 & = -\frac{\nabla_1\nabla_3\Phi }{(\nabla_3\Phi  +1)^2}
 +\frac{\nabla_1\Phi \nabla_3^2\Phi }{(\nabla_3\Phi  +1)^3}.
 \end{split}
\end{equation}
From \eqref{f-313-1}--\eqref{f-313-2} and the smoothness of $\Phi $, it holds $f^{l3}\nabla_lf^{31} = f^{l1}\nabla_lf^{33}$. As in the proof of \eqref{f-313-1}--\eqref{f-313-2}, it also holds for the case when $(i,j,k)= (3,2,3)$. Hence $\mathbb{F}_{0, \bar\Theta}^l$ satisfies \eqref{id-f4}.

Let $\rho_{0, \bar\Theta}^l = \varrho_{0, \bar\Theta}^l +\bar\rho$ with $\varrho_{0, \bar\Theta}^l$ defined in \eqref{li-varrho-u-varphi-1} and \eqref{li-varrho-u-varphi-1-im1}. Then it follows from \eqref{phi-re-im1} that $\mathcal{F}[\nabla_3\Phi] = \frac{1}{\bar\rho}\mathcal{F}[\varrho_{0, \bar\Theta}^l]$, which leads to
$$
(\det\mathbb{F})^{-1}  = \nabla_3\Phi +1 = \frac{\varrho_{0, \bar\Theta}^l}{\bar\rho} +1 = \frac{\rho_{0, \bar\Theta}^l}{\bar\rho}.
$$
This implies that $\mathbb{F}_{0, \bar\Theta}^l$ also satisfies \eqref{id-f5}.
\end{proof}

\renewcommand{\appendixname}{Appendix~\Alph{section}}

\section{Analytic Tools}\label{appendix B}

In this paper, we extensively use the Sobolev interpolation of the Gagliardo--Nirenberg inequality; the proof can be seen in \cite{N3}.

\begin{lemma}\label{1interpolation}
 Let $0\le j\le i < k$ and $1\le q, r\le \infty$. Then it holds that
 \begin{equation}\label{G-N}
  \|\nabla^i f\|_{L^p(\mathbb{R}^3)}\lesssim \|\nabla^jf\|_{L^q(\mathbb{R}^3)}^{1-\alpha}\| \nabla^k f\|_{L^r(\mathbb{R}^3)}^\alpha,
 \end{equation}
 where $\alpha$ belongs to $\left[\frac ik, 1\right]$ and satisfies $ \frac{i}{3}-\frac{1}{p}= \left(\frac{j}{3}-\frac{1}{q}\right)(1-\alpha)+ \left(\frac{k}{3}-\frac{1}{r}\right)\alpha$.
 Notice that there are the following exceptional cases:

(1) If $i=0$, $rk<3$ and $q=\infty$, then one additionally requires that either $f(x)\to0$ as $|x|\to\infty$ or $f\in L^{\tilde{r}}(\mathbb{R}^3)$ for some $0<\tilde{r}<\infty$.

(2) If $1<r<\infty$, and $k-i-3/r$ is a nonnegative integer, then \eqref{G-N} holds only for $\alpha$ satisfying $i/k\le \alpha<1$.

 Especially, when $p=q=r=2$, we have
 \begin{equation}\nonumber
  \|\nabla^if\|_{L^2(\mathbb{R}^3)}\lesssim \|\nabla^jf\|_{L^2(\mathbb{R}^3)}^\frac{k-i}{k-j}
  \|\nabla^kf\|_{L^2(\mathbb{R}^3)}^\frac{i-j}{k-j}.
 \end{equation}
\end{lemma}

To estimate the product of two functions, we record the following estimate in $\mathbb{R}^3$, cf. \cite{J}:
\begin{lemma}\label{es-product}
 It holds that for $k\geq0$,
 \begin{equation}\nonumber
  \|\nabla ^k(gh)\|_{L^{p_0}(\mathbb{R}^3)} \lesssim \|g\|_{L^{p_1}(\mathbb{R}^3)}\|\nabla^kh\|_{L^{p_2}(\mathbb{R}^3)} +\|\nabla^kg\|_{L^{p_3}(\mathbb{R}^3)}\|h\|_{L^{p_4}(\mathbb{R}^3)},
 \end{equation}
 where $p_0, p_2, p_3\in (1, \infty)$ and $\frac1{p_0} = \frac1{p_1} +\frac1{p_2} = \frac1{p_3} +\frac1{p_4}$.
\end{lemma}

Thus we can easily deduce from Lemma \ref{es-product} the following commutator estimate:
\begin{lemma}\label{1commutator}
 Let $f$ and $g$ be smooth functions belonging to $H^k(\mathbb{R}^3)\cap L^\infty(\mathbb{R}^3)$ for any integer $k\ge1$ and  define the commutator
 \begin{equation}\nonumber
  [\nabla ^k,f]g=\nabla ^k(fg)-f\nabla ^kg.
 \end{equation}
 Then we have
 \begin{equation}\nonumber
  \|[\nabla ^k,f]g\|_{L^{p_0}(\mathbb{R}^3)} \lesssim \|\nabla  f\|_{L^{p_1}(\mathbb{R}^3)}\|\nabla ^{k-1}g\|_{L^{p_2}(\mathbb{R}^3)}+\|\nabla ^k f\|_{L^{p_3}(\mathbb{R}^3)}\| g\|_{L^{p_4}(\mathbb{R}^3)}.
 \end{equation}
 Here $p_i(i=0,1,2,3,4)$ are defined in Lemma \ref{es-product}.
\end{lemma}

Next, to estimate the $L^2$-norm of the spatial derivatives of some smooth function $F(f)$, we introduce some estimates which follow from Lemma \ref{1interpolation} and Lemma \ref{es-product}:
\begin{lemma}\label{infty}
If $F(f)$ is a smooth function of $f$ with bounded derivatives of any order and $f$ belongs to $H^k(\mathbb{R}^3)$ for any integer $k\ge3$, then we have
 \begin{equation}\nonumber
  \|\nabla ^k(F(f))\|_{L^2(\mathbb{R}^3)} \lesssim \sup_{0\le i\le k}\|F^{(i)}(f)\|_{L^\infty(\mathbb{R}^3)}
  \left(\sum_{j=2}^k\|f\|_{L^2(\mathbb{R}^3)}^{j-1-\frac{3(j-1)}{2k}}\|\nabla ^kf\|_{L^2(\mathbb{R}^3)}^{1+\frac{3(j-1)}{2k}}+ \|\nabla ^kf\|_{L^2(\mathbb{R}^3)}\right).
 \end{equation}

 Moreover, if $f$ has the lower and upper bounds, and $\|f\|_k\le 1$, we have
 \begin{equation}\nonumber
  \|\nabla ^k(F(f))\|_{L^2(\mathbb{R}^3)} \lesssim \|\nabla ^kf\|_{L^2(\mathbb{R}^3)}.
 \end{equation}
\end{lemma}

We also introduce the following inequality, which can be seen in \cite{G} or \cite{S}.
\begin{lemma}\label{es-Lambda1}
 Let $0<s<3$, $1<p<q<\infty$, and $\frac1q +\frac s3 = \frac1p$. Then we have
 \begin{equation}\nonumber
  \|\Lambda^{-s}f\|_{L^q(\mathbb{R}^3)} \lesssim \|f\|_{L^p(\mathbb{R}^3)}.
 \end{equation}

\end{lemma}

Furthermore, we use the low-, medium-, and high-frequency decomposition to estimate the derivatives of the solutions as
\begin{lemma}\label{es-L-M-H1}
 Suppose that $f\in H^m(\mathbb{R}^3)$ and $f^L$, $f^M$ and $f^H$ are defined in \eqref{f-L}--\eqref{f-H}. Then we have for $0\le k, l \le m$,
 \begin{equation}\nonumber
  \|\nabla^kf\|_{L^2(\mathbb{R}^3)}^2 \le \eta_0^{2k}\|f^L\|_{L^2(\mathbb{R}^3)}^2 +\eta_0^{-2|k - l|}\|\nabla^lf^M\|_{L^2(\mathbb{R}^3)}^2 +\eta_0^{2(m-k)}\|\nabla^mf^H\|_{L^2(\mathbb{R}^3)}^2.
 \end{equation}
\end{lemma}
\begin{proof}
 By using the Plancherel theorem and the definitions \eqref{f-L}--\eqref{f-H}, one has for $0\le k\le l \le m$,
 \begin{equation}\nonumber
  \begin{split}
   \|\nabla^kf\|_{L^2(\mathbb{R}^3)}^2
   &\le \|\nabla^kf^L\|_{L^2(\mathbb{R}^3)}^2 + \|\nabla^kf^M\|_{L^2(\mathbb{R}^3)}^2 + \|\nabla^kf^H\|_{L^2(\mathbb{R}^3)}^2
   \\
   &\le \||{\bm\xi}|^k\widehat{f^L}\|_{L^2(\mathbb{R}^3)}^2 +\||{\bm\xi}|^{k-l}|{\bm\xi}|^l\widehat{f^M}\|_{L^2(\mathbb{R}^3)}^2 +\||{\bm\xi}|^{k-m}|{\bm\xi}|^m\widehat{f^H}\|
   _{L^2(\mathbb{R}^3)}^2
   \\
   &\le \eta_0^{2k}\|\widehat{f^L}\|_{L^2(\mathbb{R}^3)}^2 +\eta_0^{-2(l - k)}\||{\bm\xi}|^l\widehat{f^M}\|_{L^2(\mathbb{R}^3)}^2 +
   \eta_0^{2(m-k)}\||{\bm\xi}|^m\widehat{f^H}\|_{L^2(\mathbb{R}^3)}^2
   \\
   &\le \eta_0^{2k}\|f^L\|_{L^2(\mathbb{R}^3)}^2 +\eta_0^{-2(l - k)}\|\nabla^lf^M\|_{L^2(\mathbb{R}^3)}^2 +
   \eta_0^{2(m-k)}\|\nabla^mf^H\|_{L^2(\mathbb{R}^3)}^2.
  \end{split}
 \end{equation}
\end{proof}

Finally, we need some tools to deal with the integration on the time, cf. \cite{DUYZ1}.
\begin{lemma}\label{s1s2}
 Assume $s_1 >1$ and $s_2\in [0, s_1]$. Then we have
 \begin{equation}\nonumber
  \int_0^t(1+t-\tau)^{-s_1}(1+\tau)^{-s_2}d\tau
  \le C(s_1, s_2)(1+t)^{-s_2}.
 \end{equation}
\end{lemma}

\bigskip

\subsection*{Acknowledgments}

Q. Chen was partially supported by National Natural Science Foundation of China (No. 12171401) and the Open Project Program of Center for Applied Mathematics of Fujian Province (No. S20240904). Y. Wang was partially supported by National Key R\&D Program of China (No. 2021YFA1002900) and Guangdong Provincial Key Laboratory of Applied Mathematics and Artificial Intelligence (No. 2026B1212020015). Y. S. Wu was partially supported by National Natural Science Foundation of China (No. 12161019), Guizhou Provincial Basic Research Program (Natural Science) (No. QKHJC-ZK [2022] YB 318), Natural Science Research Project of Guizhou Provincial Department of Education (No. QJJ [2023] 011), and Academic Young Talent Fund of Guizhou Normal University (No. QSXM [2022] 03).

\bigskip

{\bf Data Availability:} No data were used for the research described in the article.

\bigskip

{\bf Conflict of Interest:} The authors declare that they have no conflict of interest.

\end{document}